\documentclass[12pt]{article}
\usepackage{pdfrender,xcolor}
\usepackage{graphicx,color}
\usepackage{amsmath,amsfonts,amssymb,amsthm}
\usepackage{mathabx}
\usepackage{MnSymbol}
\usepackage{stmaryrd}
\usepackage[hidelinks,colorlinks=true,linkcolor=blue,citecolor=blue]{hyperref}
\usepackage{rsfso}
\usepackage{comment}
\usepackage{enumerate}

\usepackage[numbers]{natbib}
\newcommand{\rs}[1]{{\mbox{\scriptsize \sc #1}}}
\newcommand{\vc}[1]{{\boldsymbol #1}}

\newcommand{\sr}[1]{{\mathcal #1}}
\newcommand{\dd}[1]{\mathbb{#1}}

\newcommand{\br}[1]{\langle #1 \rangle}
\newcommand{\oqv}[1]{\left[ #1 \right]}
\newcommand{\oqvb}[1]{\big[ #1 \big]}
\newcommand{\oqvB}[1]{\Big[ #1 \Big]}
\newcommand{\pqv}[1]{\left\langle #1 \right\rangle}
\newcommand{\pqvb}[1]{\big \langle #1 \big\rangle}
\newcommand{\pqvB}[1]{\Big \langle #1 \Big\rangle}

\newcommand{\inprod}{\!\cdot\!}
\newcommand{\ol}{\overline}

\newcommand{\os}{\overset}

\newcommand{\eq}[1]{(\ref{eq:#1})}
\newcommand{\lem}[1]{Lemma~\ref{lem:#1}}
\newcommand{\cor}[1]{Corollary~\ref{cor:#1}}
\newcommand{\thr}[1]{Theorem~\ref{thr:#1}}

\newcommand{\con}[1]{Conjecture~\ref{con:#1}}
\newcommand{\pro}[1]{Proposition~\ref{pro:#1}}

\newcommand{\dfn}[1]{Definition~\ref{dfn:#1}}

\newcommand{\rem}[1]{Remark~\ref{rem:#1}}

\newcommand{\app}[1]{Appendix~\ref{app:#1}}
\newcommand{\sectn}[1]{Section~\ref{sec:#1}}

\newcommand{\lemt}[1]{\ref{lem:#1}}

\newcommand{\prot}[1]{\ref{pro:#1}}

\newcommand{\sect}[1]{\ref{sec:#1}}

\newcommand{\pend}{\hfill \thicklines \framebox(6.6,6.6)[l]{}}

\newenvironment{proof*}[1]{\noindent {\sc  #1} \rm}{\pend}
\newenvironment{keyword}[1]{ {\bf #1} \rm}{}

\newtheorem{theorem}{Theorem}[section]
\newtheorem{lemma}{Lemma}[section]

\newtheorem{proposition}{Proposition}[section]
\newtheorem{conjecture}{Conjecture}[section]
\newtheorem{remark}{Remark}[section]

\newtheorem{corollary}{Corollary}[section]
\newtheorem{definition}{Definition}[section]

\newenvironment{mylist}[1]{\begin{list}{}
{\setlength{\itemindent}{#1mm}}
{\setlength{\itemsep}{0ex plus 0.2ex}}
{\setlength{\parsep}{0.5ex plus 0.2ex}}
{\setlength{\labelwidth}{10mm}}
}{\end{list}}

\def\E{\hbox{\sf E}}

\newcommand{\setnewcounter} {
\setcounter{subsection}{0}
\setcounter{equation}{0}
\setcounter{figure}{0}
\setcounter{conjecture}{0}
\setcounter{assumption}{0}
\setcounter{question}{0}
\setcounter{definition}{0}
\setcounter{theorem}{0}
\setcounter{corollary}{0}
\setcounter{lemma}{0}
\setcounter{proposition}{0}
\setcounter{remark}{0}
}

\begin{document}
 \title{\Large \bf Partially state-dependent generalized Jackson network and its heavy traffic limit:\\ Nonstandard semimartingale approaches}

\author{Masakiyo Miyazawa, Tokyo University of Science}
\date{\today, V1\vspace{-2.2ex}}

\maketitle

\begin{abstract}
Stimulated by the nonstandard semimartingale approach of \cite{AtarMiya2026}, we incorporate state-dependent dynamics into the generalized Jackson network, GJN for short, and study its heavy-traffic limit. This state-dependence assumes that the time speeds of exogenous arrival and service processes are functions of the queue-length vector and routing transitions at each station are functions of the queue-length vector just before service completion at that station. We refer to this network as a \emph{state-dependent GJN}.

The aim of this paper is twofold. One is to introduce a mathematical model for the state-dependent GJN and discuss its basic properties. Another is to see what can be obtained about the heavy-traffic limit of its queue-length vector process by the nonstandard semimartingale approach. It turns out that this approach does not work well when its routing transitions are state-dependent. So, as the first step, we focus on the heavy-traffic limit when the routing transitions are state-independent, that is, the same as the standard GJN. We refer to this network as a \emph{partially state-dependent GJN}.

We derive the heavy-traffic limit as the solution of a stochastic differential equation, SDE for short, which is a semimartingale reflecting diffusion on the nonnegative orthant. Assuming Lipschitz type conditions for this SDE, we obtain uniquely in law the heavy-traffic limit for the partially state-dependent GJN (\thr{main-1}). This is a main result of this paper.

For the case of the state-dependent routing transitions, we refer it as a \emph{fully state-dependent GJN}. In this case, we take an alternative semimartingale approach which derives the heavy-traffic limit as the solution of a constrained martingale problem. This is a much harder problem. We only solve partly its technical problems, and conjecture a similar result to \thr{main-1}.
\end{abstract}

\keyword{Keywords:} queue-length vector, state-dependent arrivals and services, state-independent routing, state-dependent routing, heavy traffic, diffusion approximation, semi-martingale decomposition, generalized Jackson network

\section{Introduction}
\label{sec:introduction}
\setnewcounter

There are huge amounts of the literature on the heavy traffic limits of queues and their networks, where the heavy-traffic limit stands for the weak limit of the diffusion scaled queue-length vector process in heavy traffic. The generalized Jackson network (GJN for short) is a typical example for such a heavy-traffic analysis. Here, the entries of the queue-length vector are queue-lengths (including customers being served) at stations. In this paper, we will use the terminology, heavy-traffic limit, also for distributions and modeling primitives describing the networks, but, if the heavy-traffic limit is singly used, then it means that of the queue length or its vector.

We are interested in the state-dependent versions of queueing networks, where state-dependent means queue-length dependent. However, such state-dependent networks have been much less studied for the heavy-traffic analysis. There may be two reasons for this. One is a lack of a tractable model not only for analysis but also for application. Another is difficulty to apply the standard approach that is based on a fluid approximation and the central limit theorem. 

For not a network but a single server queue, \citet{AtarMiya2026} recently introduced the state-dependent version of the $GI/G/1$ queue, and demonstrated a new approach for deriving its heavy-traffic limit. This new approach is based on a nonstandard semimartingale decomposition for counting processes, introduced by \citet{DaleMiya2019}. The work \cite{AtarMiya2026} demonstrates its power to drive the heavy-traffic limit of a state-depndent single server queue, called the multi-level queue.

Stimulated by this work, we incorporate a similar state-dependent dynamics into the generalized Jackson network, GJN, and to study its heavy-traffic limit. We define state-dependence for three components, exogenous arrival processes, service processes and routing transitions in the following way. For exogenous arrival and service processes, the time speeds of those processes are functions of the queue-length vector. Routing transitions at each station is a function of the queue-length vector just before service completion at that stations. We refer to this network as a \emph{state-dependent GJN}.

The aim of this paper is twofold. One is to introduse a mathematical model for the state-dependent GJN and discuss its basic properties. Another is to see what can be obtained about the heavy-traffic limit of the state-dependent GJN by the semi-martingale approach of \cite{AtarMiya2026}. It turns out that this approach does not work well when its routing transitions are state-dependent. So, as the first step, in this paper, we focus on the heavy-traffic limit when the routing transitions are state-independent, that is, the same routing transitions as the standard GJN. We refer to this network as \emph{partially state-dependent GJN}.

In general, the heavy-traffic limit is obtained for a queueing network from its sequence. For the standard GJN, two different types of the sequence have been used. One is made by scaling the exogenous inter-arrival and service times while their distributions are fixed. The other is by changing those distributions. Although these sequences are different, their heavy-traffic limits are identical. In this paper, we take scaling for exogenous arrivals and services. This scaling is different from scaling their times themselves. For example, in our scaling, the total amount of work for each service is unchanged while its processing speed (called service speed) is changed. Similarly, time speed for exogenous arrivals (called arrival speed) is changed. Thus, our sequence can be considered to be made by a random time change.

We derive the heavy-traffic limit of its queue length vector as the solution of a stochastic differential equation, SDE for short. This shows that the heavy-traffic limit is a reflecting diffusion on the nonnegative orthant, which will be called a semimartingale reflecting diffusion, SRD for short. It should be noted that SRD is different from a semimartingale reflecting Brownian motion, SRBM for short, because of the state-dependence. This SRD is unique in law if the SDE has a unique weak solution, which is typically shown under Lipschitz type conditions. We assume such conditions, and uniquely obtain the heavy-traffic limit for the partially state-dependent GJN (\thr{main-1}). This is a main result of this paper.

For the case of the state-dependent routing transitions, we refer to its network as a \emph{fully state-dependent GJN}. In this case, the semimartingale approach used for the partially state-dependent GJN does not work. So, we consider an alternative approach which derives the heavy-traffic limit as the solution of a constrained martingale problem (see \dfn{c-maringale-p}). To this end, we use exponential type of the test functions which have been used in the so called BAR approach (e.g., see \cite{BravDaiMiya2017,BravDaiMiya2025,KobaMiyaSaku2026}). We partly solve technical problems to derive the heavy-traffic limit by this approach, but many problems remain unsolved. Thus, we conjecture major results including a similar result to \thr{main-1}. We leave their proofs in future study.

In the literature, there are some attempts for the heavy-traffic limits of state-dependent queueing networks, which assume different state-dependent dynamics for arrival and service processes. Among them, \citet{Yama1995} also uses a semimartingale for another variant of a partially state-dependent GJN. He assumes that counting processes for exogenous arrivals and service completions depend only on the queue lengths at their own stations and have stochastic intensities while its routing transitions are state-independent. The advantage of Yamada's network is that semi-martingale decompositions are immediately obtained from Doob-Meyer decomposition. However, those stochastic intensities are just assumed to exist, and it is unclear what dynamics are used for the state-dependence except for the case that the counting processes for exogenous arrivals and service completions at each station are state-dependent Poisson processes. Thus, this network is essentially useful for applications only when the stochastic intensities are obtained explicitly, typically, the queue-length vector process is a reflecting birth-and-death process studied by \citet{MandPats1995,MandPats1998}.

This paper is made up by seven sections. In \sectn{S-SD}, we introduce the sequence of the state-dependent GJN's indexed by $n \ge 1$, which include the partially and fully ones, and describe it as a strong Markov process. \sectn{preliminary} prepares preliminary results and tools for deriving the heavy-traffic limit. \sectn{partially-SD} focuses on the partially state-dependent GJN, and presents \thr{main-1}. The proof of this theorem is given in \sectn{main-1}, based on Propositions \prot{Sgn-C-tight} and \prot{Sgn-limit}. These propositions are proved in \sectn{p-proposition}. As for the fully state-dependent GJN, an alternative semimartingale approach are considered and a similar result to \thr{main-1} is conjectured in \sectn{challenge}. Finally, some of future studies are discussed in \sectn{concluding}.

\subsection*{Notations}
\label{sec:notation}\setnewcounter

We here introduce notations of this paper, which basically follow the notation system of \cite{AtarMiya2026}. We denote by $\dd{Z}$, $\dd{Z}_{+}$, $\dd{N}$, $\dd{R}$, $\dd{R}_{+}$ and $\dd{R}_{-}$, the sets of integers, nonnegative integers, positive integers, real numbers, nonnegative real numbers and nonpositive real numbers, respectively. Let $\dd{V}$ be a finite dimensional real vector space with the Euclidean norm, then its Borel field $\sr{B}(\dd{V})$ is defined as the minimum $\sigma$-field on $\dd{V}$ which contains all open subsets of $\dd{V}$. For example, $\dd{R}^{K}$ and $\dd{R}_{+}^{K}$ for a positive integer $K$ are typical examples of $\dd{V}$ in this paper.

Continuous-time stochastic process are defined on the time domain $\dd{T} \equiv \dd{R}_{+}$. Let $\dd{F} \equiv \{\sr{F}_{t}; t \in \dd{T}\}$ be a right-continuous filtration on probability space $(\Omega,\sr{F},\dd{P})$, and its stochastic basis is defined as $(\Omega, \sr{F}, \dd{F}, \dd{P})$. On this stochastic basis, a continuous-time stochastic processes with state space $\dd{V}$ is defined as a measurable function from measurable space $(\dd{T} \times \Omega, \sr{B}(\dd{T}) \otimes \sr{F})$ to $(\dd{V},\sr{B}(\dd{V}))$.

Continuous-time stochastic process $X \equiv \{X(t); t \ge 0\}$ is said to be $\dd{F}$-adapted (or simply adapted) if $\{X(t) \in B\} \in \sr{F}_{t}$ for all $t \in \dd{T}$ and all $B \in \sr{B}(\dd{V})$. Denote by $\sr{C}(\dd{T},\dd{V})$ and $\sr{D}(\dd{T},\dd{V})$ the sets of all continuous-time $\dd{F}$-adapted stochastic processes whose sample paths are continuous, respectively, right-continuous with left limits, and those sets are endowed with  the topology of uniform convergence on compacts, respectively, the $J_1$ topology (see \cite{JacoShir2003,Kall2001} for the details of this terminology).

The subset $\sr{O}$ (or $\sr{P}$) of $\sr{B}(\dd{T}) \otimes \sr{F}$ is said to be an optional (a predictable) $\sigma$-field if it is the minimum $\sigma$-field generated by all members in $\sr{C}(\dd{T},\dd{V})$ ($\sr{D}(\dd{T},\dd{V})$, respectively). It can be shown that $\sr{P} \subset \sr{O}$ (e.g., see \cite[Section 3.2]{ChunWill1990}). A continuous-time stochastic process is said to be optional (or predictable) if it is $\sr{O}$-measurable ($\sr{P}$-measurable). It can be shown that $\sr{P}$ is also generated by all left-continuous $\dd{F}$-adapted processes (see Lemma 25.1 of \cite{Kall2001}). In this paper, the choice of the filtration $\dd{F}$ is crucially important to see the predictability of counting processes (see \rem{predict-Nedij}).

Denote by $\sr{C}^{\uparrow}(\dd{T},\dd{R}_{+})$ (resp., $\sr{D}^{\uparrow}(\dd{T},\dd{R}_{+})$) the members of $\sr{C}(\dd{T},\dd{R}_{+})$ (resp., $\sr{D}(\dd{T},\dd{R}_{+})$)
that are nondecreasing and start at $0$. Throughout the paper, continuous-time stochastic processes are assumed to be optional unless stated otherwise.

For $\sr{A} \subset \sr{F}$, denote by $\sigma(\sr{A})$ the smallest $\sigma$-field on $\Omega$ which contains all elements in $\sr{A}$. For a process $X$ whose sample path is in $\sr{D}(\dd{T},\dd{V})$, denote by $\sigma(X)$ the smallest $\sigma$-field on $\Omega$ which contains all the events generated by $X$, and let $\sr{F}^{X}_{t} = \sigma(\{X(s); s \in [0,t]\})$ for $t \ge 0$, then $\dd{F}^{X} \equiv \{\sr{F}^{X}_{t}; t \ge 0\}$ is called a filtration generated by the process $X$. A nonnegative-valued random variable $\tau$ is called an $\dd{F}$-stopping times (or simply a stopping time) if $\{\tau \le t\} \in \sr{F}_{t}$ for all $t \in \dd{T}$. For a stopping time $\tau$, stopped $\sigma$-fields $\sr{F}_{\tau}$ and $\sr{F}_{\tau-}$ are defined as
\begin{align*}
  \sr{F}_{\tau} = \{A \in \sr{F}; A \cap \{\tau \le t\} \in \sr{F}_{t}, t \in \dd{T}\}, \quad \sr{F}_{\tau-} = \sigma\big(\sr{F}_{0} \cup \{A \cap \{t < T\}; A \in \sr{F}_{t}; t \in \dd{T}\}\big).
\end{align*}
We will frequently use the following facts.
\begin{lemma}[1.1.4 of \cite{JacoShir2003}]
\label{lem:s-time}
If $\tau$ is an $\dd{F}$-stopping time, then $\sr{F}_{\tau-} \subset \sr{F}_{\tau}$, and $\tau$ is $\sr{F}_{\tau-}$-measurable.
\end{lemma}

We denote a vector by a boldface letter, and consider it as a column vector unless stated otherwise. For example, $\vc{a} \in \dd{R}^{K}$ is a real-valued $K$-dimensional vector whose $i$-th entry is denoted by $a_{i}$. The inner product of the vectors $\vc{a}, \vc{b} \in \dd{R}^{K}$ is denoted by $\vc{a} \cdot \vc{b} \equiv \sum_{i \in \sr{K}} a_{i} b_{i}$.

Denote the Euclidean norm of $\vc{x} \in \dd{R}^{K}$ by $\|\vc{x}\|$.
For $\vc{X} \in \sr{D}(\dd{T},\dd{R}^{K})$, $\delta > 0$ and $T \in \dd{T}$, define
\begin{align*}
 & \Delta \vc{X}(t) =\vc{X}(t)-\vc{X}(t-),\qquad t > 0,\\
 & w_T(\vc{X},\delta ) =\sup\{\|\vc{X}(t)-\vc{X}(s)\|:s,t \in [0,T],|s-t|\le\delta \},\\
 & \|\vc{X}\|^*_T =\sup\{\|\vc{X}(t)\|:t \in [0,T]\}.
\end{align*}
At time $0$, $\vc{X}$ may have a jump, but it can be included in $\vc{X}(0)$, so we always put $\vc{X}(0-) = \vc{X}(0)$ if $\vc{X}(0-)$ is necessary. 

For finite dimensional vector spaces $\dd{V}$ and $\dd{V}'$, let $D(\dd{V},\dd{V}')$ and $C(\dd{V},\dd{V}')$ be the sets of all measurable, respectively, continuous functions from $(\dd{V},\sr{B}(\dd{V}))$ to $(\dd{V}',\sr{B}(\dd{V}'))$. Let $C_{b}(\dd{V},\dd{V}')$ and $C_{0}(\dd{V},\dd{V}')$ be the subsets of $C(\dd{V},\dd{V}')$ such that every elements in them is bounded, respectively, has a compact support. Let $C^{k}(\dd{V},\dd{R})$ be the subset of $C(\dd{V},\dd{R})$ whose elements are $k$-times partially differentiable. In particular, let $C^{k}_{b}(\dd{V},\dd{R}) = C^{k}(\dd{V},\dd{R}) \cap C_{b}(\dd{V},\dd{R})$ and $C^{k}_{0}(\dd{V},\dd{R}) = C^{0}(\dd{V},\dd{R}) \cap C_{b}(\dd{V},\dd{R})$. These notations will be used for state-dependent functions and test functions for processes. A function $f \in C(\vc{V},\vc{V}')$ is said to be Lipschitz continuous if there is a constant $c > 0$ such that
\begin{align*}
  \|f(\vc{x}) - f(\vc{y})\| \le c \|\vc{x} - \vc{y}\|, \qquad \vc{x}, \vc{y} \in \dd{V}.
\end{align*}

Denote the convergence in distribution (or in law) by $\os{d}{\to}$, and denote by $\os{w}{\to}$ for random elements (random variables or processes) when their distributions converge in distribution, which we call a weak convergence.

Let $\{X_{n}; n \ge 1\}$ be a sequence of processes whose sample paths are in $\sr{D}(\dd{T},\dd{V})$. Since $\dd{V}$ is a separable metric space, we have two fundamental convergence theorems for processes for $X_{n}$. By Skorohod coupling (Theorem 4.30 of \cite{Kall2001}), for processes $X_{n}$ and $X$, if $X_{n} \os{w}{\to} X$ as $n \to \infty$, then there exists a probability space with processes $\xi_{n} \os{d}{=} X_{n}$ and $\xi \os{d}{=} X$ such that $\xi_{n} \os{a.s.}{\to} \xi$, where $\os{d}{=}$ stands for equivalence in distribution, and $\os{a.s.}{\to}$ stands for almost surely convergence. By Helly's selection theorem (Theorem 5.19 of \cite{Kall2001}), for a sequence of probability measures $\pi_{n}$ on $\sr{D}(\dd{R}_{+},\dd{V})$, there is a subsequence $\{\pi_{n_{k}}; k \ge 1\}$ and a sub-probability measure $\pi$ such that $\pi_{n_{k}} \os{d}{\to} \pi$. 

A sequence of probability measures on $\sr{D}(\dd{T},\dd{V})$ is said to be tight if its every subsequence has a further subsequence whose weak limit is a probability measure on $\sr{D}(\dd{T},\dd{V})$. In particular, if this weak limit is a probability law of a continuous process, that is, a probability measure on $\sr{C}(\dd{T},\dd{V})$, then the sequence is said to be $C$-tight. Similarly, a sequence of random elements is said to be tight and $C$-tight, respectively, when the sequence of their probability measures is tight and $C$-tight.

The following lemma is a useful tool to show $C$-tightness.

\begin{lemma}[$\mbox{\cite[Proposition VI.3.26, p.\ 351]{JacoShir2003}}$]
\label{lem:C-tight}
A sequence of processes $\xi^{(n)}$ with sample paths in $\sr{D}(\dd{T},\dd{R}^{K})$ is $C$-tight if and only if the following two conditions hold:

\begin{enumerate}[(i)]
\item For every $T>0$, $\varepsilon>0$, there are $n_0$ and $k$ such that if $n>n_0$,
\begin{align*}
  \dd{P}(\|\xi^{(n)}\|^*_T>k)<\varepsilon;
\end{align*}
\item For every $T>0$, $\varepsilon>0$, $\eta>0$, there are $n_0>0$, $\theta>0$ such that if $n>n_0$,
\begin{align*}
  \dd{P}(w_T(\xi^{(n)},\theta)>\eta)<\varepsilon.
\end{align*}
\end{enumerate}
\end{lemma}

As for integrations, we use the following notations. 
\begin{align*}
  \int_{t_{1}}^{t_{2}} f(s) d\nu(s) = \lim_{\varepsilon \downarrow 0} \int_{t_{1}+\varepsilon}^{t_{2}+\varepsilon} f(s) d\nu(s), \quad \int_{t_{1}-}^{t_{2}-} f(s) d\nu(s) = \lim_{\varepsilon \downarrow 0} \int_{t_{1}-\varepsilon}^{t_{2}-\varepsilon} f(s) d\nu(s),
\end{align*}
as long as those limits exist. Similarly, $\int_{t_{1}-}^{t_{2}} f(s) d\nu(s)$ and $\int_{t_{1}}^{t_{2}-} f(s) d\nu(s)$ are defined.

\section{Sequence of state-dependent GJN's}
\label{sec:S-SD}
\setnewcounter

In this section, we introduce the state-dependent GJN and notations about it. As usual, we study the heavy traffic limit through the sequence of indexed state-dependent GJN's. For this index, we use positive integers. Recall that $\dd{N}$ is the set of all positive integers. For each $n \in \dd{N}$, the state-dependent GJN with index $n$ is called an $n$-th system. Then, heavy traffic conditions are given for this sequence, and we consider the heavy-traffic limit of the queue-length vector process under those conditions. Throughout this section, the index $n$ is fixed unless stated otherwise.

\subsection{Model description of the $n$-th state-dependent GJN}
\label{sec:model}

We assume the number of all the stations in the network is independent of its index, and denote it by $K$. Let $\sr{K} \equiv \{1,2,\ldots,K\}$ be the set of the indexes of the stations, and let $\sr{E} \subset \sr{K}$ be the set of the indexes of the stations which has exogenous arrivals. The outside of the network is considered as station $0$, and let $\ol{\sr{K}} = \{0\} \cup \sr{K}$. 

For the $n$-th system, let $L^{(n)}_{i} \equiv \{L^{(n)}_{i}(t); t \ge 0\}$ be the queue length including a customer being served at station $i$ for $i \in \sr{K}$, and let
\begin{align*}
  \vc{L}^{(n)}(t) = (L^{(n)}_{1}(t), L^{(n)}_{2}(t), \ldots, L^{(n)}_{K}(t)), \qquad t \in \dd{T}.
\end{align*}
We call $\vc{L}^{(n)}(t)$ a queue-length vector at time $t$, and refer to $\vc{L}^{(n)} \equiv \{\vc{L}^{(n)}(t); t \in \dd{T}\}$ as a queue-length vector process.
By our convention, if there are arrivals and service completions at time $0$, then they are included in $\vc{L}^{(n)}(0)$ and not counted as arrivals and service completions at time $0$, respectively. The state space of $\vc{L}^{(n)}$ is $\dd{Z}_{+}^{K}$. For convenience, we let
\begin{align*}
  \dd{L} = \{\vc{\ell} \in \dd{Z}^{K}; \ell_{i} \ge 0, i \in \sr{K}\}, \qquad \dd{S} = \dd{R}_{+}^{K} \equiv \{\vc{u} \in \dd{R}^{K}; u_{i} \ge 0, i \in \sr{K}\}.
\end{align*}
These can be considered as examples of the vector space $\dd{V}$.

The collection of the queue-length vector process $\vc{L}^{(n)}$ for all $n \ge 1$ will be defined on an appropriately chosen stochastic basis $(\Omega,\sr{F}, \dd{F}, \dd{P})$. Because we will scale $\vc{L}^{(n)}(t)$ as $n^{-1/2}\vc{L}^{(n)}(nt)$ for heavy-traffic approximation, we enlarge the state space $\dd{L}$ to $\dd{S} \equiv \dd{R}_{+}^{K}$ in such a way that, for $\vc{\ell} \in \dd{L}$, if $\vc{L}^{(n)}(t) = \vc{\ell}$, then 
\begin{align}
\label{eq:L-u}
 \vc{L}^{(n)}(t) = \vc{u}, \qquad \qquad \vc{u} \in \dd{C}(\vc{\ell}), \ n \ge 1.
\end{align}
where 
\begin{align*}
  \dd{C}(\vc{\ell}) = \left\{ (v_{1},v_{2}, \ldots, v_{K}) \in \dd{S}; v_{i} \in (\ell_{j} - 1, \ell_{i}] \mbox{ for } \ell_{i} \ge 1 \mbox{ or } \ v_{i} = 0 \mbox{ for } \ell_{i} = 0, i\in \sr{K}\right\}.
\end{align*}
Note that $\dd{C}(\vc{\ell})$ is a $K$-dimensional cube in $\dd{S}$, and $\{\dd{C}(\vc{\ell}); \vc{\ell} \in\dd{L}\}$ is a partition of $\dd{S}$. 

We next define the exogenous arrival and service speeds as functions of the queue length vector $\vc{\ell} \in \dd{L}$. In general, a function of $\vc{\ell}$ is said to be \emph{state-dependent}, while it is said to be \emph{state-independent} if its is not a function of $\vc{\ell}$. Denote by $\sr{E}$ the set of stations which has exogenous arrivals, and let $\lambda^{(n)}_{i}(\vc{\ell})$ be an exogenous arrival speed for stations $i \in \sr{E}$ when the queue length vector is $\vc{\ell} \in \dd{L}$. For convenience, we define 
\begin{align}
\label{eq:laK-E}
  \lambda^{(n)}_{i}(\vc{\ell}) = 0, \qquad \vc{\ell} \in \dd{L}, i \in \sr{K} \setminus \sr{E}.
\end{align}
Thus, $\lambda^{(n)}_{i}(\vc{\ell})$ is defined for all $i$ in $\sr{K}$ and all $\vc{\ell} \in \dd{L}$. Let $\mu^{(n)}_{i}(\vc{\ell})$ be a service speeds at station $i \in \sr{K}$ when the queue-length vector is $\vc{\ell} \in \dd{L}$. If station $i$ is empty, then we define $\mu^{(n)}_{i}(\vc{\ell}) = 0$ for $\ell_{i} = 0$ because no customer is served at an empty station.

Similar to the enlargement of the state space of $\vc{L}^{(n)}$ from $\dd{L}$ to $\dd{S}$, we extend the domains of the exogenous arrival and service speeds from $\dd{L}$ to $\dd{S}$ in such a way that
\begin{align}
\label{eq:lamu-u}
  \lambda^{(n)}_{i}(\vc{u}) = \lambda^{(n)}_{i}(\vc{\ell}), \qquad \mu^{(n)}_{i}(\vc{u}) = \mu^{(n)}_{i}(\vc{\ell}), \qquad \vc{u} \in \dd{C}(\vc{\ell}), \ \vc{\ell} \in\dd{L}, \ i \in \sr{K}, \ n \ge 1.
\end{align}
To describe the queue-length vector process $\vc{L}^{(n)}$ and these primitive data \eq{lamu-u}, we introduce the following notations for $i \in \sr{K}$.
\begin{align*}
 & \dd{L}_{i0} = \{\vc{\ell} \in \dd{L}; \ell_{i} = 0\}, \quad \dd{L}_{i+} = \{\vc{\ell} \in \dd{L}; \ell_{i} \ge 1\}, \quad \dd{L}_{0} = \cup_{k \in \sr{K}} \dd{L}_{k0}, \quad \dd{L}_{+} = \dd{L} \setminus \dd{L}_{0},\\
 &\dd{S}_{i0} = \{\vc{u} \in \dd{S}; u_{i} = 0\}, \quad\dd{S}_{i+} = \{\vc{u} \in \dd{S}; u_{i} > 0\}, \quad\dd{S}_{0} = \cup_{i \in \sr{K}}\dd{S}_{i0}, \quad \dd{S}_{+} = \dd{S} \setminus \dd{S}_{0}. 
\end{align*}
Note that $\dd{S}_{0}$ and $\dd{S}_{+}$ are the boundary and interior of $\dd{S}$, respectively. From the definition of $\mu^{(n)}_{i}$, $\mu^{(n)}_{i}(\vc{u}) = 0$ for $\vc{u} \in \dd{S}_{i0}$.

We assume the following conditions.
\begin{mylist}{3}
\item [(\sect{S-SD}.a)] For each $n \ge 1$ and $i \in \sr{K}$, $\lambda^{(n)}_{i}$ and $\mu^{(n)}_{i}$ are measurable functions from $\dd{S}$ to $\dd{R}_{+}$ and satisfy the following conditions. For each fixed $n \ge 1$,
 \begin{align*}
  & \lambda^{(n)}_{\sup,i} \equiv \sup_{\vc{u} \in \dd{S}} \lambda^{(n)}_{i}(\vc{u}) < \infty, \qquad \lambda^{(n)}_{\inf,i} \equiv \inf_{\vc{u} \in \dd{S}} \lambda^{(n)}_{i}(\vc{u}) > 0, \qquad i \in \sr{E},\\
  & \mu^{(n)}_{\sup,i+} \equiv \sup_{\vc{u} \in\dd{S}_{i+}} \mu^{(n)}_{i}(\vc{u}) < \infty \qquad \mu^{(n)}_{\inf,i+} \equiv \inf_{\vc{u} \in\dd{S}_{i+}} \mu^{(n)}_{i}(\vc{u}) > 0, \qquad i \in \sr{K}.
 \end{align*}
\end{mylist}

The exogenous arrival and service speeds are basic data for constructing whole arrival and service processes. For constructing these processes, we first introduce renewal processes which generate the exogenous arrivals and service completions at each station.
Let $T_{A,i}(0)$ for $i \in \sr{E}$ and $T_{S,i}(0)$ for $i \in \sr{K}$ be positive random variables, and let $\{T_{A,i}(k); k \ge 1\}$ for $i \in \sr{E}$ and $\{T_{S,i}(k); k \ge 1\}$ for $i \in \sr{K}$ be the sequences of positive random variables. For station $i \in \sr{E}$, define $A_{i}$ as
\begin{align*}
  & A_{i}(t) = \inf\Big\{k \ge 0; t < \sum_{\ell=0}^{k} T_{A,i}(\ell) \Big\}, \qquad t \ge 0, \ i \in \sr{E}.
\end{align*}
Obviously, $A_{i}$ is the counting process whose $k$-th counting instant is $\sum_{\ell=0}^{k-1} T_{A,i}(\ell)$ for $k \ge 1$. Similarly, for station $i \in \sr{K}$, define $S_{i}$ as
\begin{align*}
  S_{i}(t) = \inf\Big\{k \ge 0; t < \sum_{\ell=0}^{k} T_{S,i}(\ell) \Big\}, \qquad t \ge 0, \ i \in \sr{K}.
\end{align*}
Note that $A_{i}(0) = S_{i}(0) = 0$ because $T_{A,i}(0) > 0$ and $T_{S,i}(0) > 0$.

These counting processes are commonly used for all the indexed state-dependent networks. Assume the following conditions for them.

\begin{mylist}{3}
 \item [(\sect{S-SD}.b)] $A_{i}$ for $i \in \sr{E}$ and $S_{i}$ for $i \in \sr{K}$ are delayed renewal processes and independent of each other. Namely, for $i \in \sr{E}$, $T_{A,i}(k) > 0$, $k=1,2,\ldots$ are $i.i.d.$ random variables, while $T_{A,i}(0) > 0$ is independent of $T_{A,i}(k)$ for $k \ge 1$. Similar {independence is} assumed for $T_{S,i}(k)$ for $i \in \sr{K}$ and $k=0,1,\ldots$.
 
 \item [(\sect{S-SD}.c)]  Denote by $T_{A,i}$ for $i \in \sr{E}$ and $T_{S,i}$ for $i \in \sr{K}$ random variables subject to the common distributions of $T_{A,i}(k)$ and $T_{S,i}(k)$ for $k \ge 1$, respectively. These $T_{A,i}$ and $T_{S,i}$ have unit means and finite second moments, namely,
 \begin{align}
  \label{eq:moment-c}
  & \dd{E}[T_{A,i}] = 1, \ \; \dd{E}[(T_{A,i})^{2}] < \infty, \ \; i \in \sr{E}, \quad \dd{E}[T_{S,i}]= 1, \ \; \dd{E}[(T_{S,i})^{2}] < \infty, \ \; i \in \sr{K}.
 \end{align}
 while $T_{A,i}(0)$ and $T_{S,i}(0)$ do not necessarily have the same distributions as $T_{A,i}$ and $T_{S,i}$, respectively, but have finite means and variances. Denote the variances of $T_{A,i}$ and $T_{S,i}$ by $\sigma_{A,i}^{2}$ and $\sigma_{A,i}^{2}$, respectively. Namely,
\begin{align*}
  \sigma_{A,i}^{2} = \dd{E}[(T_{A,i} - 1)^{2}], \quad i \in \sr{E}, \qquad \sigma_{S,j}^{2} = \dd{E}[(T_{S,j} - 1)^{2}], \quad j \in \sr{K},
\end{align*}
which are finite by \eq{moment-c}.
\end{mylist}

From the renewal processes $A_{i}$ for $i \in \sr{E}$ and $S_{i}$ for $i \in \sr{K}$, we generate counting processes for exogenous arrivals and service completions. Assume tentatively that the queue-length vector process $\vc{L}^{(n)}$ on the time domain $\dd{T}$ is well defined, then we define nonnegative-valued processes $U^{(n)}_{i}$ and $V^{(n)}_{j}$ as
\begin{align}
\label{eq:UVni-1}
\begin{split}
  & U^{(n)}_{i}(t) = \int_{0}^{t} \lambda^{(n)}_{i}(\vc{L}^{(n)}(s)) ds, \\
  & V^{(n)}_{i}(t) = \int_{0}^{t} \mu^{(n)}_{i}(\vc{L}^{(n)}(s)) ds,
\end{split}
  \qquad i \in \sr{K}, \quad t \ge 0.
\end{align}
Note that $U^{(n)}_{i}(t)$ for $i \in \sr{E}$ and $V^{(n)}_{i}(t)$ for $i \in \sr{K}$ are the actual times that station $i$ spent for exogenous arrivals and services, respectively, up to time $t \ge 0$, while $U^{(n)}_{i}(t) = 0$ for $i \in \sr{K} \setminus \sr{E}$ by the definition \eq{laK-E} of $\lambda^{(n)}_{i}$. For convenience, denote by $\vc{U}^{(n)}(t)$ and $\vc{V}^{(n)}(t)$ the vectors whose $i$-th entry is $U^{(n)}_{i}(t)$ and $V^{(n)}_{i}(t)$, respectively.

We then define the counting processes for exogenous arrivals and service completions at stations as
\begin{align}
\label{eq:Nnei}
 & N^{(n)}_{e,i}(t) = \begin{cases}
A_{i}(U^{(n)}_{i}(t)), \quad & i \in \sr{E},\\
0  & i \in \sr{K} \setminus \sr{E},
\end{cases} \qquad t \ge 0,\\
\label{eq:Nndi}
 & N^{(n)}_{d,i}(t) = S_{i}(V^{(n)}_{i}(t)), \quad i \in \sr{K}, \qquad t \ge 0,
\end{align}
Note that $N^{(n)}_{e,i}(0) = N^{(n)}_{d,i}(0) = 0$ because $A_{i}(0) = S_{i}(0) = 0$. For $k \ge 1$ and $i \in \sr{E}$, let $t^{(n)}_{e,i}(k)$ be the $k$-th counting time of $N^{(n)}_{e,i}$. Similarly, for $i \in \sr{K}$, let $t^{(n)}_{d,i}(k)$ be the $k$-th counting time of $N^{(n)}_{d,i}$. They are the times when station $i$ has the $k$-th exogenous arrivals for $i \in \sr{E}$ and the $k$-th service completion for $i \in \sr{K}$, respectively.

Arrivals and/or service completions may simultaneously occur in the network. In such cases, we assume the following arrival first rule at each station (see \cite{KobaMiyaSaku2026} for the arrival first rule for a single queue).

\begin{mylist}{3}
\item [(\sect{S-SD}.d)] If a service and/or arrivals simultaneously occur at station for $i \in \sr{K}$, then an exogenous arrival is first counted and then service completions and internal arrivals caused by them are counted in the order of the indexes of the stations.
\end{mylist}
\begin{remark}
\label{rem:(2.d)}
Under the assumption (\sect{S-SD}.d), we need intermediate states for the queue-length vector at those simultaneous instants to precisely describe its dynamics (e.g., see Section 4.1 of \cite{Miya2025} for the definition of the intermediate state). However, the intermediate changes of the queue-length at each station are at most $K+1$ for arrivals and at most $1$ for service completion, so they are negligible under the heavy-traffic limiting operations. Because of this, we consider those simultaneous changes as if they occur separately. This greatly simplifies the description of the queue-length vector process, and can be legitimated under the heavy-traffic limit.
\pend \end{remark}
\begin{mylist}{3}
\item [(\sect{S-SD}.e)] For the $n$-th system, denote by $\Psi^{(n)}_{d,i}(m, \vc{\ell})$ the station including the outside as station $0$ to which a customer is routed from station $i \in \sr{K}$ just after its $m$-th service completion when the queue-length vector is $\vc{\ell} \in \dd{L}_{i+}$ just before this routing transition. Then, it is assumed that, for each $n \ge 1$, $i \in \sr{K}$ and $\vc{\ell} \in \dd{L}$, 
\begin{align*}
  \{\Psi^{(n)}_{d,i}(m,\vc{\ell}); m \in \dd{N}\} \; \mbox{ is the set of $i.i.d.$ radom variables},
\end{align*}
which independent of everything else. To exclude a trivial case, it is assumed that
\begin{align}
\label{eq:non-tri-Psi}
  \dd{P}[\Psi^{(n)}_{d,i}(m, \vc{L}(t^{(n)}_{d,i}(m)-)) = j] > 0, \qquad \forall n \ge 1, \ \forall j \in \sr{K} \setminus \sr{E}, \ \exists m \in \dd{N}, \ \exists i \in \sr{K}.
\end{align}
In particular, if $\Psi^{(n)}_{d,i}(m,\vc{\ell})$ does not depend on $\vc{\ell}$, then we denote it by $\Psi^{(n)}_{i}(m)$, and the $n$-th system is said to have a \emph{state-independent routing}.
\end{mylist}

Let us introduce notations for the distributions of the routing transitions. Since these distributions do not depend on the number of service completions $m$, define $q^{(n)}_{ij}(\vc{\ell})$ as
\begin{align}
\label{eq:qnij}
  q^{(n)}_{ij}(\vc{\ell}) = \dd{P}[\Psi^{(n)}_{d,i}(m,\vc{\ell}) = j], \qquad \vc{\ell} \in \dd{S}_{i+}.
\end{align}
Similarly to $\lambda^{(n)}_{i}(\vc{u})$ and $\mu^{(n)}_{i}(\vc{u})$, the domain of $q^{(n)}_{ij}$ is extended from $\dd{N} \times \dd{L}_{i+}$ to $\dd{N} \times \dd{S}_{i+}$. Namely, $q^{(n)}_{ij}(\vc{\ell})$ for $\vc{u} \in \dd{L}_{i+}$ is extended to $q^{(n)}_{ij}(\vc{u})$ for $\vc{u} \in \dd{S}_{i+}$. In particular, if the routing transitions are state-independent, then $q^{(n)}_{ij}(\vc{\ell})$ is simply written as $p^{(n)}_{ij}$. In this case, by the assumption \eq{non-tri-Psi},
\begin{align}
\label{eq:non-tri-P}
  p^{(n)}_{ij} > 0, \qquad \exists i \in \sr{K}, \ \forall j \in \sr{K} \setminus \sr{E}.
\end{align}

Based on the assumption (\sect{S-SD}.e), we define counting processes for routing transitions of customers just after their service completions. For $i \in \sr{E}$ and $j \in \ol{\sr{K}}$, let $N^{(n)}_{q,ij}(t)$ be the number of the customers who are routed from station $i$ to $j$ up to time $t \ge 0$, then it is defined as
\begin{align}
\label{eq:Nndij}
  N^{(n)}_{q,ij}(t) = \!\! \sum_{m=1}^{N^{(n)}_{d,i}(t)} 1(\Psi^{(n)}_{d,i}(m,\vc{L}^{(n)}(t^{(n)}_{i,d}(m)-)) = j), \quad t \ge 0, \ i \in \sr{K}, \ j \in \ol{\sr{K}}.
\end{align}
In particular, when the routing transitions at station $i$ is state-independent, we denote $N^{(n)}_{q,ij}$ by $N^{(n)}_{p,ij}$. Obviously,
\begin{align}
\label{eq:Nnij}
 N^{(n)}_{p,ij}(t) & = \int_{0}^{t} 1(\Psi^{(n)}_{i}(N^{(n)}_{d,i}(s)) = j) dN^{(n)}_{d,i}(s), \quad t \ge 0, \ i \in \sr{K}, \ j \in \ol{\sr{K}}.
\end{align}

Return to the state-dependent routing case, then the queue-length vector process $\vc{L}^{(n)}$ must satisfy
\begin{align}
\label{eq:flow-1}
 & L^{(n)}_{i}(t) = L^{(n)}_{i}(0) + N^{(n)}_{e,i}(t) + \sum_{j \in \sr{K}} N^{(n)}_{q,ji}(t) - N^{(n)}_{d,i}(t), \quad t \in \dd{T}, \ i \in \sr{K}.
\end{align}
Note that \eq{flow-1} is nonlinear equations of $\vc{L}^{(n)}$ because the counting processes $N^{(n)}_{e,i}(t)$, $N^{(n)}_{q,ji}(t)$ and $N^{(n)}_{d,i}(t)$ are functions of $\{\vc{L}^{(n)}(s); s \in [0,t]\}$.

We now have the following primitive data for describing the $n$-th state-dependent GJN.
\begin{align}
\label{eq:primitive}
\begin{split}
 & T_{A,i} \equiv \{T_{A,i}(k); k \ge 0 \}, \quad i \in \sr{E}, \quad \{\lambda^{(n)}_{i}(\vc{u}); \vc{u} \in \dd{S}\}, \quad  i \in \sr{K},\\
 & T_{S,i} \equiv \{T_{S,i}(k); k \ge 0\}, \quad \mu^{(n)}_{i} \equiv \{\mu^{(n)}_{i}(\vc{u});\vc{u} \in \dd{S}\}, \quad  i \in \sr{K}, \\
 & \{\Psi^{(n)}_{d,i}(m,\vc{u}); m \in \dd{N}, \vc{u} \in \dd{S}_{i+}\}, \quad L^{(n)}_{i}(0), \quad  i \in \sr{K}.
\end{split} 
\end{align}

In the data \eq{primitive}, random elements are functions on the sample space $\Omega$, and they are called \emph{modeling primitives}. Similarly to Lemma 2.3 of \cite{KobaMiyaSaku2026}, we can prove the following lemma, inductively constructing $\vc{L}^{(n)}$ tracing the times when either $N^{(n)}_{e,i}$ or $N^{(n)}_{d,j}$ is increased (see \lem{Rned-induction} and \app{Rned-induction} for details about this construction).
\begin{lemma}
\label{lem:Ln-unique}
For the $n$-th state-dependent GJN, assume that the modeling primitives in \eq{primitive} are given, then \eq{flow-1} has a unique solution $\vc{L}^{(n)}$ for each fixed modeling primitives.
\end{lemma}

By \lem{Ln-unique}, the queue length vector process $\vc{L}^{(n)}$ uniquely exists, so we can define the following network models.

\begin{definition}\rm
\label{dfn:SD-GJN}
(i) We refer to the queueing  network satisfying the conditions (\sect{S-SD}.a)--(\sect{S-SD}.e) as a state-dependent generalized Jackson network, \emph{state-dependent GJN} for short.\\
(ii) The state-dependent GJN is said to be a \emph{partially state-dependent GJN} if the routing transitions are \emph{state-independent} at all the stations.\\
(iii) The state-dependent GJN is said to be a \emph{fully state-dependent GJN} if there is a station at which the routing transitions are state-dependent.
\end{definition}

\subsection{Description by a Markov process}
\label{sec:Markov}

In \sectn{model}, we have constructed the counting processes $N^{(n)}_{e,i}$, $N^{(n)}_{d,i}$ and $N^{(n)}_{q,ij}$ and the queue-length vector process $\vc{L}^{(n)}$ for describing the $n$-th state-dependent-GJN, using  the primitive data \eq{primitive} and \lem{Ln-unique}. Recall that the index $n$ is fixed throughout \sectn{S-SD}. 

Although the queue-length vector process $\vc{L}^{(n)}$ is determined by the primitive data, $\vc{L}^{(n)}$ itself is not a Markov process. To describe the state-dependent GJN by a Markov process, we supplement $\vc{L}^{(n)}(t)$ by the vectors of nominal residual remaining times $R^{(n)}_{e,i}$ and $R^{(n)}_{d,i}$ for exogenous arrivals, where those residual times are defined as
\begin{align}
\label{eq:Rnedi}
\begin{split}
 & R^{(n)}_{e,i}(t) = \sum_{k=0}^{N^{(n)}_{e,i}(t)} T_{A,i}(k) - U^{(n)}_{i}(t), \\
 & R^{(n)}_{d,i}(t) = \sum_{k=0}^{N^{(n)}_{e,i}(t)} T_{A,i}(k) - V^{(n)}_{i}(t),
\end{split} \qquad t \ge 0, \ i \in \sr{K}.
\end{align}
Note that $R^{(n)}_{e,i} \equiv 0$ for $i \in \sr{K} \setminus \sr{E}$ because $N^{(n)}_{e,i} \equiv 0$. Let $\vc{R}^{(n)}_{e}(t)$ and $\vc{R}^{(n)}_{d}(t)$ be the $K$-dimensional vector whose $i$-th entries are $R^{(n)}_{e,i}(t)$ and $R^{(n)}_{d,i}(t)$, respectively.

Instead of the definition \eq{Rnedi}, we can prove the following fact.
\begin{lemma}
\label{lem:Rned-induction}
$\vc{R}^{(n)}_{e}$ and $\vc{R}^{(n)}_{d}$ can be inductively defined by the primitive data \eq{primitive}, and define $N^{(n)}_{d,i}$, $N^{(n)}_{e,i}$, $U^{(n)}_{i}$ and $V^{(n)}_{i}$ by the following equations.
\begin{align}
\label{eq:Nnedi}
\begin{split}
 & N^{(n)}_{e,i}(t) = \sum_{s \in (0,t]} 1(R^{(n)}_{e,i}(s-) = 0) 1(i \in \sr{E}),\\
 & N^{(n)}_{d,i}(t) = \sum_{s \in (0,t]} 1(R^{(n)}_{d,i}(s-) = 0), 
\end{split} \qquad \; t \ge 0, \ i \in \sr{K},\\
\label{eq:UVni-2}
\begin{split}
 & U^{(n)}_{i}(t) = \sum_{k=0}^{N^{(n)}_{e,i}(t)} T_{A,i}(k) - R^{(n)}_{e,i}(t),\\
 & V^{(n)}_{i}(t) = \sum_{k=0}^{N^{(n)}_{d,i}(t)} T_{S,i}(k) - R^{(n)}_{d,i}(t),
\end{split} \qquad \; t \ge 0, \ i \in \sr{K}. 
\end{align}
\end{lemma}

It is not hard to prove this lemma by inductively constructing $\vc{R}^{(n)}_{e}$ and $\vc{R}^{(n)}_{d}$ as piecewise deterministic processes, but we prove it in \app{Rned-induction} because of its importance for our arguments. Note that $N^{(n)}_{q,i,j}(t)$'s cannot be defined by $\vc{R}^{(n)}_{e}$ and $\vc{R}^{(n)}_{d}$, but they can be defined using $N^{(n)}_{d,i}(t)$ and the primitive data $\{\Psi^{(n)}_{d,i}(m,\vc{u}); m \in \dd{N}, \vc{u} \in \dd{S}_{i+}\}$ for $i \in \sr{K}$. Hence, $\vc{L}^{(n)}$ is constructed by $\vc{R}^{(n)}_{e}$, $\vc{R}^{(n)}_{d}$ and $\{\Psi^{(n)}_{d,i}; i \in \sr{K}\}$. On the other hand, $\{\Psi^{(n)}_{d,i}; i \in \sr{K}\}$ can be determined by $\vc{L}^{(n)}$ and $N^{(n)}_{d,i}$.

Taking these facts into account, we define process $\vc{X}^{(n)} \equiv \{\vc{X}^{(n)}(t); t \in \dd{T}\}$ by
\begin{align}
\label{eq:Xn}
  \vc{X}^{(n)}(t) = (\vc{L}^{(n)}(t), \vc{R}^{(n)}_{e}(t), \vc{R}^{(n)}_{d}(t)), \qquad t \in \dd{T},
\end{align}
and define filtration $\dd{F}^{(n)} \equiv \{\sr{F}^{(n)}_{t}; t \in \dd{T}\}$ by
\begin{align}
\label{eq:Fnt}
  \sr{F}^{(n)}_{t} = \sigma(\{\vc{X}^{(n)}(s); s \in [0,t]\}), \qquad t \in \dd{T},
\end{align}
where $\sigma(\{\vc{X}^{(n)}(s); s \in [0,t]\})$ is the sub-$\sigma$-field of $\sr{F}$ which is generated by all the events on $\{\vc{X}^{(n)}(s); s \in [0,t]\}$. $\dd{F}^{(n)}$ is said to be generated by process $\vc{X}^{(n)}$.

For $\vc{X}^{(n)}$ to be a Markov process, we note the following lemma. 

\begin{lemma}
\label{lem:primit-edij}
(i) $U^{(n)}_{i}$ and $V^{(n)}_{i}$ for $i \in \sr{K}$ are adapted to the filtration $\dd{F}^{(n)}$. (ii) $N^{(n)}_{e,i}(t), N^{(n)}_{d,i}(t)$ for $i \in \sr{K}$ and $N^{(n)}_{q,ij}(t)$ for $(i,j) \in \sr{K} \times \ol{\sr{K}}$ are $\sr{F}^{(n)}_{t-}$-measurable for $t \ge 0$.
\end{lemma}

This lemma is immediate from \eq{Nnedi} and \eq{UVni-2}. \lem{primit-edij} has the following corollary.

\begin{corollary}
\label{cor:predict-Nedij}
$N^{(n)}_{e,i}$, $N^{(n)}_{d,i}$ and $N^{(n)}_{q,ij}$ for $i \in \sr{K}$ are $\dd{F}^{(n)}$-predictable processes.
\end{corollary}
\begin{remark}
\label{rem:predict-Nedij}
It is notable that (ii) of \lem{primit-edij} does not hold if the filtration $\dd{F}^{(n)}$ is changed to the filtration generated by the processes:
\begin{align*}
  \vc{L}^{(n)}(t), N^{(n)}_{e,i}, N^{(n)}_{d,i}, \qquad i \in \sr{K}.
\end{align*}
Hence, \cor{predict-Nedij} does not hold under this filtration.
\pend \end{remark}

The proof of \cor{predict-Nedij} may look immediate from \lem{primit-edij}, but one must be careful here because, for an $\dd{F}$-adapted process $X$, the condition that $X(t)$ is $\sr{F}_{t-}$-measurable for $t \ge 0$ is necessary for $X$ to be predictable but not sufficient in general. So far, we prove this corollary in \app{predict-Nedij}.

Based on \lem{primit-edij}, we have the following lemma similarly to Lemma 2.4 of \cite{KobaMiyaSaku2026} because the path of $\vc{X}^{(n)}$ is the piecewise deterministic process which has partial derivatives from right.
\begin{lemma}
\label{lem:X-Markov}
$\vc{X}^{(n)}$ is a strong Markov process with respect to $\dd{F}^{(n)}$.
\end{lemma}

\section{Preliminary results and tools}
\label{sec:preliminary}
\setnewcounter

In this paper, we employ a semimartingale as a tool for deriving the heavy-traffic limit. Note that $L^{(n)}_{i}$ is a linear combination \eq{flow-1} of counting processes $N^{(n)}_{e,i}$, $N^{(n)}_{d,i}$ and $N^{(n)}_{q,ij}$. Since these counting processes are submartingales and predictable, $\vc{L}^{(n)}$ is a semimartingale but has no martingale component under the filtration $\dd{F}^{(n)}$ by the Doob-Meyer decomposition. On the other hand, if the filtration $\dd{F}^{(n)}$ is changed to the one generated by those counting processes themselves, then their Doob-Meyer decomposition of $\dd{F}^{(n)}$ is meaningful, but it is intractable for applications as argued about \citet{Yama1995}'s semimartingale approach in \sectn{introduction}. 

Recently, \citet{AtarMiya2026} introduced a different way to use semimartingale to overcome this problem based on the Daley-Miyazawa decomposition. In this section, we explain this decomposition approach, We first note basic facts about a martingale, a semimartingale and their quadratic variations. We also prepare key lemmas for deriving the heavy-traffic limit. The results of this section are not limited to the partially state-dependent GJN but also applicable to the state-dependent GJN in general.

\subsection{Multidimensional martingale and semimartingale}
\label{sec:multi-martingale}

We start with the definitions of martingale and semimartingale. Let $(\Omega,\sr{F},\dd{G},\dd{P})$ be a stochastic basis on the time domain $\dd{T} \equiv \dd{R}_{+}$, and let $M$ be an optional real-valued $\dd{G}$-adapted process, then $M$ is called a martingale if
\begin{align*}
  \dd{E}[|M(t)|] < \infty, \qquad \dd{E}[M(t)|\sr{G}_{t}] = M(s),\qquad \mbox{for any $s, t \in \dd{T}$ satisfying} \ s < t.
\end{align*}
Precisely, this $M$ should be called a $\dd{G}$-martingale, but we omit to specify the filtration $\dd{G}$ if it can be identified in context. $M$ is called a local martingale if there is an increasing sequence $\{\tau_{n}; n \ge 1\}$ of $\dd{G}$-stopping times such that $\lim_{n \to \infty} \tau_{n} = \infty$, which is called a localizing sequence, and $M^{\tau_{n}} \equiv \{M(t \wedge \tau_{n}); t \in \dd{T}\}$ is a martingale for each $n \ge 1$.

An optional real-valued $\dd{G}$-adapted process $X$ is called a semimartingale if there are a local martingale $M$ with $M(0)=0$ and an optional $\dd{G}$-adapted process $A$ which has a finite variation over each finite time interval such that
\begin{align}
\label{eq:X-SM}
  X(t) = X(0) + A(t) + M(t), \qquad t \in \dd{T}.
\end{align}
In particular, if $A$ of \eq{X-SM} is $\dd{G}$-predictable, $X$ is called a \emph{special semimartingale}.

A multidimensional real-valued stochastic process, that is, having the multidimensional state space, defined on stochastic basis $(\Omega,\sr{F},\dd{G},\dd{P})$ is called a multidimensional optional process if each of its entries is optional concerning the common filtration $\dd{G}$. Let $\vc{M}$ and $\vc{X}$ be multidimensional optional processes concerning $\dd{G}$, then $\vc{M}$ is called a martingale if its all entries are martingales concerning the common filtration $\dd{G}$, and $\vc{X}$ is called a semimartingale if its all entries are semimartingales whose martingale components are local martingales which have a common localizing sequence.

\subsection{Daley-Miyazawa decomposition}
\label{sec:DM-decomposition}

\citet{AtarMiya2026} proposed to apply a nonstandard semimartingale decomposition, called Daley-Miyazawa-decomposition, \emph{DM-decom-position} for short, for the diffusion approximation. This decomposition has three components, absolutely continuous process, martingale and extra components. Under the heavy traffic limit, they correspond to the integration of the drift, the integration by martingales and negligible terms, respectively. This is quite convenient for diffusion approximation. \citet{DaleMiya2019} obtain this decomposition for $R^{(n)}_{e,i} - N^{(n)}_{e,i}$ instead of $N^{(n)}_{e,i}$, and similarly for $N^{(n)}_{d,i}$ and $N^{(n)}_{q,ij}$ because counting processes $N^{(n)}_{e,i}$, $N^{(n)}_{d,i}$ and $N^{(n)}_{q,ij}$ are predictable by \cor{predict-Nedij}.

In this paper, we adopt this idea of \cite{AtarMiya2026}, originally from Lemma 2.1 of \cite{DaleMiya2019}, which is derived from a semimartingale decomposition for the piecewise continuous process whose discontinuous instants constitute a counting process of interest. We here present this lemma under slightly different conditions. Recall that all continuous time processes are assumed to be right-continuous with lefthand limits. We call a counting process $N$ \emph{orderly} if $\Delta N(t) \le 1$ for all $t \ge 0$ and if $N$ has finitely many counting times in each finite time interval.

\begin{lemma}
\label{lem:DM-SM}

Let $N \equiv \{N(t); t \ge 0\}$ with $N(0)=0$ be an orderly counting process, and let $t_{k} > 0$ be its $k$-th counting instant for $k \ge 1$, and let $Y \equiv \{Y(t); t \in \dd{T}\}$ be a piecewise continuous process whose discontinuous instants belong to the counting instants of $N$. Let $\dd{G} \equiv \{\sr{G}_{t}; t \ge 0\}$ be the filtration on $(\Omega,\sr{F})$ such that $N$ and $Y$ are adapted to $\dd{G}$. Assume the following conditions.
\begin{mylist}{3}
\item [(a)]  $\dd{E}[N(t)] < \infty$ for $t \ge 0$.
\item [(b)] $Y$ has a derivative $Y'(t)$ from right at all time $t \ge 0$.
\item [(c)] $\sup_{k \ge 1} \dd{E}[|\Delta Y(t_{k})|\,|\sr{G}_{t_{k}-}] < c$ holds almost surely for some constant $c > 0$.
\end{mylist}
Define continuous-time processes $M_{Y}$ and $D_{Y}$ as
\begin{align}
\label{eq:MD-Y}
  & M_{Y}(t) = \sum_{k=1}^{N(t)} (\Delta Y(t_{k}) - \dd{E}[\Delta Y(t_{k})|\sr{G}_{t_{k}-}]), \quad D_{Y}(t) = \sum_{k=1}^{N(t)} \dd{E}[\Delta Y(t_{k})|\sr{G}_{t_{k}-}], \quad t \in \dd{T},
\end{align}
then $M_{Y}$ is a $\dd{G}$-martingale, and $Y$ has the following decomposition.
\begin{align}
\label{eq:Y}
  Y(t) = Y(0) + \int_{0}^{t} Y'(s) ds + D_{Y}(t) + M_{Y}(t), \qquad t \ge 0.
\end{align}
\end{lemma}

\begin{remark}
\label{rem:DM-SM-1}
If $N$ is predictable, then $D_{Y}$ is predictable, and therefor $Y$ of \eq{Y} is a special martingale, that is, it is the Doob-Meyer decomposition whose bounded variation component is predictable. This is always the case for our applications of \lem{DM-SM}.
\pend \end{remark}
\begin{remark}
\label{rem:DM-SM-2}
Major differences of this lemma from Lemma 2.1 of \cite{DaleMiya2019} are of the following two points. (i) We do not assume that $N(t)$ is $\sr{G}_{t-}$-measurable, which is assumed in \cite{DaleMiya2019}. (ii) Instead of the assumption that $\dd{E}[|M_{Y}(t)|] < \infty$ in \cite{DaleMiya2019}, we assume the condition (iii) in \lem{DM-SM}. This is because the condition (a) and $\dd{E}[|M_{Y}(t)|] < \infty$ may not be sufficient for $M_{Y}$ to be a $\dd{G}$-martingale (see \app{DM-SM} for its detail).
\pend \end{remark}

This lemma is essentially the same as Lemma 2.1 of \cite{DaleMiya2019}, but, as discussed in \rem{DM-SM-2}, we need to show that the condition (c) is sufficient for $M_{Y}$ to be a martingale. So, we provide its proof in \app{DM-SM}.

\subsection{Applications to arrival and departure processes}
\label{sec:arrival-service}

In this subsection, we take the filtration $\dd{F}^{(n)}$ generated by $\vc{X}^{(n)} = (\vc{L}^{(n)},\vc{R}^{(n)}_{e},\vc{R}^{(n)}_{d})$, and consider decompositions similar to semi-martingale for the arrival and departure counting processes $N^{(n)}_{e,i}$ and $N^{(n)}_{d,i}$, applying \lem{DM-SM}.

Let $\zeta_{A,i}(k) = 1-T_{A,i}(k)$ and $\zeta_{S,i}(k) = 1-T_{S,i}(k)$, and define $M^{(n)}_{e,i}$ and $M^{(n)}_{d,i}$ as
\begin{align}
\label{eq:Mnedi}
 & M^{(n)}_{e,i}(t) = \sum_{k=1}^{N^{(n)}_{e,i}(t)} \zeta_{A,i}(k), \quad i \in \sr{E}, \quad M^{(n)}_{d,i}(t) = \sum_{k=1}^{N^{(n)}_{d,i}(t)} \zeta_{S,i}(k), \quad i \in \sr{K}, \; \ t \in \dd{T}.
\end{align}
Then, we have the following lemma.

\begin{lemma}
\label{lem:Mnedi-mar}
$M^{(n)}_{e,i}$ for $i \in \sr{E}$ and $M^{(n)}_{d,i}$ for $i \in \sr{K}$ are $\dd{F}^{(n)}$-martingales, and, for $t \in \dd{T}$,
\begin{align}
\label{eq:Nnei-d}
 & N^{(n)}_{e,i}(t) = \int_{0}^{t} \lambda^{(n)}_{i}(\vc{L}^{(n)}(s)) ds + M^{(n)}_{e,i}(t) + R^{(n)}_{e,i}(t) - T_{A,i}(0), \qquad i \in \sr{E},\\
\label{eq:Nndi-d}
 & N^{(n)}_{d,i}(t) = \int_{0}^{t} \mu^{(n)}_{i}(\vc{L}^{(n)}(s)) ds + M^{(n)}_{d,i}(t) + R^{(n)}_{d,i}(t) - T_{S,i}(0), \qquad i \in \sr{K}.
\end{align}
\end{lemma}

The decompositions \eq{Nnei-d} and \eq{Nndi-d} are referred to as \emph{DM-decompositions}. Note that $R^{(n)}_{e,i}(t) - T_{A,i}(0)$ and $R^{(n)}_{d,i}(t) - T_{S,i}(0)$ in them are not predictable, and we call them \emph{extra terms} in these decompositions. Similar decompositions have been used in \cite{AtarMiya2026,DaleMiya2019}. These decompositions are useful for the diffusion approximation because $R^{(n)}_{e,i}(t)$ and $R^{(n)}_{d,i}(t)$ are asymptotically negligible under the diffusion scaling.

\begin{proof}[Proof of \lem{Mnedi-mar}]
We only prove \eq{Nnei-d} and for $M^{(n)}_{e,i}$ to be a martingale because a similar proof can be done for \eq{Nndi-d} and $M^{(n)}_{d,i}$. We prove them by \lem{DM-SM}. To this end, let
\begin{align*}
  \sr{G}_{t} = \sr{F}^{(n)}_{t}, \quad N(t) = N^{(n)}_{e,i}, \quad Y(t) = N^{(n)}_{e,i}(t) - R^{(n)}_{e,i}(t), \quad t \in \dd{T}, \qquad t_{k} = t^{(n)}_{e,i}(k).
\end{align*}
Then, $Y'(t) = - \frac {d^{+}}{dt} R^{(n)}_{e,i}(t) = \lambda^{(n)}_{i}(\vc{L}^{(n)}(t))$ for $t \ge 0$, and $\Delta Y(t^{(n)}_{e,i}(k)) = 1 - T_{A,i}(k) = \zeta_{A,i}(k)$, which implies that
\begin{align}
\label{eq:|DY|-tnei}
 & \dd{E}[|\Delta Y(t^{(n)}_{e,i}(k))| \ \, | \sr{F}^{(n)}_{t^{(n)}_{e,i}(k)-}] \le \dd{E}[|1 - T_{A,i}(k)| \, | \sr{F}^{(n)}_{t^{(n)}_{e,i}(k)-}] \le 2, \qquad k \ge 1.
\end{align}
Hence, all the conditions of \lem{DM-SM} are satisfied. Furthermore, $D_{Y}(t) = 0$ because
\begin{align}
\label{eq:DY-tnei}
 & \dd{E}[\Delta Y(t^{(n)}_{e,i}(k)) | \sr{F}^{(n)}_{t^{(n)}_{e,i}(k)-}] = \dd{E}[1 - T_{A,i}(k) | \sr{F}^{(n)}_{t^{(n)}_{e,i}(k)-}] = 0.
\end{align}
From this, $M_{Y}(t)$ of \lem{DM-SM} is obtained as
\begin{align*}
  M_{Y}(t) & = \sum_{k=1}^{N^{(n)}_{e,i}(t)} \Delta Y(t^{(n)}_{e,i}(k)) = \sum_{k=1}^{N^{(n)}_{e,i}(t)} \zeta_{A,i}(k). 
\end{align*}
Hence, $M^{(n)}_{e,i}$ is an $\dd{F}^{(n)}$-martingale by its definition \eq{Mnedi}, and \eq{Nnei-d} is immediate from \eq{Y} and \eq{DY-tnei} because $Y(0) = N^{(n)}_{e,i}(0) - R^{(n)}_{e,i}(0) = -T_{A,i}(0)$ and
\begin{align*}
  \int_{0}^{t} \lambda^{(n)}_{i}(\vc{L}^{(n)}(s)) ds & = \int_{0}^{t} Y'(s) ds = Y(t) - Y(0) - M_{Y}(t) \nonumber\\
  & = N^{(n)}_{e,i}(t) - R^{(n)}_{e,i}(t) + T_{A,i}(0) - M_{Y}(t).
\end{align*} \vspace{-8.5ex}\\
\end{proof}

\subsection{Quadratic covariations of semimartingales}
\label{sec:quadratic}

The heavy traffic-limit of the queue length vector process will be shown to be a continuous special semimartingale, and its martingale component will be a multidimensional diffusion, where diffusion means a continuous-time Markov process whose samplepath is continuous in time. For this proof, we require quadratic covariations of a multidimensional martingale, which will be defined. In the one dimensional case, quadratic covariation is called quadratic variation, but we consider quadratic variation to be a spacial case of quadratic covariation for convenience. Quadratic covariation is further classified into two types, \emph{optional and predictable} ones. We will see that optional quadratic covariation is identical with predictable quadratic covariation for a continuous martingale.

On the other hand, the pre-limit queue-length vector process is purely atomic, where a continuous-time process is said to be purely atomic if it has a piecewise constant path which has finitely many discontinuous times in each finite time interval. We present this queue-length vector process as a multidimensional semimartingale whose martingale component is purely atomic. In this case, optional quadratic covariations may be different from predictable quadratic covariations, and both of them will be important in our proofs. Thus, in this subsection, we define both types of quadratic covariations, and present their basic properties based on the book of \citet{JacoShir2003}.

Within this subsection, all stochastic processes are defined on a stochastic basis $(\Omega,\sr{F},\dd{G},\dd{P})$, where $\dd{G} \equiv \{\sr{G}_{t}; t \in \dd{T}\} \subset \dd{F}$, but we omit to specify the filtration $\dd{G}$ when it is clear in context.

For semimartingale $X$ and $Y$, its optional quadratic covariation $\oqv{X,Y} \equiv \{\oqv{X,Y}_{t}$ for $t \ge 0\}$ can be defined by
\begin{align}
\label{eq:oqvXY}
  \oqv{X,Y}_{t} = \sup_{k \ge 1} \sup_{\{t_{i}; 1 \le i \le k\} \in D(t)} \sum_{\ell \ge 1} (X(t_{\ell}) - X(t_{\ell-1})) (Y(t_{\ell}) - Y(t_{\ell-1})), \; t \ge 0,
\end{align}
where $t_{0} = 0$ and $D(t)$ is the set of all strictly increasing finite sequences in $(0,t]$ (see Definition 4.45 and Theorem 4.47 in \cite[Chapter I]{JacoShir2003}).

Obviously, $\oqv{X} \equiv \oqv{X,X}$ is an optional nondecreasing nonnegative-valued process, and
\begin{align}
\label{eq:o-cross-XY}
  \oqv{X,Y}_{t} = \frac 14 \left(\oqv{X+Y}_{t} - \oqv{X-Y}_{t}\right), \qquad t \ge 0.
\end{align}
Furthermore, it is known that, if $X$ and $Y$ are square integrable, then
\begin{align*}
   XY - X_{0}Y_{0} - \oqv{X,Y} \mbox{ is a martingale}.
\end{align*}
(see Proposition 4.50 in \cite[Chapter I]{JacoShir2003}).

As for predictable quadratic covariations, we consider them only for square-integrable martingales. Let $M$ and $N$ be square-integrable martingales, then their \emph{predictable covariation} $\pqvb{M,N} \equiv \{\pqvb{M,N}_{t}; t \ge 0\}$ is defined as
\begin{align}
   \mbox{a predictable process such that $MN - \pqvb{M,N}$ is a martingale}.
\end{align}
 Since $MN = (M+N)^{2}- (M-N)^{2}$ is a square-integrable submartingale, $\pqvb{M,N}$ is uniquely obtained as a predictable process by Doob-Meyer decomposition (e.g., see \cite[Theorem I.3.15]{JacoShir2003}). Similar to an optional quadratic covariation, $\pqvb{M,M}$ is denoted by $\pqvb{M}$, which is also called a \emph{quadratic variation}.

We note some basic properties of optional and predictable quadratic covariations. In general, by \cite[Theorem I.4.18]{JacoShir2003}, any local martingale $M$ is uniquely decomposed as 
\begin{align*}
  M(t) = M(0) + M^{c}(t) + M^{d}(t), \qquad t \ge 0,
\end{align*}
where $M^{c}$ is a continuous martingale, and $M^{d}$ is the martingale such that $M^{d}(0)=0$ and $M^{d} N$ is a martingale for any continuous martingale $N$. These $M^{c}$ and  $M^{d}$ are called continuous and purely discontinuous parts, respectively, of $M$. 

\begin{lemma}[Theorem 4.52 in Chapter I of \cite{JacoShir2003}]
\label{lem:oqv-decomposition}
For semimartingales $X$ and $Y$, denote their continuous martingale parts by $X^{c}$ and $Y^{c}$, respectively, then
\begin{align}
\label{eq:oqv-decomposition}
  \oqv{X,Y}_{t} = \pqv{X^{c},Y^{c}}_{t} + \sum_{s \in [0.t]} \Delta X(s) \Delta Y(s), \qquad t \ge 0.
\end{align}
Hence, $[X,Y] = \pqv{X^{c},Y^{c}}$, if $X$ and $Y$ are continuous semimartingales. In particular, $M$ and $N$ are square-integrable continuous martingales, then $[X,Y] = \pqv{X,Y}$.
\end{lemma}

The following lemma is easily obtained from the definitions of predictable quadratic covariations and \lem{oqv-decomposition}.

\begin{lemma}
\label{lem:pqcv-sum}
For positive integer $m$, let $M_{i}$ and $x_{i}$ be a square-integrable martingale and a real number, respectively, for $i=1,2,\ldots m$, then
\begin{align}
\label{eq:pqcv-sum}
  \pqvB{\sum_{i=1}^{m} x_{i} M_{i}}_{t} = \sum_{i}^{m} \pqv{M_{i}}_{t} x_{i}^{2} + \sum_{i}^{m} \sum_{i}^{m} \pqv{M_{i}, M_{j}} x_{i} x_{j} 1(i \not= j), \qquad t \ge 0.
\end{align}
In particular, if $M_{i}$ are continuous for $i =1,2,\ldots, m$, then
\begin{align}
\label{eq:pcqv>=0}
  \pqvB{\sum_{i=1}^{m} x_{i} M_{i}}_{t} = \oqvB{\sum_{i=1}^{m} x_{i} M_{i}}_{t} \ge 0, \qquad t \ge 0.
\end{align}
\end{lemma}

For an $m$-dimensional martingale $\vc{M} \equiv (M_{1},M_{2},\ldots,M_{K})$, define $\oqv{\vc{M}}_{t}$ as the $m \times m$ matrix whose $(i,j)$ entries are $\oqv{M_{i}, M_{j}}_{t}$, then $\oqv{\vc{M}}$ is called an \emph{optional quadratic covariation matrix}. Similarly, if an $m$-dimensional martingale vector $\vc{M}$ is square integrable in component-wise, then $m \times m$ matrix $\pqv{\vc{M}}$ whose $(i,j)$ entries are $\pqv{M_{i}, M_{j}}_{t}$ is called a \emph{predictable quadratic covariation matrix}. In our applications, martingales are either purely atomic or continuous.

\subsection{Purely atomic martingale}
\label{sec:atomic}

In this subsection, we only consider purely atomic semimartingales. We first note the following facts.
\begin{lemma}
\label{lem:qv-atomic}
Under a filtration $\dd{G}$, let $X$ and $Y$ be purely atomic semimartingales, and let $N_{X}$ and $N_{Y}$ be the counting processes of the discontinuous instants of $X$ and $Y$, respectively, and let $t_{m}$ and $t'_{m}$ be the $m$-th counting instants of $N_{X}$ and $N_{Y}$, respectively, for $m \ge 1$, then their optional quadratic covariations are obtained as
\begin{align}
\label{eq:oqvX}
 & \oqv{X}_{t} = \sum_{m=1}^{N_{X}(t)} (\Delta X(t_{m}))^{2} = \int_{0}^{t} (\Delta X(s))^{2} dN_{X}(s),\\
\label{eq:ocvXY}
 & \oqv{X,Y}_{t} = \sum_{m=1}^{N_{X}(t)} \Delta X(t_{m})  \Delta Y(t_{m}) = \int_{0}^{t} \Delta X(s) \Delta Y(s) dN_{X}(s), \quad t \ge 0.
\end{align}
\end{lemma}

This lemma is immediate from \eq{oqv-decomposition}.

\begin{lemma}
\label{lem:cqv-atomic}
Assume the conditions and notations of \lem{qv-atomic}. (i) $X$ is a martingale if and only if $X$ is integrable and
\begin{align}
\label{eq:DXt}
  \int_{0}^{t} \dd{E}[\Delta X(s)|\sr{G}_{s-}] dN_{X}(s) = 0, \qquad t \ge 0.
\end{align}
(ii) If the following two conditions are satisfied:
\begin{mylist}{0}
\item [(a)] $X$ and $Y$ are square integrable semimartingales,
\item [(b)] $N_{X}$ and $N_{Y}$ are predictable, 
\end{mylist}
then the optional covariation $[X,Y]$ is uniquely decomposed as a special semimartingale in such a way that
\begin{align}
\label{eq:[M]-decomposition}
  [X,Y]_{t} = \pqv{X,Y}_{t} + Q_{X,Y}(t), \qquad t \ge 0, 
\end{align}
where
\begin{align}
\label{eq:cqv-MM'}
 & \pqv{X,Y}_{t} = \int_{0}^{t} \dd{E}[\Delta X(s) \Delta Y(s)|\sr{G}_{s-}] dN_{X}(s),\\
\label{eq:Q-MM'}
 & Q_{X,Y}(t) = \int_{0}^{t} \big(\Delta X(s) \Delta Y(s) - \dd{E}[\Delta X(s) \Delta Y(s)|\sr{G}_{s-}]\big) dN_{X}(s),
\end{align}
and $Q_{X,Y}$ is a martingale. In particular, if either $\oqv{X,Y}$ is a martingale or $X$ and $Y$ are martingales and $\Delta X(t_{m})$ and $\Delta Y(t_{m})$ are independent under $\sr{F}_{t_{m}-}$ for $m \ge 1$, then $\pqv{X,Y} = 0$.
\end{lemma}

\begin{proof}
(i) is immediate from \eq{MD-Y} of \lem{DM-SM} because the left-hand side of \eq{DXt} is predictable. As for (ii), it is immediate from \eq{ocvXY} that \eq{[M]-decomposition} is a unique semimartingale decomposition because $\pqv{X,Y}$ is a predictable process by (b) and $Q_{X,Y}$ is a martingale by \lem{DM-SM}. Assume that $\oqv{X,Y}$ is a martingale, then $\pqv{X,Y} = [X,Y] - Q_{X,Y}$ by \eq{[M]-decomposition}, so $\pqv{X,Y}$ is a martingale. Since $\pqv{X,Y}$ is predictable and has finite variations, we have $\pqv{X,Y}\, = 0$ by \cite[Corollary I.3.16]{JacoShir2003}. Finally, assume that $X$ and $Y$ are martingales and $\Delta X(t_{m})$ and $\Delta Y(t_{m})$ are independent under $\sr{F}_{t_{m}-}$, then $\dd{E}[\Delta X(s)|\sr{G}_{s-}] = 0$ by \eq{DXt}, and therefore
\begin{align*}
 & \dd{E}[\Delta X(s) \Delta Y(s)|\sr{G}_{s-}] = \dd{E}[\Delta X(s)|\sr{G}_{s-}] \dd{E}[\Delta Y(s)|\sr{G}_{s-}] = 0.
\end{align*}
Hence, $\pqv{X,Y} = 0$ by \eq{cqv-MM'}.
\end{proof}

The following corollary is immediate from Lemmas \lemt{DM-SM} and \lemt{cqv-atomic}.

\begin{corollary}
\label{cor:pqv-SM}
Under a filtration $\dd{G}$, let $X$ be a piecewise continuous semimartingale whose discontinuous instants constitute a predictable counting process $N$, then $\pqv{X}_{t}$ is given by
\begin{align}
\label{eq:pqvX}
 & \pqv{X}_{t} = \int_{0}^{t} \dd{E}[(\Delta X(s))^{2}|\sr{G}_{s-}] dN(s). \qquad t \ge 0.
\end{align}
\end{corollary}

\subsection{Continuous martingales}
\label{sec:continuous}

We next consider quadratic covariations for continuous martingales $M$ and $M'$. In this case, $\oqv{M,M'} = \pqv{M,M'}$ by \eq{oqv-decomposition}. Furthermore, it is well known that, if $\pqv{M} = \int_{0}^{t} \phi(s) ds$ for a martingale $M$ and a predictable and square integrable process $\phi$, then there is a stochastic basis and the standard Brownian motion $B$ on it such that $M = \int_{0}^{t} \phi(s) dB(s)$. This type of results is useful for deriving the heavy traffic limit of the sequence of martingales $\{M^{(n)}; n \ge 1\}$ if $M^{(n)}$ weakly converges to some continuous martingale $M$ whose predictable quadratic variation is presented by such a integration.

In our application, martingales are $K$-dimensional vector valued processes whose components are martingale with respect to a common filtration. Denote it by $\vc{M} \equiv (M_{1}, M_{2}, \ldots, M_{K})$. In particular, when $\vc{M}$ is continuous, its predictable quadratic covariation matrix $\pqvb{\vc{M}}$ whose $(i,j)$ entry is $\pqv{M_{i}, M_{j}}$ for $i,j \in \sr{K}$ plays a key role for diffusion approximation. For this, we refer to following facts. The first one is just an algebraic property.

\begin{lemma}[Theorems 7.2.6 and 7.2.7 of \cite{HornJohn2013}]
\label{lem:p-definite}
A $K \times K$ matrix $A$ is positive semidefinite if and only if there is a unique symmetric $K \times K$ matrix $D$ such that $A = D^{2}$. In particular, if $A$ is positive definite, then $D$ is nonsingular.
\end{lemma}

\begin{lemma}\rm
\label{lem:pqvM-semidefinite}
For a $K$-dimensional martingale $\vc{M}$ whose entries are square integrable, the predictable quadratic covariation matrix $\pqvb{\vc{M}}_{t}$ is symmetric and positive semidefinite for each fixed $t \ge 0$.
\end{lemma}

This lemma is immediate from \lem{pqcv-sum}. The next lemma is a key to prove that the heavy-traffic limit is a semimartingale reflecting diffusion, SRD.
\begin{lemma}[Theorem 7.1 of \cite{IkedWata1989}]
\label{lem:pqv-Brown}
Let $(\Omega,\sr{F},\dd{G},\dd{P})$ be a stochastic basis, and let $\vc{M}$ be a locally square-integrable $K$-dimensional martingale with $\vc{M}(0)=\vc{0}$ a.s. If there are predictable and square integrable processes $\phi_{ik}$ and $\phi_{jk}$ for $i,j \in \sr{K}$ and $k \in \{1,2,\ldots,r\}$ for some integer $r \ge 1$ such that
\begin{align}
\label{eq:pqvMij}
 & \pqv{M_{i}, M_{j}}_{t} = \sum_{k=1}^{r} \int_{0}^{t} \phi_{ik}(s) \phi_{jk}(s) ds, \qquad t \ge 0, \ i,j \in \sr{K},
\end{align}
then there are stochastic basis $(\widetilde{\Omega},\widetilde{\sr{F}},\widetilde{\dd{G}},\widetilde{\dd{P}})$ extended from $(\Omega,\sr{F},\dd{G},\dd{P})$ and $r$-dimensional Brownian motion $\vc{B}_{k}$ for $k \in \{1,2,\ldots,r\}$ such that
\begin{align}
\label{eq:Mi}
  M_{i}(t) = \sum_{k=1}^{r} \int_{0}^{t} \phi_{ik}(s) dB_{k}(s), \qquad t \ge 0, \ i \in \sr{K}.
\end{align}
\end{lemma}

\section{Partially state-dependent GJN}
\label{sec:partially-SD}
\setnewcounter

In this section, we only consider the partially state-dependent network. For this network, the routing transitions are state-independent, and recall that the routing transition $\Psi^{(n)}_{d,i}(m,\vc{\ell})$ and its distribution $q^{(n)}_{ij}(\vc{\ell})$ are simplified to $\Psi^{(n)}_{i}(m)$ and $p^{(n)}_{ij}$, respectively. For the heavy-traffic approximation, we assume
\begin{mylist}{3}
 \item [(\sect{partially-SD}.a)] Let $P^{(n)}$ be the $K \times K$ matrix whose $(i,j)$ entry is $p^{(n)}_{ij}$, then $(I - P^{(n)})^{-1}$ is finite, equivalently to $\sum_{i,j \in \sr{K}} p^{(n)}_{ij} < K$.
\end{mylist}

This section is composed of seven subsections. We first consider three problems for presenting a main result, \thr{main-1}. The first problem is to derive the DM-decompositions for counting processes $N^{(n)}_{p,ij}$ for $i,j \in \sr{K}$ in \sectn{routing}. The second problem is to present the queue length vector process $\vc{L}^{(n)}$ as a semimartingale in \sectn{queue}. The third problem is to introduce heavy-traffic conditions for the sequence of the partially state-dependent GJN's in \sectn{heavy-traffic}. Then, we present \thr{main-1} in \sectn{main}. For its proof, two propositions and key lemmas are prepared in Sections \sect{outline} and \sect{key-lemmas}, respectively, and the theorem is proved in \sectn{main-1}.

\subsection{Semimartingales for the routing transitions}
\label{sec:routing}

Recall that $N^{(n)}_{d,i}$ is the counting process of service completions at station $i$, define
\begin{align}
\label{eq:Mnpij}
  M^{(n)}_{p.ij}(t) = \sum_{\ell=1}^{N^{(n)}_{d,i}(t)}  (1(\Psi^{(n)}_{i}(\ell) = j) - p^{(n)}_{ij}), \qquad i \in \sr{K}, j \in \ol{\sr{K}},
\end{align}
then the semimartingale decomposition of $N^{(n)}_{d,i}$ is obtained in the next lemma.
\begin{lemma}
\label{lem:Nnij-d2}
If the routing-transitions from station $i$ is state-independent, then $M^{(n)}_{p,ij}$ is an $\dd{F}^{(n)}$-martingale, and $N^{(n)}_{p,ij}$ is a semi-martingale such that
\begin{align}
\label{eq:Nnij-d}
 N^{(n)}_{p,ij}(t) & = p^{(n)}_{ij} \int_{0}^{t} \mu^{(n)}_{i}(\vc{L}^{(n)}(s)) ds + p^{(n)}_{ij} (R^{(n)}_{d,i}(t) - T_{S,i}(0))\nonumber\\
 & \quad + p^{(n)}_{ij} M^{(n)}_{d,i}(t) + M^{(n)}_{p,ij}(t), \qquad i \in \sr{K}, \  j \in \ol{\sr{K}}, \ t \ge 0.
\end{align}
\end{lemma}

\begin{proof}
To derive \eq{Nnij-d}, we apply \lem{DM-SM} with $N$ and $Y$ defined as 
\begin{align*}
  N(t) = N^{(n)}_{d,i}(t), \qquad Y(t) = N^{(n)}_{p,ij}(t) = \int_{0}^{t} 1\big(\Psi^{(n)}_{i}(N^{(n)}_{d,i}(s)) = j\big) dN^{(n)}_{d,i}(s).
\end{align*}
Then, $Y'(t) = 0$, $\Delta Y(t^{(n)}_{d,i}(\ell)) = 1(\Psi^{(n)}_{i}(\ell) = j)$ and $\dd{E}\big[\Delta Y(t^{(n)}_{d,i}(\ell))\big| \sr{F}^{(n)}_{t^{(n)}_{d,i}(\ell)-}\big] = p^{(n)}_{ij}$. Furthermore, all the conditions of \lem{DM-SM} are satisfied, and 
\begin{align*}
 & M_{Y}(t) = \sum_{\ell=1}^{N(t)} (\Delta Y(t_{\ell}) - \dd{E}[\Delta Y(t_{\ell})|\sr{F}_{t_{\ell}-}]) = \sum_{\ell=1}^{N^{(n)}_{d,i}(t)}  (1(\Psi^{(n)}_{i}(\ell) = j) - p^{(n)}_{ij}),\\
  & D_{Y}(t) = \sum_{\ell=1}^{N^{(n)}_{d,i}(t)} \dd{E}\big[\Delta Y(t^{(n)}_{d,i}(\ell))\big| \sr{F}^{(n)}_{t^{(n)}_{d,i}(\ell)-}\big] = p^{(n)}_{ij} N^{(n)}_{d,i}(t).
\end{align*}
Hence, by \lem{DM-SM}, $M^{(n)}_{p,ij} \equiv M_{Y}$ is an $\dd{F}^{(n)}$-martingale, and
\begin{align}
\label{eq:Nnij-d1}
 N^{(n)}_{p,ij}(t) & =  p^{(n)}_{ij} N^{(n)}_{d,i}(t) + M^{(n)}_{p,ij}(t),
\end{align}
by \eq{Y}. Substituting $N^{(n)}_{d,i}(t)$ of \lem{Mnedi-mar} to this equation, we have \eq{Nnij-d}.
\end{proof}

\subsection{Semimartingale for queue-length vector process}
\label{sec:queue}

We now have all the semi-martingale decompositions for counting processes $N^{(n)}_{e,i}$, $N^{(n)}_{d,i}$ and $N^{(n)}_{p,ij}$. They enable us to derive a semimartingale decomposition for $L^{(n)}_{i}$ for $i \in \sr{K}$. To this end, define a function $b^{(n)}_{i}$ from $\dd{S}$ to $\dd{R}$ as
\begin{align}
\label{eq:bni-1}
  b^{(n)}_{i}(\vc{u)} \equiv \lambda^{(n)}_{i}(\vc{u}) + \sum_{k \in \sr{K}} \mu^{(n)}_{k}(\vc{u}) p^{(n)}_{ki} - \mu^{(n)}_{i}(\vc{u}), \qquad \vc{u} \in \dd{S}, \ i \in \sr{K},
\end{align}
which is called a drift at station $i$. We then substitute \eq{Nnei-d}, \eq{Nndi-d} and \eq{Nnij-d}  into \eq{flow-1}, and have a semimartingale decomposition for the queue-length vector as
\begin{align}
\label{eq:Lni-1}
  L^{(n)}_{i}(t) & = L^{(n)}_{i}(0) + \int_{0}^{t} b^{(n)}_{i}(\vc{L}^{(n)}(s)) ds \nonumber\\
  & \quad + 1(i \in \sr{E}) \big(R^{(n)}_{e,i}(t) - T_{A,i}(0) + M^{(n)}_{e,i}(t)\big) - \big(R^{(n)}_{d,i}(t) - T_{S,i}(0) + M^{(n)}_{d,i}(t)\big) \nonumber\\
  & \quad + \sum_{k \in \sr{K}} (p^{(n)}_{ki} (R^{(n)}_{d,k}(t) - T_{S,k}(0)) + p^{(n)}_{ki} M^{(n)}_{d,k}(t) + M^{(n)}_{p,ki}(t)) , \quad t \ge 0, i \in \sr{K}.
\end{align}
To simplify notation, define, for $i \in \sr{K}$,
\begin{align}
\label{eq:Mni}
 & M^{(n)}_{i}(t) = M^{(n)}_{e,i}(t) + \sum_{k \in \sr{K}} \left(M^{(n)}_{p,ki}(t) + (p^{(n)}_{ki} - \delta_{k,i}) M^{(n)}_{d,k}(t)\right),\\
\label{eq:eni}
 & e^{(n)}_{i}(t) = R^{(n)}_{e,i}(t) + \sum_{k \in \sr{K}} (p^{(n)}_{ki} - \delta_{k,i}) R^{(n)}_{d,k}(t) - 1(i \in \sr{E}) T_{A,i}(0) + \sum_{k \in \sr{K}} T_{S,k}(0) \Big( \delta_{k,i} - p^{(n)}_{ki} \Big),
\end{align}
then $M^{(n)}_{i}$ is a martingale, and \eq{Lni-1} is written as
\begin{align}
\label{eq:Lni-2}
  L^{(n)}_{i}(t) & = L^{(n)}_{i}(0) + \int_{0}^{t} b^{(n)}_{i}(\vc{L}^{(n)}(s)) ds + M^{(n)}_{i}(t) + e^{(n)}_{i}(t), \qquad t \ge 0, i \in \sr{K}.
\end{align}

We will take the heavy-traffic limit of this equation assuming conditions on the heavy-traffic. Among the components in its right-hand side, the heavy-traffic asymptotic of the drift $b^{(n)}_{i}$ plays an important role, but it is inconvenient to describe the heavy-traffic behavior because $\mu^{(n)}_{i}(\vc{u})$ vanishes for $\vc{u} \in \dd{S}_{i0}$. To get out of this situation, we introduce a dummy service speed at each station when it is empty, and denote the service speed including this dummy speed by $\widetilde{\mu}^{(n)}_{i}(\vc{u})$ for $\vc{u} \in \dd{S}$.

For the definition of this $\widetilde{\mu}^{(n)}_{i}$, we first consider it on the discrete state-space $\dd{L}$. For $\vc{\ell} \in \dd{L}_{i0}$, let $\vc{\ell}_{i+}(\vc{\ell})$ be the closest point to $\vc{\ell}$ in the interior $\dd{L}_{+}$. Namely. it is defined as
\begin{align*}
  \vc{\ell}_{i+}(\vc{\ell}) = \arg \min_{\vc{\ell}' \in \dd{L}_{+}} \|\vc{\ell} - \vc{\ell}'\|, \qquad \vc{\ell} \in \dd{L}_{i0},
\end{align*}
which is well defined because such $\vc{\ell}'$ is uniquely obtained, where recall that $|\cdot|$ stands for the Euclidian norm on a vector space. Then, we define
\begin{align}
\label{eq:tmuni+dummy}
  \widetilde{\mu}^{(n)}_{i}(\vc{\ell}) = \mu^{(n)}_{i}(\vc{\ell}_{i+}(\vc{\ell})) 1(\vc{\ell} \in \dd{L}_{i0}) + \mu^{(n)}_{i}(\vc{\ell}), \qquad \vc{\ell} \in \dd{L}, \ i \in \sr{K}.
\end{align}
Similar to $\mu^{(n)}_{i}$, the domain of $\widetilde{\mu}^{(n)}_{i}$ is extended from $\dd{L}$ to $\dd{S}$. Intuitively, $\widetilde{\mu}^{(n)}_{i}(\vc{u}) 1(u_{i}=0)$ is the accumulating rate of the idle time of station $i$, and $\widetilde{\mu}^{(n)}_{i}$ smoothly extends its domain around $\dd{S}_{i0}$ from $\mu^{(n)}_{i}$. This rate is missing in the description of $L^{(n)}_{i}$ by \eq{Lni-2}, but we will see its importance for describing reflection at the boundary $\dd{S}_{0}$ as well as for defining the heavy-traffic condition.

Define 
\begin{align}
\label{eq:tbni-1}
  \widetilde{b}^{(n)}_{i}(\vc{u)} & = \lambda^{(n)}_{i}(\vc{u}) + \sum_{k \in \sr{K}} \widetilde{\mu}^{(n)}_{k}(\vc{u}) p^{(n)}_{ki} - \widetilde{\mu}^{(n)}_{i}(\vc{u}), \qquad \vc{u} \in \dd{S}.
\end{align}
Since $\widetilde{\mu}^{(n)}_{i}(\vc{u}) = \widetilde{\mu}^{(n)}_{i}(\vc{u}) 1(u_{i} = 0) + \mu^{(n)}_{i}(\vc{u})$ from \eq{tmuni+dummy}, $b^{(n)}_{i}$ can be written as
\begin{align}
\label{eq:bni-2}
  b^{(n)}_{i}(\vc{u)} & = \widetilde{b}^{(n)}_{i}(\vc{u)} + \sum_{k \in \sr{K}} \widetilde{\mu}^{(n)}_{k}(\vc{u}) 1(u_{k} = 0) (\delta_{k,i} - p^{(n)}_{ki}), \qquad \vc{u} \in \dd{S},
\end{align}
where $\delta_{k,i} = 1(k=i)$. Using this expression, we rewrite \eq{Lni-2}. To this end, we introduce the following notations for the $n$-th partially state-dependent GJN.
\begin{align}
\label{eq:Cni}
 & C^{(n)}_{i}(t) = \int_{0}^{t} \widetilde{b}^{(n)}_{i}(\vc{L}^{(n)}(s)) ds,\\
\label{eq:Yni}
 & I^{(n)}_{i}(t) = \int_{0}^{t} \widetilde{\mu}^{(n)}_{i}(\vc{L}^{(n)}(s)) 1(L^{(n)}_{i}(s) = 0) ds,\\
\label{eq:Hni}
 & H^{(n)}_{i}(t) = L^{(n)}_{i}(0) + C^{(n)}_{i}(t) + M^{(n)}_{i}(t) + e^{(n)}_{i}(t), \qquad t \ge 0, \ i \in \sr{K}.
\end{align}
Obviously, $H^{(n)}_{i}$ is a semimartingale. Then, plugging $b^{(n)}_{i}(\vc{u)}$ of \eq{bni-2} into \eq{Lni-2}, we immediately have the lemma below. 

\begin{lemma}
\label{lem:Lni-SM1}
For the $n$-th partially state-dependent GJN, the queue-length vector process $\vc{L}^{(n)}$ satisfies the set of the following equations.
\begin{align}
\label{eq:Lni-SM1}
  & \vc{L}^{(n)}(t) = \vc{L}^{(n)}(0) + \vc{H}^{(n)}(t) + (I - (P^{(n)})^{\rs{t}}) \vc{I}^{(n)}(t) \ge \vc{0},\\
\label{eq:LnYni}
  &  I^{(n)}_{i}(0)=0, \quad I^{(n)}_{i} \in \sr{D}^{\uparrow}(\dd{T},\dd{R}_{+}), \quad \int_{0}^{t} L^{(n)}_{i}(s) dI^{(n)}_{i}(s) = 0, \quad t \ge 0, \ i \in \sr{K},
\end{align}
where $\vc{H}^{(n)}_{i}(t)$ and $\vc{I}^{(n)}(t)$ are the $K$-dimensional random vectors whose $i$-th entry's are $H^{(n)}_{i}(t)$ and $I^{(n)}_{i}(t)$, respectively.
\end{lemma}

Note that the pair $(\vc{L}^{(n)}, \vc{I}^{(n)})$ is considered as a solution of equations \eq{Lni-SM1} and \eq{LnYni}, . This pair of the equations is called a Skorohod equation with reflection matrix $I - P^{\rs{t}}$. As will be presented in \lem{Skorohod}, this Skorohod equation has a unique solution $(\vc{L}^{(n)}, \vc{I}^{(n)})$ for an arbitrally given process $\vc{H}^{(n)}$. Note that this unique existence of this solution is already known for us because of \lem{Lni-SM1} and the fact that \eq{Lni-SM1} and \eq{LnYni} are equivalent to \eq{flow-1}. 

\subsection{Heavy-traffic conditions}
\label{sec:heavy-traffic}

We next introduce conditions on diffusion approximation for the partially state-dependent GJN. These conditions will be given for the sequence of its queue-length vector processes indexed by $n \ge 1$, namely, $\{\vc{L}^{(n)}; n \ge 1\}$. Under the conditions, we aim that the network is in heavy-traffic as $n$ gets large, so all of its queues blow up. To normalize the queue length vector in such a situation, we scale the time and states of processes and the modeling primitives for each index $n$ of the network. They are called diffusion scalings.

For each $n \ge 1$, define diffusion scaled process $\vc{L}^{(n)}$ and filtration $\widehat{\dd{F}}^{(n)} \equiv \{\widehat{\sr{F}}_{t}; t \ge 0\}$ by
\begin{align}
\label{eq:hLFn}
 & \widehat{\vc{L}}^{(n)}(t) = n^{-1/2} \vc{L}^{(n)}(nt), \qquad \widehat{\sr{F}}^{(n)}_{t} = \sr{F}^{(n)}_{nt}, \qquad t \ge 0.
\end{align}
Obviously, $\widehat{\vc{L}}^{(n)}$ is adapted to $\widehat{\dd{F}}^{(n)}$. Denote the $i$-th entry of $\widehat{\vc{L}}^{(n)}(t)$ by $\widehat{L}^{(n)}_{i}(t)$. We refer to $\widehat{\vc{L}}^{(n)}$ as a diffusion scaled queue-length vector process. We are interested in conditions under which $\widehat{\vc{L}}^{(n)}$ weakly converges to a $K$-dimensional process on the orthant $\dd{S}$ as $n \to \infty$.  To decribe these conditions, we introduce diffusion scaled modeling primitives as
\begin{align}
\label{eq:hat-system}
\begin{split}
 & \widehat{\lambda}^{(n)}_{i}(\vc{u}) = \lambda^{(n)}_{i}(n^{1/2} \vc{u}), \qquad \widehat{\mu}^{(n)}_{i}(\vc{u}) = \mu^{(n)}_{i}(n^{1/2} \vc{u}), \qquad \widehat{\widetilde{\mu}}^{(n)}_{i}(\vc{u}) = \widetilde{\mu}^{(n)}_{i}(n^{1/2} \vc{u}), \\
 & \widehat{b}^{(n)}_{i}(\vc{u}) = b^{(n)}_{i}(n^{1/2} \vc{u}), \qquad \widehat{\widetilde{b}}^{(n)}_{i}(\vc{u}) = \widetilde{b}^{(n)}_{i}(n^{1/2} \vc{u}), \qquad \vc{u} \in \dd{S}, \ i \in \sr{K},
\end{split}
\end{align}
where $\widehat{\lambda}^{(n)}_{i}(\vc{u}) = 0$ for $\vc{u} \in \dd{S}, \ i \in \sr{K} \setminus \sr{E}$.

Note that $\widehat{\lambda}^{(n)}_{i}(\widehat{\vc{L}}^{(n)}(t)) = \lambda^{(n)}_{i}(\vc{L}^{(n)}(nt))$ and similar equations hold for $\widehat{\mu}^{(n)}_{i}$ and $\widehat{b}^{(n)}_{i}$. We assume the following conditions, which are referred to as \emph{heavy-traffic conditions}.

\begin{mylist}{3}
\item [(\sect{partially-SD}.b)] There are nonnegative-valued Lipschitz-continuous functions $\widehat{\lambda}_{i}$, $\lambda_{i}$, $\widehat{\widetilde{\mu}}_{i}$ and $\widetilde{\mu}_{i}$ on $\dd{S}$, for $i \in \sr{K}$, such that $\widehat{\lambda}_{i}(\vc{u}) = 0$ for $\vc{u} \in \dd{S}, \ i \in \sr{K} \setminus \sr{E}$, $0 < \inf_{\vc{u} \in \dd{S}} \widehat{\lambda}_{i}(\vc{u}) \le \sup_{\vc{u} \in \dd{S}} \widehat{\lambda}_{i}(\vc{u}) < \infty$ for $i \in \sr{E}$, $0 < \inf_{\vc{u} \in \dd{S}_{i+}} \widehat{\mu}_{i}(\vc{u}) \le \sup_{\vc{u} \in \dd{S}_{i+}} \widehat{\mu}_{i}(\vc{u}) < \infty$ for $i \in \sr{K}$ and
\begin{align}
\label{eq:heavy-h1}
 & \lim_{n \to \infty} \sup_{\vc{u} \in \dd{S}} \left|n^{1/2} \big(\widehat{\lambda}^{(n)}_{i}(\vc{u}) - \widehat{\lambda}_{i}(\vc{u}) \big) - \lambda_{i}(\vc{u})\right| = 0, \quad i \in \sr{E}, \\
\label{eq:heavy-h2}
 & \lim_{n \to \infty} \sup_{\vc{u} \in \dd{S}} \left|n^{1/2} \big(\widehat{\widetilde{\mu}}^{(n)}_{i}(\vc{u}) - \widehat{\widetilde{\mu}}_{i}(\vc{u}) \big) - \widetilde{\mu}_{i}(\vc{u})\right| = 0, \quad i \in \sr{K}.
\end{align}
\item [(\sect{partially-SD}.c)] There is a probability distribution $\{p_{ij}; j \in \ol{\sr{K}}\}$ for each $i \in \sr{K}$ such that
\begin{align}
\label{eq:heavy-h3}
 & \lim_{n \to \infty} n^{1/2} |p^{(n)}_{ij} - p_{ij}| = 0, \qquad i \in \sr{K}, \ j \in \ol{\sr{K}},
\end{align}
and the following condition is satisfied.
\begin{align}
\label{eq:heavy-h4}
 & \widehat{\lambda}_{i}(\vc{u}) + \sum_{k \in \sr{K}} \widehat{\widetilde{\mu}}_{k}(\vc{u}) p_{ki} - \widehat{\widetilde{\mu}}_{i}(\vc{u}) = 0, \quad \vc{u} \in \dd{S}, i \in \sr{K},
\end{align}
where $\widehat{\lambda}_{i}(\vc{u}) = 0$ for $i \in \sr{K} \setminus \sr{E}$.
\end{mylist}

\begin{remark}
\label{rem:heavy-h4}
The condition \eq{heavy-h4} exactly corresponds to the heavy-traffic condition of the standard GJN in which $\widehat{\lambda}_{i}(\vc{u})$ for $i \in \sr{E}$ and $\widehat{\widetilde{\mu}}_{i}(\vc{u})$ for $i \in \sr{K}$ are positive constants, that is, exogenously arrival and service rates (e.g., see Theorem 3 of \cite{Reim1984} and Theorem 7.29 of \cite{ChenYao2001}). \pend
\end{remark}

The following lemma is  immediate from  (\sect{partially-SD}.b), so its proof is omitted

\begin{lemma}
\label{lem:limit-lamuni}
Under the heavy-traffic conditions, we have
\begin{align}
\label{eq:heavy-h1a}
 & \lim_{n \to \infty} \sup_{\vc{u} \in \dd{S}} \left|\widehat{\lambda}^{(n)}_{i}(\vc{u}) - \widehat{\lambda}_{i}(\vc{u})\right| = 0, \quad i \in \sr{E}, \\
\label{eq:heavy-h2a}
 & \lim_{n \to \infty} \sup_{\vc{u} \in \dd{S}} \left|\widehat{\widetilde{\mu}}^{(n)}_{i}(\vc{u}) - \widehat{\widetilde{\mu}}_{i}(\vc{u}) \right| = 0, \quad i \in \sr{K},\\
\label{eq:heavy-h3a}
 & \sup_{n \ge 1} \sup_{\vc{u} \in \dd{S}} |\widehat{\lambda}^{(n)}_{i}(\vc{u})| < \infty, \qquad \sup_{n \ge 1} \sup_{\vc{u} \in \dd{S}} |\widehat{\widetilde{\mu}}^{(n)}_{i}(\vc{u})| < \infty.
\end{align}
\end{lemma}

We next define
\begin{align}
\label{eq:bi}
 b_{i}(\vc{u)} = \lambda_{i}(\vc{u}) + \sum_{k \in \sr{K}} \widetilde{\mu}_{k}(\vc{u}) p_{ki} - \widetilde{\mu}_{i}(\vc{u}), 
\qquad \vc{u} \in \dd{S}, \ i \in \sr{K}.
\end{align}
Then, we have the lemma below. It is easily proved, but we give its proof in \app{limit-bni} because of its importance for our proofs.

\begin{lemma}
\label{lem:limit-hbni}
(i) $I - P$ is invertible. (ii) For $i \in \sr{K}$, $b_{i}(\vc{u})$ is a Lipschitz-continuous function on $\vc{u} \in \dd{S}$ such that $\sup_{\vc{u} \in \dd{S}} |b_{i}(\vc{u})| < \infty$,
\begin{align}
\label{eq:limit-hbni}
  & \lim_{n \to \infty} \sup_{\vc{u} \in \dd{S}}  \left|n^{1/2} \widehat{\widetilde{b}}^{(n)}_{i}(\vc{u}) - b_{i}(\vc{u}) \right| = 0, \qquad i \in \sr{K}.
\end{align}
\end{lemma}

\subsection{Main result}
\label{sec:main}

To present a main result, we define $K \times K$ matrix $\Gamma(\vc{u})$ for $k \in \sr{K}$ and $\vc{u} \in \dd{S}$ whose $(i,j)$-entry is
\begin{align}
\label{eq:ga-ij}
  \gamma_{i,j}(\vc{u}) & \equiv \delta_{i,j} \sigma_{A,i}^{2} \widehat{\lambda}_{i}(\vc{u}) + \sum_{k=1}^{K} \beta_{k,i,j} \widehat{\mu}_{k}(\vc{u}), \qquad \vc{u} \in \dd{S}, 
\end{align}
where
\begin{align}
\label{eq:beta}
  \beta_{k,i,j} = p_{ki} (\delta_{i,j} - p_{kj}) + (p_{ki} - \delta_{k,i}) (p_{kj} - \delta_{k,j}) \sigma^{2}_{S,k}, \qquad k, i,j \in \sr{K}.
\end{align}
As shown in \app{G-PD}, $\Gamma(\vc{u})$ is a positive definite matrix. Hence, there is a unique symmetric matrix $A(s)$ such that $\Gamma(\vc{u}) = (A(\vc{u}))^{2}$ (e.g., see \cite{HornJohn2013}). We also assume the following condition.
\begin{mylist}{3}
\item [(\sect{partially-SD}.d)] $\{\widehat{\vc{L}}^{(n)}(0); n \ge 1\}$ is tight.
\end{mylist}

\begin{remark}
\label{rem:main-1a}
A typical example for the condition (\sect{partially-SD}.d) is that $\{\widehat{\vc{L}}^{(n)}(0); n \ge 1\}$ is a fixed constant or almost surely bounded by a constant. An interesting case is that $\vc{L}^{(n)}$ is a stationary process for each $n \ge 1$. In this case, if (\sect{partially-SD}.d) is satisfied, then the stationary process $\vc{L}^{(n)}$ weakly converges to $\vc{Z}$ by \thr{main-1} below. This proves the so called limit interchange. However, in this case, the condition (\sect{partially-SD}.d) is hard to verify for a state-dependent network in general. For the single station case of the present network, a simple sufficient condition for (\sect{partially-SD}.d) was recently obtained in \cite{KobaMiyaSaku2026}.
\pend \end{remark}

\begin{theorem}
\label{thr:main-1}
For partially state-dependent GJN satisfying the conditions (\sect{S-SD}.a)--(\sect{S-SD}.e), if (\sect{partially-SD}.a)--(\sect{partially-SD}.d) hold, then there exists the unique weak limit of $\widehat{\vc{L}}^{(n)}$ as $n \to \infty$. Denote this limit by $\vc{Z}$ whose $i$-th entry is $Z_{i}$ for $i \in \sr{K}$, then $\vc{Z}$ is a continuous process and a unique weak solution of the following stochastic differential equation.
\begin{align}
\label{eq:Z-1}
 & \vc{Z}(t) = \vc{Z}(0) + \int_{0}^{t} \vc{b}(\vc{Z}(s)) ds + \vc{W}(t) + (I - (P^{(n)})^{\rs{t}}) \vc{I}(t) \ge \vc{0}, \\
\label{eq:ZYi}
 & \int_{0}^{t} 1(Z_{i}(s)> 0) dI_{i}(s) = 0, \qquad I_{i}(0)=0,\ I_{i} \in \sr{C}^{\uparrow}(\dd{R}_{+},\dd{R}_{+}), \qquad t \ge 0 \ i \in \sr{K},
\end{align}
where $I_{i}$ is nondecreasing process with $I_{i}(0) = 0$, $\vc{b}(\vc{u})$ for $\vc{u} \in \dd{S}$ is the $K$-dimensional vector whose $i$-th entry is $b_{i}(\vc{u})$, and $\vc{W}(t) \equiv (W_{1}(t), W_{2}(t), \ldots, W_{K}(t))$ is a $K$-dimensional martingale defined as
\begin{align}
\label{eq:Wi-1}
  W_{i}(t) & = \sum_{k=1}^{K} \int_{0}^{t} a_{i.k}(\vc{Z}(s)) dB_{k}(s), \qquad t \ge 0, \ i \in \sr{K},
\end{align}
where $a_{i,j}(\vc{u})$ is the $(i,j)$-entry of $A(\vc{u})$, and $\vc{B}(t) \equiv \{B_{k}(t); k \in \sr{K}\}$ is the $K$-dimensional standard Brownian motion which is independent of $\vc{Z}$ and $\vc{I}$.
\end{theorem}

This theorem is proved in \sectn{main-1}. Since $\{\int_{0}^{t} \vc{b}(\vc{Z}(s)) ds + \vc{W}(t); t \ge 0\}$ is a semimartingale, $\vc{Z}$ is called a semimartingale reflecting diffusion, SRD for short, similarly to SRBM for semimartingale reflecting Brownian motion. Let $\Gamma^{(d)}(\vc{u})$ be the $K \times K$ matrix for $s \ge 0$ whose $(i,j)$-entry is
\begin{align}
\label{eq:gdij}
  \gamma^{(d)}_{i,j}(\vc{u}) \equiv \sum_{k=1}^{K} \beta_{k,i,j} \widehat{\mu}_{k}(\vc{u}), \qquad \vc{u} \in \dd{S},
\end{align}
then $\Gamma^{(d)}(s)$ is positive semidefinite (see \app{G-PD} for a proof), and we have

\begin{corollary}
\label{cor:main-1}
Under the same assumptions and notations, the the definition \eq{Wi-1} of $\vc{W}$ can be changed to
\begin{align}
\label{eq:Wi-2}
  W_{i}(t) & = \sum_{k=1}^{K} \int_{0}^{t} \sigma_{A,k} \big(\lambda_{k}(\vc{Z}(s))\big)^{1/2} dB^{(1)}_{k}(s) \nonumber\\
  & \quad + \sum_{k=1}^{K} \int_{0}^{t} a^{(d)}_{k,i}(\vc{Z}(s)) dB^{(2)}_{k}(s), \qquad t \ge 0, \ i \in \sr{K},
\end{align}
where $a^{(d)}_{k,i}(\vc{u})$ is the $(k,i)$-entry of the $K \times K$ matrix $A^{(d)}(\vc{u})$ for $\vc{u} \in \dd{S}$ which is uniquely determined by $\Gamma^{(d)}(\vc{u}) = (A^{(a)}(\vc{u}))^{2}$, and $(\vc{B}^{(1)}, \vc{B}^{(2)})$ is the $2K$-dimensional standard Brownian motion which is independent of $\vc{Z}$ and $\vc{I}$
\end{corollary}

This corollary is proved in the same way as \thr{main-1}, so its proof is omitted. A small advantage of the corollary is that $W_{i}(t)$ is decomposed to the process corresponding to exogenous arrivals and that corresponding to service completions.

\begin{remark}
\label{rem:main-1b}
In the case of the standard GJN, $\lambda^{(n)}_{i}$ and $\mu^{(n)}_{i}$ are constants for each $n \ge 1$. Denote their limit by $\lambda_{i}$ and $\mu_{i}$, respectively. Then, \thr{main-1} shows that $\vc{W}$ is the $K$-dimensional Brownian motion with null drift and the covariance matrix $\Gamma$ whose $(i,j)$-entry is given by
\begin{align}
\label{eq:tGaij}
  \gamma_{i,j} & = \delta_{i,j} \sigma_{A,i}^{2} \lambda_{i} + \sum_{k=1}^{K} \big(p_{ki} (\delta_{i,j} - p_{kj}) + (p_{ki} - \delta_{k,i}) (p_{kj} - \delta_{k,j}) \sigma_{S,k}^{2} \big) \mu_{k},
\end{align}
where $\sigma_{A,i}$ and $\sigma_{S,i}$ are the coefficients of variations of $T_{A,i}$ and $T_{S,i}$, respectively, because $\dd{E}[T_{A,i}] = \dd{E}[T_{S,i}] = 1$. Thus, for the standard GJN, \thr{main-1} agrees with the well known result for its heavy-traffic approximation (e.g., see \cite{ChenYao2001,Reim1984}) because \eq{ga-ij} becomes \eq{tGaij}.
\pend \end{remark}

For application, it is convenient to present the SDE \eq{Z-1} through a test function. This is easily done by Ito integration formula (e.g., see Theorem 17.18 of \cite{Kall2001}). Namely, for $f \in C^{2}_{b}(\dd{R}^{K},\dd{R})$, we have
\begin{align}
\label{eq:fZt}
  f(\vc{Z}(t)) & = f(\vc{Z}(0)) + \int_{0}^{t} \sum_{i \in \sr{K}} f'_{i}(\vc{Z}(s)) b_{i}(\vc{Z}(s)) ds \nonumber\\
  & \quad + \int_{0}^{t} \sum_{i,k \in \sr{K}} \Big(\frac 12 f''_{i,k}(\vc{Z}(s)) \gamma_{i,k}(\vc{Z}(s)) ds + f'_{i}(\vc{Z}(s)) a_{i,k}(\vc{Z}(s)) dB_{k}(s) \Big) \nonumber\\
  & \quad + \int_{0}^{t} \sum_{i, k \in \sr{K}} f'_{i}(\vc{Z}(s)) (\delta_{k,i} - p_{k,i}) d I_{k}(s), \qquad t \ge 0,
\end{align}
where $f'_{i}(\vc{u})$ is the partial derivative of $f(\vc{u})$ with respect to $u_{i}$, and $f''_{i,j}(\vc{u})$ is the partial derivative of $f(\vc{u})$ with respect to $u_{i}$ and $u_{j}$ for $\vc{u} = (u_{1}, u_{2}, \ldots, u_{K})$ in $\dd{R}^{K}$. We may consider the pair $(\vc{Z},\vc{I})$ to be the solution of the equation \eq{fZt} under the conditions \eq{ZYi}. Let $R = I - P$. Finding this solution is called a \emph{constrained martingale problem with reflection matrix $R$}. In general, this problem is defined for a general continuous Markov process with state space $\dd{S}$ and reflection matrix $R$ which is completely-$S$.

\begin{definition}[Constrained martingale problem]
\label{dfn:c-maringale-p}
For any probability distribution $\pi$ on $(\dd{S},\sr{B}(\dd{S}))$, a pair of $K$-dimensional continuous processes $(\vc{Z},\vc{I})$ on some stochastic basis $(\Omega,\dd{F},\sr{F},\dd{P})$ is called the solution of a constrained martingale problem with reflection matrix $R$ if
\begin{align}
\label{eq:martingale-p1}
 & \mbox{$\vc{Z}$ is a Markov process with state space $\dd{S}$ and generator $G$ on $\dd{S}_{+}$},\\
\label{eq:martingale-p2}
 & \dd{P}[\vc{Z} \in A] = \pi(A), \quad A \in \sr{B}(\dd{S}),\\
\label{eq:martingale-p3}
 & f(\vc{Z}(t)) - \int_{0}^{t} Gf(\vc{Z}(s)) ds \nonumber\\
 & \phantom{f(\vc{Z}(t))} - \sum_{i,k \in \sr{K}} \int_{0}^{t} r_{ki} f'_{i}(\vc{Z}(s)) dI_{k}(s) \; \mbox{ is a local $\dd{F}$-martingale},
\end{align}
and \eq{ZYi} holds, where $r_{k,i}$ is the $(i,j)$ entry of $R$.
\end{definition}

This definition is taken from Definition 3.6 of \cite{Dai1990}, which assumes that $\vc{Z}$ is a semimartingale reflecting Brownian motion, SRBM for short, but easy to be extended for a general continuous Markov process.

Return to $(\vc{Z},\vc{I})$ satisfying \eq{fZt} and \eq{ZYi}. For $f \in C^{2}_{b}(\dd{R}^{K},\dd{R})$, define the generator $G$ as
\begin{align}
\label{eq:G}
  Gf(\vc{u}) = \sum_{i \in \sr{K}} f'_{i}(\vc{u}) b_{i}(\vc{u}) + \sum_{i,k \in \sr{K}} \frac 12 f''_{i,k}(\vc{u}) \gamma_{i,k}(\vc{u}), \qquad \vc{u} \in \dd{S},
\end{align}
then we can see that $(\vc{Z},\vc{I})$ is the solution of the constrained martingale problem  because $\int_{0}^{t} f'_{i}(\vc{Z}(s)) a_{i,j}(\vc{Z}(s)) dB_{j}(s)$ in \eq{fZt} is a martingale. This suggests that it may be possible to derive the heavy-traffic limit of $\widehat{\vc{L}}^{(n)}$ through the constrained martingale problem. This idea will be considered for the fully state-dependent GJN in \sectn{challenge}.

\subsection{Propositions for the proof of \thr{main-1}}
\label{sec:outline}

To prove \thr{main-1}, we present key results as Propositions \prot{Sgn-C-tight} and \prot{Sgn-limit}, which will be proved in \sectn{p-proposition}. Then, the proof is completed based on these propositions and \lem{pqv-Brown}. To this end, we define the fluid scaled process for $N^{(n)}_{e,i}$ as
\begin{align*}
    & \ol{N}^{(n)}_{e,i}(t) = \frac 1n N^{(n)}_{e,i}(nt).
\end{align*}
Similarly, $\ol{N}^{(n)}_{d,i}$, $\ol{U}^{(n)}_{i}$, $\ol{V}^{(n)}_{i}$ and $\ol{V}^{(n)}_{i}$ are defined. Similarly to $\widehat{L}^{(n)}_{i}$, we introduce notations for diffusion scaled processes $\widehat{M}^{(n)}_{i}$, $\widehat{M}^{(n)}_{e,i}$, $\widehat{M}^{(n)}_{d,i}$, $\widehat{e}^{(n)}_{i}$, $\widehat{C}^{(n)}_{i}$, $\widehat{R}^{(n)}_{e,i}$, $\widehat{R}^{(n)}_{d,i}$, $\widehat{I}^{(n)}_{i}$ and $\widehat{H}^{(n)}_{i}$. For example,
\begin{align}
\label{eq:hni-system}
\begin{split}
  & \widehat{C}^{(n)}_{i}(t) = n^{-1/2} C^{(n)}_{i}(nt) = \int_{0}^{t} n^{1/2} \widehat{\widetilde{b}}^{(n)}_{i}(\widehat{\vc{L}}^{(n)}(s)) ds,\\
  & \widehat{H}^{(n)}_{i}(t) = \widehat{L}^{(n)}_{i}(0) + \widehat{C}^{(n)}_{i}(t) + \widehat{M}^{(n)}_{i}(t) + \widehat{e}^{(n)}_{i}(t),\\
  & \widehat{I}^{(n)}_{i}(t) = n^{-1/2} I^{(n)}_{i}(nt) = \int_{0}^{t} n^{1/2} \widetilde{\mu}^{(n)}_{i}(\widehat{\vc{L}}^{(n)}(s)) 1(\widehat{L}^{(n)}_{i}(s) = 0) ds, 
\end{split}
\end{align}
where $\widehat{\widetilde{b}}^{(n)}_{i}$ is defined in \eq{hat-system} for $\widetilde{b}^{(n)}_{i}$ of \eq{tbni-1}. Obviously, all of these processes are adapted to $\widehat{\dd{F}}^{(n)}$, and $\widehat{M}^{(n)}_{i}$ for $i \in \sr{K}$ is a martingale with respect to the common filtration $\widehat{\dd{F}}^{(n)}$. Similarly to $\widehat{\vc{L}}^{(n)}$, the vector versions of these notations are denoted by bold-face letters. Note that
\begin{align}
\label{eq:oUVni}
 & \ol{U}^{(n)}_{i}(t) = \int_{0}^{t} \widehat{\lambda}^{(n)}_{i}(\widehat{\vc{L}}^{(n)}(s)) ds, \qquad \ol{V}^{(n)}_{i}(t) = \int_{0}^{t} \widehat{\mu}^{(n)}_{i}(\widehat{\vc{L}}^{(n)}(s)) ds,\\
\label{eq:oNnei}
  & \ol{N}^{(n)}_{e,i}(t) = \frac 1n A_{i}(n \ol{U}^{(n)}_{i}(t)), \quad \ol{N}^{(n)}_{d,i}(t) = \frac 1n S_{i}(n \ol{V}^{(n)}_{i}(t)),\\
\label{eq:hMni}
 & \widehat{M}^{(n)}_{i}(t) = \widehat{M}^{(n)}_{e,i}(t) + \sum_{k \in \sr{K}} \left(\widehat{M}^{(n)}_{p,ki}(t) + (p^{(n)}_{ki} - \delta_{k,i}) \widehat{M}^{(n)}_{d,k}(t)\right).
\end{align}

Then, it follows from the Skorohod equation \eq{Lni-SM1} together with \eq{LnYni} in \lem{Lni-SM1}, we have their diffusion scaled versions as
\begin{align}
\label{eq:hLni-SM1}
  & \widehat{L}^{(n)}_{i}(t) = \widehat{L}^{(n)}_{i}(0) + \widehat{H}^{(n)}_{i}(t) + \widehat{I}^{(n)}_{i}(t) - \sum_{k \in \sr{K}} p^{(n)}_{ki} \widehat{I}^{(n)}_{k}(t) \ge 0,\\
\label{eq:hLnYni}
  &  \widehat{I}^{(n)}_{i}(0)=0, \quad \widehat{I}^{(n)}_{i} \in \sr{D}^{\uparrow}(\dd{T},\dd{R}_{+}), \quad \int_{0}^{t} \widehat{L}^{(n)}_{i}(s) d\widehat{I}^{(n)}_{i}(s) = 0, \quad t \ge 0, \ i \in \sr{K},
\end{align}
Hence, we can consider $\widehat{\vc{L}}^{(n)}$ as the solution of a Skorohod problem for the reflecting process generated by $\widehat{\vc{H}}^{(n)}$, where the state space of $\widehat{\vc{H}}^{(n)}$ is $\dd{R}^{K}$. Thus, we cannot directly define $\widehat{\vc{L}}^{(n)}$, but we obtain it as a solution of the Skorohod problem.

To present two propositions below, we define the tuple $\vc{\Sigma}^{(n)}$ for $n \ge 1$ as
\begin{align}
\label{eq:Sgn}
  \vc{\Sigma}^{(n)} = \big(\ol{\vc{N}}^{(n)}_{e}, \ol{\vc{N}}^{(n)}_{d}, \widehat{\vc{L}}^{(n)}, \widehat{\vc{C}}^{(n)}, \widehat{\vc{M}}^{(n)}, \pqvb{\widehat{\vc{M}}^{(n)}}, \oqvb{\widehat{\vc{M}}^{(n)}}, \widehat{\vc{I}}^{(n)} , \widehat{\vc{e}}^{(n)} \big).
\end{align}
Note that $\vc{\Sigma}^{(n)}$ is adapted with respect to the filtration $\widehat{\dd{F}}^{(n)}$. In what follows, we assume (\sect{partially-SD}.d), namely, $\widehat{\vc{L}}^{(n)}(0)$ is tight.

\begin{proposition}
\label{pro:Sgn-C-tight}
$\|\widehat{\vc{e}}^{(n)}\|^{*}_{t} \to 0$ in probability as $n \to \infty$ for each $t \ge 0$, and $\{\vc{\Sigma}^{(n)}; n \ge 1\}$ is $C$-tight.
\end{proposition}

By this proposition, there is a subsequence for any sub-sequence of $\vc{\Sigma}^{(n)}$ such that it converges weakly and its weak limit is a continuous process. Since the weak limit of $\vc{e}^{(n)}$ vanishes, we denote this limit by
\begin{align}
\label{eq:Sg-1}
  \vc{\Sigma}^{(\infty)} \equiv \big(\ol{\vc{N}}^{(\infty)}_{e}, \ol{\vc{N}}^{(\infty)}_{d}, \vc{L}^{(\infty)}, \vc{C}^{(\infty)}, \vc{M}^{(\infty)}, \pqvb{\vc{M}}^{(\infty)}, \oqvb{\vc{M}}^{(\infty)}, \vc{I}^{(\infty)}, \vc{0} \big).
\end{align}
It is expected that $\vc{M}^{(\infty)}$ is a martingale, $\pqvb{\vc{M}}^{(\infty)} = \pqvb{\vc{M}^{(\infty)}}^{(\infty)}$ and $\oqvb{\vc{M}}^{(\infty)} = \oqvb{\vc{M}^{(\infty)}}^{(\infty)}$, but these facts have to be proved.
 
\begin{proposition}
\label{pro:Sgn-limit}
Denote $\vc{L}^{(\infty)}, \vc{C}^{(\infty)}$, $\vc{M}^{(\infty)}$ and $\vc{I}^{(\infty)}$ by $\vc{Z}$, $\vc{C}$, $\vc{M}$ and $\vc{I}$, respectively, and let $\dd{F}^{(Z,M)}$ be the filtration generated by processes $\vc{Z}$ and $\vc{M}$, then
\begin{align}
\label{eq:oNedi}
\begin{split}
  \ol{N}^{(\infty)}_{e,i}(t) & =  \ol{N}_{e,i}(t) \equiv \int_{0}^{t} \widehat{\lambda}_{i}(\vc{Z}(s)) ds,\\
  \quad \ol{N}^{(\infty)}_{d,i}(t) & =  \ol{N}_{d,i}(t) \equiv \int_{0}^{t} \widehat{\mu}_{i}(\vc{Z}(s)) ds,
\end{split} \qquad t \ge 0, \ i \in \sr{K}, 
\end{align}
$\vc{M}$ is a martingale with respect to $\dd{F}^{(Z,M)}$, $\pqvb{\vc{M}}^{(\infty)} = \pqvb{\vc{M}}$ and $\oqvb{\vc{M}}^{(\infty)} = \oqvb{\vc{M}}$.  Hence, 
\begin{align}
\label{eq:Sg-2}
  \vc{\Sigma}^{(\infty)} = \vc{\Sigma} \equiv \big(\ol{\vc{N}}_{e}, \ol{\vc{N}}_{d}, \vc{Z}, \vc{C}, \vc{M}, \pqvb{\vc{M}}, \pqvb{\vc{M}}, \vc{I} , \vc{0} \big).
\end{align}
In addition, the following Skorohod equation holds.
\begin{align}
\label{eq:Z-2}
   & \vc{Z}(t) = \vc{L}(0) + \vc{C}(t) + \vc{M}(t) + \vc{I} (I - P^{\rs{t}})(t) \ge \vc{0}, \qquad \\
\label{eq:YZt}
   & I_{i}(0) = 0, \quad Y_{i} \in \sr{C}^{\uparrow}(\dd{T},\dd{R}_{+}), \quad \int_{0}^{t} Z_{i}(s) dI_{i}(s) = 0, \quad t \ge 0, \ i \in \sr{K}.
\end{align}
where $\vc{C}(t)$ is the $K$ dimensional vector whose $i$-th entry $C_{i}(t)$ is
\begin{align}
\label{eq:Ci}
 & C_{i}(t) = \int_{0}^{t} b_{i}(\vc{Z}(s)) ds, \qquad i \in \sr{K}.
\end{align}
Furthermore, 
\begin{align}
\label{eq:pqvMij-1}
   & \pqvb{M_{i},M_{j}}_{t} = \delta_{i,j} \sigma_{A,j}^{2} \int_{0}^{t} \widehat{\lambda}_{i}(\vc{Z}(s)) ds + \sum_{k \in \sr{K}} \int_{0}^{t} \beta_{k,i,j} \widehat{\mu}_{k}(\vc{Z}(s)) ds, \quad i,j \in \sr{K},\\
\label{eq:LS0}
 & \int_{0}^{t} 1(\vc{L}(s) \in \dd{S}_{0}) ds = 0, \qquad t \ge 0.
\end{align}
\end{proposition}\medskip

Propositions \prot{Sgn-C-tight} and \prot{Sgn-limit} are proved in Sections \sect{Sgn-C-tight} and \sect{Sgn-limit}, respectively.

\subsection{Key lemmas for weak convergence}
\label{sec:key-lemmas}

We refer to \lem{C-tight} and the following lemmas to prove Propositions \prot{Sgn-C-tight} and \prot{Sgn-limit} and \thr{main-1}.

\begin{lemma}[$\mbox{\cite[Theorem VI.4.13, p.\,358]{JacoShir2003}}$]
\label{lem:Mn-tight}
For $n\in\dd{N}$, let $\vc{M}^{(n)}$ be a square-integrable $K$-dimensional martingale whose $i$-th entry is $M^{(n)}_{i}$ with $M^{(n)}_{i}(0)=0$ a.s. If the sequence $\sum_{i=1}^{K} \br{M^{(n)}_{i}}$ is $C$-tight in $\sr{D}(\dd{R}_{+},\dd{R}^{K})$ then the sequence $\vc{M}^{(n)}$ is tight in $\sr{D}(\dd{R}_{+},\dd{R}^{K})$.
\end{lemma}

\begin{lemma}[$\mbox{\cite[Corollary VI.6.30, p.\,385]{JacoShir2003}}$]
\label{lem:vMn-2}
For $n\in\dd{N}$, let $\vc{M}^{(n)}$ be a $K$-dimensional local martingale, and assume that $\vc{M}^{(n)} \os{w}{\to} \vc{M}^{(\infty)}$ for some $\vc{M}^{(\infty)} \in \sr{D}(\dd{T},\dd{R}^{K})$ and
\begin{align}
\label{eq:vMn-2}
  \sup_n\E(\sup_{s\le t}\|\Delta \vc{M}^{(n)}(s)\|)<\infty \qquad \text{for all $t \ge 0$}.
\end{align}
Then $(\vc{M}^{(n)},[\vc{M}^{(n)}]) \os{w}{\to} (\vc{M}^{(\infty)},[\vc{M}^{(\infty)}])$ as $n \to \infty$.
\end{lemma}

\begin{lemma}[Theorem 7.2 of \cite{ChenYao2001}]
\label{lem:Skorohod}
For every $\vc{X} \in \sr{D}(\dd{T},\dd{R}^{K})$, there exists a unique pair $(\vc{Z}^{X},\vc{I}^{X})$ of $K$-dimensional vector processes such that $\vc{Z}^{X} \in \sr{D}(\dd{T},\dd{S}^{K})$, $Y^{X}_{i} \in \sr{D}^{\uparrow}(\dd{T},\dd{R}_{+})$ for $i \in \sr{K}$ and the following equations hold.
\begin{align}
\label{eq:Skorohod-1}
 & \vc{Z}^{X}(t) = \vc{X}(t) + (I - P^{\rs{t}}) \, \vc{I}^{X}(t), \qquad t \ge 0,\\
\label{eq:Skorohod-2}
 & I^{X}_{i}(0)=0, \qquad \int_{0}^{t} Z^{X}_{i}(s) dY^{X}_{i}(s) = 0, \qquad t \ge 0, \ i \in \sr{K}.
\end{align}
Furthermore, there is a Lipschitz continuous mapping $f$ from $\sr{D}(\dd{T},\dd{S})$ to $\sr{D}(\dd{T},\dd{S}^{2})$ under the uniform norm $\|\cdot\|^{*}_{t}$ for $t \ge 0$ such that
\begin{align}
 \label{eq:Skorohod-map}
 f(\vc{X}) = (\vc{Z}^{X}, \vc{I}^{X}), \qquad n \ge 1.
\end{align}
\end{lemma}

\subsection{Proof of \thr{main-1}}
\label{sec:main-1}

By \pro{Sgn-limit}, the Skorohod equations \eq{Z-2} and \eq{YZt} yield \eq{Z-1} if $\vc{M} = \vc{W}$ is proved, where recall that $\vc{W}$ is defined in \thr{main-1}. To proved this equality, we apply \lem{pqv-Brown} to the predictable quadratic variation matrix $\pqvb{\vc{M}}$ defined by \eq{pqvMij-1}. For $\phi_{i,k}$ of \lem{pqv-Brown}, we define 
\begin{align*}
 & \phi_{ik}(\vc{u}) = a_{i,k} (\vc{u}), \qquad \vc{u} \in \dd{S},\ i,k \in \sr{K}
\end{align*}
Then, by the definition $A(\vc{u})$ and \eq{pqvMij-1} in \pro{Sgn-limit},
\begin{align*}
  \pqvb{M_{i},M_{j}}_{t} = \int_{0}^{t} \gamma_{i,j}(\vc{Z}(s) ds = \sum_{k=1}^{K} \int_{0}^{t} \phi_{ik}(s) \phi_{jk}(s) ds.
\end{align*}
Hence, by \lem{pqv-Brown}, this yields
\begin{align*}
 & M_{i}(t) = \sum_{k=1}^{K} \int_{0}^{t} \phi_{ik}(\vc{Z}(s)) dB_{k}(s) = \sum_{k=1}^{K} \int_{0}^{t} a_{ik}(\vc{Z}(s)) dB_{k}(s).
\end{align*}
Thus, $\vc{M} = \vc{W}$ is proved.

It remains to prove that $\vc{Z}$ is a unique solution of the Skorohod equations \eq{Z-1} and \eq{ZYi}. For the given $\vc{H} \equiv \vc{Z}(0) + \vc{C} + \vc{M}$, the Skorohod equations uniquely determine the solution $(\vc{Z},\vc{I})$. However, this does not work for proving the uniqueness because $\vc{H}$ is a function of $\vc{Z}$. Thus, we need to prove that $\vc{Z}$ is a uniquely detertermined by the SED \eq{Z-1} with \eq{ZYi}. This can be done due to the Lipschitz continuity conditions in (\sect{partially-SD}.b) as shown below. 

We first note that $\gamma_{i,j}(\vc{u})$ is Lipschitz continuous by (\sect{partially-SD}.b). Let us call a $K \times K$ matrix function of $\vc{u} \in \dd{S}$ Lipschitz continuous if all its entries are Lipschitz continuous functions of $\vc{u} \in \dd{S}$. Thus, $\Gamma(\vc{u})$ is Lipschitz continuous. Then, by Theorem 7.2.6 of \cite{HornJohn2013}, $A(\vc{u}) = p(\Gamma(\vc{u}))$ holds for the Lagrange interpolating polynomial $p$. This implies that $A(\vc{u})$ is Lipschitz continuous, namely, $a_{k,i}(\vc{u})$ is a Lipschitz continuous function of $\vc{u}$ for $k,i \in \sr{K}$. Furthermore, $b_{i}(\vc{u})$ is also Lipschitz continuous in $\vc{u}$ for $i \in \sr{K}$ and bounded, and $a_{k,i}(\vc{u})$ is bounded by (\sect{partially-SD}.b). Hence, by \lem{Skorohod}, $\vc{Z}$ is a unique solution of the SED \eq{Z-1} with \eq{ZYi}. This completes the proof of \thr{main-1}.

\section{Proofs of Propositions \prot{Sgn-C-tight} and \prot{Sgn-limit}}
\label{sec:p-proposition}
\setnewcounter

In this section, we prove Propositions \prot{Sgn-C-tight} and \prot{Sgn-limit}  in Sections \sect{Sgn-C-tight} and \sect{Sgn-limit}. To prove these propositions, key ingredients are optional and predictable quadratic variations. We first compute these quadratic variations for martingales to be used.

\subsection{Quadratic variation of the martingale $\vc{M}^{(n)}$}
\label{sec:QCV-counting}

To compute the quadratic variations of  $\vc{M}^{(n)}$, we first compute the optional and predictable covariations of the martingales for $M^{(n)}_{e,i}$, $M^{(n)}_{d,j}$ and $M^{(n)}_{p,ki}$ which constitute $M^{(n)}_{i}$ for $i \in \sr{K}$. They are given in the two lemmas below. Because their proofs are just computations, we defer them to \app{qvMnedij}.

\begin{lemma}
\label{lem:qvMnedij}
For $i,j \in \sr{K}$ and $t \ge 0$,
\begin{align}
\label{eq:cvs-Mneij}
 & \oqvb{M^{(n)}_{e,i},M^{(n)}_{e,j}}_{t} = \delta_{i,j} \sigma_{A}^{2} N^{(n)}_{e,i}(t) + Q_{M^{(n)}_{e,i},M^{(n)}_{e,j}}(t),\\
\label{eq:cvs-Mndij}
 & \oqvb{M^{(n)}_{d,i},M^{(n)}_{d,j}}_{t} = \delta_{i,j} \sigma_{S}^{2} N^{(n)}_{d,i}(t) + Q_{M^{(n)}_{d,i},M^{(n)}_{d,j}}(t),\\
\label{eq:pcv-Mnedij}
  & \pqvb{M^{(n)}_{e,i},M^{(n)}_{e,j}}_{t} = \delta_{i,j} \sigma_{A}^{2} N^{(n)}_{e,i}(t),\qquad
   \pqvb{M^{(n)}_{d,i},M^{(n)}_{d,j}}_{t} = \delta_{i,j} \sigma_{S}^{2} N^{(n)}_{d,i}(t).
\end{align}
\end{lemma}

\begin{lemma}
\label{lem:Mnedqij}
For $i,j,k \in \sr{K}$ and $t \ge 0$, we have
\begin{align}
\label{eq:qvMnedqij}
 & \oqv{M^{(n)}_{e,i}, M^{(n)}_{d,j}}_{t} = Q_{M^{(n)}_{e,i}, M^{(n)}_{d,j}}, \quad \oqv{M^{(n)}_{e,i}, M^{(n)}_{p,kj}}_{t} = Q_{M^{(n)}_{e,i}, M^{(n)}_{p,kj}}(t), \\
\label{eq:qvMndqkij}
 & \oqvb{M^{(n)}_{d,k}, M^{(n)}_{p,ki}}_{t} = Q_{M^{(n)}_{d,k}, M^{(n)}_{p,ki}}(t), \quad \oqvb{M^{(n)}_{d,ki}, M^{(n)}_{p,k'j}}_{t} = Q_{M^{(n)}_{p,ki}, M^{(n)}_{p,k'j}}(t), \mbox{ for } k \not= k',\\
\label{eq:qvMnqkij}
 & \oqv{M^{(n)}_{p,ki},M^{(n)}_{p,kj}}_{t} = p^{(n)}_{ki} (\delta_{i,j} - p^{(n)}_{kj}) N^{(n)}_{d,k}(t) + Q_{M^{(n)}_{p,ki},M^{(n)}_{p,kj}}(t),
\end{align}
and their predictable covariations are given by
\begin{align}
\label{eq:pqvMnedqijk}
 & \pqv{M^{(n)}_{e,i}, M^{(n)}_{d,j}}_{t} = \pqv{M^{(n)}_{e,i}, M^{(n)}_{p,kj}}_{t} = \pqvb{M^{(n)}_{d,k}, M^{(n)}_{p,ki}}_{t} = \pqvb{M^{(n)}_{d,ki}, M^{(n)}_{p,k'j}}_{t} = 0, \mbox{ for } k \not= k',\\
\label{eq:pcvMnqkij}
 & \pqv{M^{(n)}_{p,ki},M^{(n)}_{p,kj}}_{t} = p^{(n)}_{ki} (\delta_{i,j} - p^{(n)}_{kj}) N^{(n)}_{d,k}(t).
\end{align}
\end{lemma}
 
We are now ready to compute the optional and predictable covariations $\oqvb{M^{(n)}_{i},M^{(n)}_{j}}$ and $\pqvb{M^{(n)}_{i},M^{(n)}_{j}}$ for $i,j \in \sr{K}$.

\begin{lemma}
\label{lem:pqvMnij-1}
For the martingales $M^{(n)}_{i}$ and $M^{(n)}_{i}$ for $i,j \in \sr{K}$, their predictable covariation is obtained as
\begin{align}
\label{eq:pqvMnij-1}
   \pqvb{M^{(n)}_{i},M^{(n)}_{j}}_{t} & = \delta_{i,j} \sigma_{A,j}^{2} N^{(n)}_{e,i}(t) \nonumber\\
   & \quad + \sum_{k \in \sr{K}} \big(p^{(n)}_{ki} (\delta_{i,j} - p^{(n)}_{kj}) + (p^{(n)}_{ki} - \delta_{k,i}) (p^{(n)}_{kj} - \delta_{k,j}) \sigma_{S,k}^{2} \big) N^{(n)}_{d,k}(t),
\end{align}
while their optional quadratic and covariations are obtained as
\begin{align}
\label{eq:qvMnij-1}
 & \oqvb{M^{(n)}_{i},M^{(n)}_{j}}_{t} = \pqvb{M^{(n)}_{i},M^{(n)}_{j}}_{t} + Q_{M^{(n)}_{e,i},M^{(n)}_{e,j}}(t) \nonumber\\
 & \quad + \sum_{k \in \sr{K}} \sum_{k' \in \sr{K}} Q_{M^{(n)}_{p,ki} + (p^{(n)}_{ki} - \delta_{k,i}) M^{(n)}_{d,k}, M^{(n)}_{p,k'j} + (p^{(n)}_{k'j} - \delta_{k',j})  M^{(n)}_{d,k'}}(t) \nonumber\\
 & \quad + \sum_{k' \in \sr{K}} Q_{M^{(n)}_{e,i}, M^{(n)}_{p,k'j} + (p^{(n)}_{k'j} - \delta_{k,i}) M^{(n)}_{d,k'}}(t) + \sum_{k \in \sr{K}} Q_{M^{(n)}_{p,ki} + (p^{(n)}_{k'j} - \delta_{k,i}) M^{(n)}_{d,k}, M^{(n)}_{e,j}}(t),
\end{align}
where recall that $Q_{X,Y}(t)$ is a martingale defined by \eq{Q-MM'} for purely atomic semimartingales $X$ and $Y$, which are martingales in the present case.
\end{lemma}

\begin{proof}
To prove \eq{pqvMnij-1} and \eq{qvMnij-1}, we first derive their optional covariations. From \eq{Mni}, their optional covariations can be written as
\begin{align}
\label{eq:MiMj-ocv-1}
 & \oqvb{M^{(n)}_{i},M^{(n)}_{j}}_{t} \nonumber\\
 & = \oqvb{M^{(n)}_{e,i},M^{(n)}_{e,j}}_{t} + \sum_{k \in \sr{K}} \sum_{k' \in \sr{K}} \oqvb{M^{(n)}_{p,ki} + (p^{(n)}_{ki} - \delta_{k,i}) M^{(n)}_{d,k}, M^{(n)}_{p,k'j} + (p^{(n)}_{k'j} - \delta_{k',j})  M^{(n)}_{d,k'}}_{t} \nonumber\\
 & \quad + \sum_{k' \in \sr{K}} \oqvb{M^{(n)}_{e,i}, M^{(n)}_{p,k'j} + (p^{(n)}_{k'j} - \delta_{k',j}) M^{(n)}_{d,k'}}_{t} + \sum_{k \in \sr{K}} \oqvb{M^{(n)}_{p,ki} + (p^{(n)}_{ki} - \delta_{k,i}) M^{(n)}_{d,k}, M^{(n)}_{e,j}}_{t}.
\end{align}
Thus, we need to compute the three summation groups of the optional covariations because we already know about the first term $\oqvb{M^{(n)}_{e,i},M^{(n)}_{e,j}}_{t}$ by \lem{qvMnedij}.

For the first group, by \lem{Mnedqij}, the predictable covariations for the optional ones in the summation over $k \not=k'$ vanish, so the summation of those predictable covariations can be reduced for $k=k'$, which is:
\begin{align}
\label{eq:MiMj-ocv-1-2nd}
 & \pqvb{M^{(n)}_{p,ki} + (p^{(n)}_{ki} - \delta_{k,i}) M^{(n)}_{d,k}, M^{(n)}_{p,kj} + (p^{(n)}_{kj} - \delta_{k,j})  M^{(n)}_{d,k}}_{t} \nonumber\\
 & \quad = \pqvb{M^{(n)}_{p,ki}, M^{(n)}_{p,kj}}_{t} + (p^{(n)}_{ki} - \delta_{k,i}) \pqvb{M^{(n)}_{d,k}, M^{(n)}_{p,kj}}_{t} + (p^{(n)}_{kj} - \delta_{k,j}) \pqvb{M^{(n)}_{d,k}, M^{(n)}_{p,ki}}_{t} \nonumber\\
 & \qquad + (p^{(n)}_{ki} - \delta_{k,i}) (p^{(n)}_{kj} - \delta_{k,j}) \pqvb{M^{(n)}_{d,k}, M^{(n)}_{d,k}}_{t} \nonumber\\
 & \quad = \pqvb{M^{(n)}_{p,ki}, M^{(n)}_{p,kj}}_{t} + (p^{(n)}_{ki} - \delta_{k,i}) (p^{(n)}_{kj} - \delta_{k,j}) \pqvb{M^{(n)}_{d,k}, M^{(n)}_{d,k}}_{t} \nonumber\\
 & \quad = \big(p^{(n)}_{ki} (\delta_{i,j} - p^{(n)}_{kj}) + (p^{(n)}_{ki} - \delta_{k,i}) (p^{(n)}_{kj} - \delta_{k,j}) \sigma_{S,k}^{2} \big) N^{(n)}_{d,k}(t).
\end{align}

For the third and forth groups in \eq{MiMj-ocv-1}, the predictable covariations vanish because
\begin{align}
\label{eq:MiMj-ocv-1-34}
  \pqvb{M^{(n)}_{e,i}, M^{(n)}_{p,k'j} + (p^{(n)}_{k'j} - \delta_{k',i}) M^{(n)}_{d,k'}}_{t} = \pqvb{M^{(n)}_{p,ki} + (p^{(n)}_{ki} - \delta_{k,i}) M^{(n)}_{d,k}, M^{(n)}_{e,j}}_{t} = 0,
\end{align}
by \lem{Mnedqij}. Thus, we obtain \eq{pqvMnij-1}. It remains to prove \eq{qvMnij-1}. Obviously, this is immediate from \eq{pqvMnij-1} and \lem{cqv-atomic}.
\end{proof}

\subsection{Proof of \pro{Sgn-C-tight}}
\label{sec:Sgn-C-tight}

We first note the following simple facts

\begin{lemma}
\label{lem:ni-bound}
\begin{align}
\label{eq:lani-bound}
 & 0 < \liminf_{n \to \infty} \inf_{s \ge 0} \widehat{\lambda}^{(n)}_{i}(\widehat{\vc{L}}^{(n)}(s)) \le \limsup_{n \to \infty} \sup_{s \ge 0} \widehat{\lambda}^{(n)}_{i}(\widehat{\vc{L}}^{(n)}(s)) < \infty, \quad \ i \in \sr{E},\\
\label{eq:muni-bound}
 & 0 < \liminf_{n \to \infty} \inf_{s \ge 0} \widehat{\mu}^{(n)}_{i}(\widehat{\vc{L}}^{(n)}(s)) \le \limsup_{n \to \infty} \sup_{s \ge 0} \widehat{\mu}^{(n)}_{i}(\widehat{\vc{L}}^{(n)}(s)) < \infty, \quad \ i \in \sr{K},\\
\label{eq:bni-bound}
 & \limsup_{n \to \infty} \sup_{s \ge 0} n^{1/2}|\widehat{b}^{(n)}_{i}(\widehat{\vc{L}}^{(n)}(s))| < \infty, \qquad \ i \in \sr{K}.
\end{align}

\end{lemma}

This lemma is easily proved by (\sect{partially-SD}.b) and the fact that
\begin{align*}
  \widehat{\lambda}^{(n)}_{i}(\widehat{\vc{L}}^{(n)}(s)) = \lambda^{(n)}_{i}(\vc{L}^{(n)}(ns)), \qquad \widehat{\mu}^{(n)}_{i}(\widehat{\vc{L}}^{(n)}(s)) = \mu^{(n)}_{i}(\vc{L}^{(n)}(ns)). 
\end{align*}

We prepare one more auxiliary lemma. 

\begin{lemma}
\label{lem:Nnedi<e}
For each $\varepsilon > 0$, $t \ge 0$ and $i \in \sr{K}$, there are $c_{1}, c_{2}>0$ and $n_{1} \ge 1$ such that
\begin{align}
\label{eq:Nnedi<e}
 & \dd{P}[\ol{N}^{(n)}_{e,i}(t) > c_{1}\, t] < \varepsilon, \qquad \dd{P}[\ol{N}^{(n)}_{d,i}(t) > c_{2}\, t] < \varepsilon, \qquad \forall n \ge n_{1},
\end{align}
and $\ol{N}^{(n)}_{e,i}$ and $\ol{N}^{(n)}_{d,i}$ are uniformly integrable over $n \ge 1$ for $i \in \sr{K}$.
\end{lemma}

\begin{proof}
For $i \in \sr{E}$, let
\begin{align}
\label{eq:oc}
  \ol{c} = \limsup_{n \to \infty} \sup_{s \ge 0} \widehat{\lambda}^{(n)}_{i}(\widehat{\vc{L}}^{(n)}(s)),
\end{align}
then $\ol{U}^{(n)}_{i}(t) \le \ol{c}\, t$, so \eq{oNnei} and the strong law of large numbers yield
\begin{align}
\label{eq:oNnei-upper}
  \ol{N}^{(n)}_{e,i}(t) & = \frac 1n A_{i}(n \ol{U}^{(n)}_{i}(t)) \le \frac 1n A_{i}(n\, \ol{c}\, t) \to \ol{c}\, t, \qquad n \to \infty.
\end{align}
Hence, the first equality in \eq{Nnedi<e} clearly follows from \eq{oNnei-upper} by choosing $c_{1} > \ol{c}$. Similarly, the second inequality in it is proved. The uniform integrability of $\ol{N}^{(n)}_{e,i}$ and $\ol{N}^{(n)}_{d,i}$ are immediate from \eq{Nnedi<e} and \eq{oNnei-upper}.
\end{proof}

We prove the $C$-tightness of $\vc{\Sigma}^{(n)}$ by five steps (S.1)--(S.5).\bigskip

\noindent (S.1) \; $\widehat{\vc{C}}^{(n)}$, $\ol{\vc{N}}^{(n)}_{e}$ and $\ol{\vc{N}}^{(n)}_{d}$ are $C$-tight.

\begin{proof}
For the $C$-tightness of $\widehat{\vc{C}}^{(n)}$ easily follows from the fact that $\widehat{C}^{(n)}_{i}(t)$ is uniformly Lipschitz continuous in $t \ge 0$ by the definition \eq{hni-system} for $\widehat{C}_{i}$ and \eq{bni-bound} in \lem{ni-bound}.

We next prove the $C$-tightness of $\widehat{\vc{N}}^{(n)}_{e}$. For $i \in \sr{E}$, from \eq{oNnei},
\begin{align}
\label{eq:olNnei}
  \ol{N}^{(n)}_{e,i}(t) & = \frac 1n A_{i}(n \ol{U}^{(n)}_{i}(t)) = \ol{U}^{(n)}_{i}(t) \frac {A_{i}(n \ol{U}^{(n)}_{i}(t))}{n \ol{U}^{(n)}_{i}(t)}. 
\end{align}
Here, $\ol{U}^{(n)}_{i}(t) = \int_{0}^{t} \widehat{\lambda}^{(n)}_{i}(\widehat{\vc{L}}^{(n)}(s)) ds$ is uniformly Lipschitz continuous because $\widehat{\lambda}^{(n)}_{i}(\widehat{\vc{L}}^{(n)}(s))$ is uniformly bounded in $s \ge 0$ by \lem{ni-bound}. Furthermore, $A_{i}(n \ol{U}^{(n)}_{i}(t)) / (n \ol{U}^{(n)}_{i}(t)) \to 1$ almost surely as $n \to \infty$ by the strong law of large numbers. Hence, the conditions (i) and (ii) of \lem{C-tight} are satisfied, so $\ol{N}^{(n)}_{e,i}$ is $C$-tight. The $C$-tightness of $\widehat{\vc{N}}^{(n)}_{d}$ is similarly proved.
\end{proof}

\noindent (S.2) \; $\|\widehat{e}^{(n)}_{i}\|^{*}_{t} \to 0$ in probability as $n \to \infty$, and therefore $\vc{e}^{(\infty)} = \vc{0}$.\medskip

This can be proved by \lem{Nnedi<e} by the same arguments in Step 3 of Section 4.5 of \cite{AtarMiya2026}. Since the notations are different, we detail this proof in \app{proof-Step2}.\medskip

\noindent (S.3) \; $\pqvb{\widehat{\vc{M}}^{(n)}}$ is $C$-tight, and $\widehat{\vc{M}}^{(n)}$ is tight.

\begin{proof}
From Lemmas \lemt{qvMnedij}, \lemt{Mnedqij} and \lemt{pqvMnij-1}, we have, for $i,j \in \sr{K}$,
\begin{align}
\label{eq:pcv-hMnij}
  & \pqvb{\widehat{M}^{(n)}_{i}, \widehat{M}^{(n)}_{j}}_{t} = \frac 1n \pqvb{M^{(n)}_{i}, M^{(n)}_{j}}_{nt} \nonumber\\
  & \quad = \delta_{i,j} \sigma_{A,i}^{2} \pqvb{\widehat{M}^{(n)}_{e,i}, \widehat{M}^{(n)}_{e,j}}_{t} + \sum_{k \in \sr{K}} p^{(n)}_{ki} (\delta_{i,j} - p^{(n)}_{kj}) \pqvb{\widehat{M}^{(n)}_{p,ki}, \widehat{M}^{(n)}_{p,kj}}_{t} \nonumber\\
  & \qquad + \sum_{k \in \sr{K}} (p^{(n)}_{ki} - \delta_{k,i}) (p^{(n)}_{kj} - \delta_{k,j}) \pqvb{\widehat{M}^{(n)}_{d,ki}, \widehat{M}^{(n)}_{d,kj}}_{t} \nonumber\\
  & \quad = \delta_{i,j} \sigma_{A,j}^{2} \ol{N}^{(n)}_{e,i}(t) + \sum_{k \in \sr{K}} \big(p^{(n)}_{ki} (\delta_{i,j} - p^{(n)}_{kj}) + (p^{(n)}_{ki} - \delta_{k,i}) (p^{(n)}_{kj} - \delta_{k,j}) \sigma_{S,k}^{2} \big) \ol{N}^{(n)}_{d,k}(t).
\end{align}
Hence, $\pqvb{\widehat{M}^{(n)}_{i}, \widehat{M}^{(n)}_{j}}$ is $C$-tight because $\ol{N}^{(n)}_{e,i}$ and $\ol{N}^{(n)}_{d,i}$ are $C$-tight by \lem{Nnedi<e}, so $\sum_{i \in \sr{K}} \pqvb{\widehat{M}^{(n)}_{i}}$ is $C$-tight. This proves (S.3) by virtue of \lem{Mn-tight}.
\end{proof}
\medskip

\noindent (S.4) \; $\big\{\oqvb{\widehat{\vc{M}}^{(n)}}; n \ge 1 \big\}$ is $C$-tight.

\begin{proof}
The proof of (S.4) is composed of three parts. First, note that \eq{MiMj-ocv-1} yields, for $i,j \in \sr{K}$,
\begin{align*}
 & \oqvb{\widehat{M}^{(n)}_{i},\widehat{M}^{(n)}_{j}}_{t} \nonumber\\
 & = \oqvb{\widehat{M}^{(n)}_{e,i},\widehat{M}^{(n)}_{e,j}}_{t} + \sum_{k \in \sr{K}} \sum_{k' \in \sr{K}} \oqvb{\widehat{M}^{(n)}_{p,ki} + (p^{(n)}_{ki} - \delta_{k,i}) \widehat{M}^{(n)}_{d,k}, \widehat{M}^{(n)}_{p,k'j} + (p^{(n)}_{k'j} - \delta_{k',j})  \widehat{M}^{(n)}_{d,k'}}_{t} \nonumber\\
 & \quad + \sum_{k' \in \sr{K}} \oqvb{\widehat{M}^{(n)}_{e,i}, \widehat{M}^{(n)}_{p,k'j} + (p^{(n)}_{k'j} - \delta_{k',j}) \widehat{M}^{(n)}_{d,k'}}_{t} + \sum_{k \in \sr{K}} \oqvb{\widehat{M}^{(n)}_{p,ki} + (p^{(n)}_{ki} - \delta_{k,i}) \widehat{M}^{(n)}_{d,k}, \widehat{M}^{(n)}_{e,j}}_{t}.
\end{align*}
The optional covariations in the three summations in the right-hand side of this equation are further expanded as
\begin{align*}
 & \oqvb{\widehat{M}^{(n)}_{p,ki} + (p^{(n)}_{ki} - \delta_{k,i}) \widehat{M}^{(n)}_{d,k}, \widehat{M}^{(n)}_{p,k'j} + (p^{(n)}_{k'j} - \delta_{k',j}) \widehat{M}^{(n)}_{d,k'}} \nonumber\\
 & \quad = \oqvb{\widehat{M}^{(n)}_{p,ki}, \widehat{M}^{(n)}_{p,k'j}} + (p^{(n)}_{ki} - \delta_{k,i}) \oqvb{\widehat{M}^{(n)}_{d,k}, \widehat{M}^{(n)}_{p,k'j}} + (p^{(n)}_{k'j} - \delta_{k',j})  \oqvb{\widehat{M}^{(n)}_{p,ki}, \widehat{M}^{(n)}_{d,k'}} \nonumber\\
 & \qquad + (p^{(n)}_{ki} - \delta_{k,i}) (p^{(n)}_{k'j} - \delta_{k',j}) \oqvb{\widehat{M}^{(n)}_{d,k}, \widehat{M}^{(n)}_{d,k'}},\\
 & \oqvb{\widehat{M}^{(n)}_{e,i}, \widehat{M}^{(n)}_{p,k'j} + (p^{(n)}_{k'j} - \delta_{k',j}) \widehat{M}^{(n)}_{d,k'}} = \oqvb{\widehat{M}^{(n)}_{e,i}, \widehat{M}^{(n)}_{p,k'j}} + (p^{(n)}_{k'j} - \delta_{k',j}) \oqvb{\widehat{M}^{(n)}_{e,i}, \widehat{M}^{(n)}_{d,k'}}, \nonumber\\
 & \oqvb{\widehat{M}^{(n)}_{p,ki} + (p^{(n)}_{ki} - \delta_{k,i}) \widehat{M}^{(n)}_{d,k}, \widehat{M}^{(n)}_{e,j}} = \oqvb{\widehat{M}^{(n)}_{p,ki}, \widehat{M}^{(n)}_{e,j}} + (p^{(n)}_{ki} - \delta_{k,i}) \oqvb{\widehat{M}^{(n)}_{d,k}, \widehat{M}^{(n)}_{e,j}}.
\end{align*}

Hence, (S.4) is proved if the $C$-tightness is verified for the following two groups of the optional covariations. The first group is:
\begin{align}
\label{eq:1st group}
  & \oqvb{\widehat{M}^{(n)}_{e,i},\widehat{M}^{(n)}_{e,i}}, \;\; \oqvb{\widehat{M}^{(n)}_{p,ki}, \;\; \widehat{M}^{(n)}_{p,kj}}, \;\; \oqvb{\widehat{M}^{(n)}_{d,k}, \widehat{M}^{(n)}_{p,kj}}, \;\; \oqvb{\widehat{M}^{(n)}_{p,ki}, \widehat{M}^{(n)}_{d,k}}, \;\; \oqvb{\widehat{M}^{(n)}_{d,k}, \widehat{M}^{(n)}_{d,k}},
\end{align}
and the second group is, for $i \not=j$ and $k \not= k'$,
\begin{align}
\label{eq:2nd group-1}
  & \oqvb{\widehat{M}^{(n)}_{e,i},\widehat{M}^{(n)}_{e,j}}, \quad \oqvb{\widehat{M}^{(n)}_{d,k}, \widehat{M}^{(n)}_{p,k'j}}, \quad \oqvb{\widehat{M}^{(n)}_{p,ki}, \widehat{M}^{(n)}_{d,k'}}, \quad \oqvb{\widehat{M}^{(n)}_{d,k}, \widehat{M}^{(n)}_{d,k'}},
\end{align}
and, for any $i, j \in \sr{E}$ and $k \not= k'$,
\begin{align}
\label{eq:2nd group-2}
  \oqvb{\widehat{M}^{(n)}_{p,ki}, \widehat{M}^{(n)}_{p,k'j}}, \quad \oqvb{\widehat{M}^{(n)}_{e,i}, \widehat{M}^{(n)}_{p,k'j}}, \quad \oqvb{\widehat{M}^{(n)}_{e,i}, \widehat{M}^{(n)}_{d,k'}}, \quad \oqvb{\widehat{M}^{(n)}_{p,ki}, \widehat{M}^{(n)}_{e,j}}, \quad \oqvb{\widehat{M}^{(n)}_{d,k}, \widehat{M}^{(n)}_{e,j}}.
\end{align}
Note that any covariations in the first group are composed of the pares of the martingales which have the common jump instants, while this is not the case for those in the second group. Because of this, their proofs are different. Since these proofs are lengthy, we defer them to \app{proof-S4}
\end{proof}

\noindent (S.5) \; $\big(\widehat{\vc{L}}^{(n)}, \widehat{\vc{I}}^{(n)})$ is $C$-tight.

\begin{proof}
From \eq{hLni-SM1} and \eq{hLnYni}, $(\widehat{\vc{L}}^{(n)}, \widehat{\vc{H}}^{(n)}, \widehat{\vc{I}}^{(n)})$ satisfies the Skorohod equations in \lem{Skorohod}. Hence, there exists a Lipschitz continuous mapping $f$ under the uniform norm such that
\begin{align}
\label{eq:mapping f}
  f(\widehat{\vc{H}}^{(n)}) = (\widehat{\vc{L}}^{(n)}, \widehat{\vc{I}}^{(n)}), \qquad n \ge 1,
\end{align}
because the Skorohod equations has a unique solution. Since $\widehat{\vc{L}}^{(n)}(0)$ is tight, $\widehat{\vc{C}}^{(n)}$ and $\widehat{\vc{M}}^{(n)}$ are $C$-tight and $\{\widehat{\vc{e}}^{(n)}\|^{*}_{t}$ vanishes in probability by (S.1), (S.2) and (S.5), $\vc{H}^{(n)}$ is $C$-tight. Hence, $f(\widehat{\vc{H}}^{(n)})$ is $C$-tight by \lem{C-tight} because its conditions (i) and (ii) are satisfied by Lipschitz continuity of $f$. Thus, (S.5) is proved by \eq{mapping f}.
\end{proof}

From (S.1) to (S.5), the proof of \pro{Sgn-C-tight} is completed.

\subsection{Proof of \pro{Sgn-limit}}
\label{sec:Sgn-limit}

First, \eq{oNedi} obviously follows from \pro{Sgn-C-tight}, the heavy traffic condition (\sect{partially-SD}.b) and the definition of $\ol{N}^{(n)}(t)$ because $\vc{L}^{(\infty)}$ is denoted by $\vc{Z}$.

We next prove that $\vc{M}$ is an $\dd{F}^{(Z,M)}$-martingale, which is equivalent to prove that $M_{i}$ is an $\dd{F}^{(Z,M)}$-martingale for $i \in \sr{K}$. For this proof, let $g_{i}$ be an arbitrary bounded and continuous function from $\sr{D}(\dd{T},\dd{S}) \times \sr{D}(\dd{T},\dd{R}^{K})$ to $\dd{R}$, it is sufficient to prove
 \begin{align}
\label{eq:Mi-mar}
  \dd{E}[M_{i}(t) g_{i}(\vc{Z}^{s},\vc{M}^{s})] = \dd{E}[M_{i}(s) g_{i}(\vc{Z}^{s},\vc{M^{s}})], \qquad 0 \le s < t, \ i \in \sr{K},
\end{align}
where $X^{s} = \{X(s'); s' \in [0,s]\}$ for process $X$. Since $\widehat{M}^{(n)}_{i}$ is $\dd{F}^{(n)}$-martingale, we have
\begin{align*}
  & \dd{E}[\widehat{M}^{(n)}_{i}(t) g_{i}((\widehat{\vc{L}}^{(n)})^{s},(\widehat{\vc{M}}^{(n)})^{s})] = \dd{E}[\widehat{M}^{(n)}_{i}(s) g_{i}((\widehat{\vc{L}}^{(n)})^{s},(\widehat{\vc{M}}^{(n)})^{s})], \qquad 0 \le s < t.
\end{align*}
Hence, we have \eq{Mi-mar} if $\widehat{M}^{(n)}_{i}(t)$ is uniformly integrable over $n \ge 1$ for each $t \ge 0$ because $(\widehat{\vc{L}}^{(n)},\widehat{\vc{M}}^{(n)}) \os{w}{\to} (\vc{Z},\vc{M})$ and $g_{i}$ is bounded and continuous. To see this uniform-integrability, note that, by \eq{hMni}, for each $t \ge 0$, $\widehat{M}^{(n)}_{i}(t)$ is uniformly integrable if $\widehat{M}^{(n)}_{e,i}(t)$ for $i \in \sr{E}$ and $\widehat{M}^{(n)}_{p,ki}(t)$, $\widehat{M}^{(n)}_{d,k}(t)$ for $i, k \in \sr{K}$ are uniformly integrable. From the definition of the predictable quadratic variation of $\widehat{M}^{(n)}_{e,i}$, \eq{pcv-Mnedij} and \eq{oNnei-upper}, 
\begin{align*}
  \dd{E}[(\widehat{M}^{(n)}_{e,i}(t))^{2}] =  \dd{E}[\pqvb{\widehat{M}^{(n)}_{e,i}}_{t}] = \sigma_{A,i}^{2} \frac 1n \dd{E}[A_{i}(n \ol{U}^{(n)}_{i}(t))] \le \sigma_{A,i}^{2} \frac 1n \dd{E}[A_{i}(\ol{c}\, n)],
\end{align*}
we have $\sup_{n \ge 1} \dd{E}[(\widehat{M}^{(n)}_{e,i}(t))^{2}] < \infty$, and therefore $\widehat{M}^{(n)}_{e,i}(t)$ is uniformly integrable (e.g., see Theorem 4.2 in Chapter 5 of \cite{Gut2013}). Similarly, the uniform integrability is proved for $\widehat{M}^{(n)}_{p,ki}(t)$ and $\widehat{M}^{(n)}_{d,k}(t)$. Thus, $\vc{M}$ is $\dd{F}^{(Z,M)}$-martingale.

Thus, to prove  \eq{Sg-2}, it remains to prove for , $\oqvb{\vc{M}}^{(\infty)} = \oqvb{\vc{M}}$ and $\pqvb{\vc{M}}^{(\infty)} = \pqvb{\vc{M}}$, where $\pqvb{\vc{M}} = \oqvb{\vc{M}}$ because $\vc{M}$ is continuous by the $C$-tightness of $\vc{M}^{(n)}$. Note that $\oqvb{\vc{M}}^{(\infty)} = \oqvb{\vc{M}}$ (also $\pqvb{\vc{M}}^{(\infty)} = \pqvb{\vc{M}}$) needs a proof because $\oqvb{\vc{M}}$ is the optional quadratic variation of the martingale $\vc{M}$, while $\oqvb{\vc{M}}^{(\infty)}$ is the weak limit of $\oqvb{\vc{M}^{(n)}}$. So far, we prove the lemma below because it implies $\oqvb{\vc{M}}^{(\infty)} = \oqvb{\vc{M}^{(\infty)}} = \oqvb{\vc{M}}$.

\begin{lemma}
\label{lem:qvsM-limit}
\begin{align}
\label{eq:qvsM-limit}
  \big(\widehat{\vc{M}}^{(n)}, \oqvb{\widehat{\vc{M}}^{(n)}}\big) \os{w}{\to} \big(\vc{M}^{(\infty)}, \oqvb{\vc{M}^{(\infty)}}\big)\quad \mbox{as } n \to \infty.
\end{align}
\end{lemma}

\begin{proof} \eq{qvsM-limit} is proved by (S.3) and \lem{vMn-2} for $\widehat{\vc{M}}^{(n)}$ in the places of $M^{(n)}$ if the condition \eq{vMn-2} is verified. To see this condition, note that
\begin{align*}
  \|\Delta \widehat{\vc{M}}^{(n)}(s)\| \le \sum_{i \in \sr{K}} |\widehat{M}^{(n)}_{i}(s)|,
\end{align*}
and therefore it is sufficient to verify
\begin{align}
\label{eq:vMni-2}
  \sup_n\dd{E}(\sup_{s\le t}|\Delta \widehat{M}^{(n)}_{i}(s)|)<\infty \qquad \text{for all $t \ge 0$}, \qquad i \in \sr{K}.
\end{align}
This can be done in the exactly same way as in \cite{AtarMiya2026}. Namely, from \eq{hMni},
\begin{align}
\label{eq:hMni-1}
& \widehat{M}^{(n)}_{i}(t) = n^{-1/2} \Big( \sum_{m=1}^{N^{(n)}_{e,i}(nt)} \zeta_{A,i}(m) + \sum_{k \in \sr{K}} \sum_{m=1}^{N^{(n)}_{d,i}(nt)} (\zeta_{p,ki}(m) + \zeta_{S,i}(m)) \Big),
\end{align}
which together with $|\zeta_{p,ki}(m)| \le 1$ yields
\begin{align}
\label{eq:sup-DhMn}
 & \dd{E}\big(\sup_{s\le t}|\Delta \widehat{M}^{(n)}_{i}(s)|\big) \le n^{-1/2} \dd{E}\Big(\sup_{m \le N^{(n)}_{e,i}(nt)} |\zeta_{A,i}(m)|\Big) + \sum_{k \in \sr{K}} n^{-1/2} \dd{E}\Big(1+\sup_{m \le N^{(n)}_{d,i}(nt)} |\zeta_{S,i}(m)|\Big)\nonumber\\
  & \quad \le n^{-1/2} \Big( 2K + 1 + \dd{E}\Big(\sup_{m \le N^{(n)}_{e,i}(nt)} |\zeta^{+1}_{A,i}(m)| \Big) + \sum_{k \in \sr{K}} \dd{E}\Big(\sup_{m \le N^{(n)}_{d,i}(nt)} |\zeta^{+1}_{S,i}(m)| \Big) \Big),
\end{align}
where $\zeta^{+1}_{A,i}(m) = \zeta_{A,i}(m) 1(\zeta_{A,i}(m)>1)$ and $\zeta^{+1}_{S,i}(m) = \zeta_{S,i}(m) 1(\zeta_{S,i}(m)>1)$. Here,
\begin{align*}
 & n^{-1/2} \dd{E}\Big(\sup_{m \le N^{(n)}_{e,i}(nt)} |\zeta^{+1}_{A,i}(m)| \Big) \le \int_{1}^{\infty} \dd{P}\Big[ n^{-1/2} \sup_{m \le N^{(n)}_{e,i}(nt)} |\zeta_{A,i}(m)| > r \Big] dr \nonumber\\
 & \quad \le \int_{1}^{\infty} \frac 1{nr^{2}} \dd{E}\Big[\sup_{m \le N^{(n)}_{e,i}(nt)} |\zeta_{A,i}(m)|^{2} \Big] dr = n^{-1}  \dd{E}\Big[\sup_{m \le N^{(n)}_{e,i}(nt)} |\zeta_{A,i}(m)|^{2} \Big].
\end{align*}
Further, since $\sup_{\vc{u} \in \dd{S}} \widehat{\lambda}^{(n)}_{i}(\vc{u})$ is uniformly bounded in $n \ge 1$ by (h2) of (\sect{partially-SD}.b), there is a finite $c > 0$ such that 
\begin{align*}
  N^{(n)}_{e,i}(nt) = A(U^{(n)}(nt)) = A\Big( n \int_{0}^{t} \widehat{\lambda}^{(n)}(\widehat{\vc{L}}^{(n)}(s)) ds\Big) \le A(nct).
\end{align*}
Hence,
\begin{align*}
  n^{-1}  \dd{E}\Big[\sup_{m \le N^{(n)}_{e,i}(nt)} |\zeta_{A,i}(m)|^{2} \Big] & \le n^{-1} \dd{E}\Big[\sum_{m=1}^{A(nct)}|\zeta_{A,i}(m)|^{2} \Big] = n^{-1} \dd{E}[A(nct)] \dd{E}\big[|\zeta_{A,i}(1)|^{2} \big],
\end{align*}
by the Wald's identity. Since $n^{-1} \dd{E}[A(nct)]$ converges to $ct$ as $n \to \infty$ by the 2nd elementary renewal theorem (e.g., see Theorem (4.2) in Section 3 of \cite{Durr1996}),
\begin{align*}
  \sup_{n} n^{-1/2} \dd{E}\Big(\sup_{m \le N^{(n)}_{e,i}(nt)} |\zeta^{+1}_{A,i}(m)| \Big) < \infty.
\end{align*}
Similarly, we have 
\begin{align*}
  \sup_{n} n^{-1/2} \dd{E}\Big(\sup_{m \le N^{(n)}_{d,i}(nt)} |\zeta^{+1}_{S,i}(m)| \Big) < \infty.
\end{align*}
Hence, \eq{sup-DhMn} verifies the condition \eq{vMn-2}. Consequently \eq{qvsM-limit} is proved.
\end{proof}
\medskip

We next prove that $\pqvb{\vc{M}}^{(\infty)} = \pqvb{\vc{M}}$, which is equivalent to prove
\begin{align}
\label{eq:dpqvMij}
   \big[\pqvb{\vc{M}}^{(\infty)}_{t}\big]_{i,j} = \pqvb{M_{i},M_{j}}_{t}, \qquad \mbox{for } \ t \ge 0, \ i,j \in \sr{K}. 
\end{align}
For this, define
\begin{align}
\label{eq:Gani}
  Q^{(n)}_{i,j}(t) = \widehat{M}^{(n)}_{i}(t) \widehat{M}^{(n)}_{j}(t) - \pqvb{\widehat{M}^{(n)}_{i},\widehat{M}^{(n)}_{j}}_{t}, \qquad t \ge 0,
\end{align}
then $Q^{(n)}_{i,j}$ is a martingale, and, by \pro{Sgn-C-tight}, $Q^{(n)}_{i,j}$ weakly converges to the $Q_{i,j}$ defined as
\begin{align*}
  Q_{i,j}(t) = M_{i}(t) M_{j}(t) - \big[\pqvb{\vc{M}}^{(\infty)}_{t}\big]_{i,j}.
\end{align*}
Hence, if $Q_{i,j}$ is an $\dd{F}^{(Z,C)}$-martingale, then we have \eq{dpqvMij} by the uniqueness of Doob-Meyer decomposition. Thus, if $Q^{(n)}_{i,j}(t)$ is uniformly integrable over $n \ge 1$ for each fixed $t \ge 0$, then \eq{dpqvMij} holds. Since $\pqvb{\widehat{M}^{(n)}_{i},\widehat{M}^{(n)}_{j}}_{t}$ is uniformly integrable by \eq{pcv-hMnij} and \lem{Nnedi<e}, we need to show that $\widehat{M}^{(n)}_{i}(t) \widehat{M}^{(n)}_{j}(t)$ is uniformly integrable for each fixed $t \ge 0$.

We first prove this uniform integrability for the case of $i=j$. In this case, we can see from \eq{hMni} that it holds  if $\big(\widehat{M}^{(n)}_{e,i}(t)\big)^{2}$, $\big(\widehat{M}^{(n)}_{p,ki}(t)\big)^{2}$ and $\big(\widehat{M}^{(n)}_{d,k}(t)\big)^{2}$ are uniformly integrable over $n \ge 1$ for each fixed $t \ge 0$.

Consider it for $\big(\widehat{M}^{(n)}_{e,i}(t)\big)^{2}$ for $i \in \sr{E}$. To prove its uniform integrability, we apply the same idea as in the proof of Lemma 4.4 of \cite{AtarMiya2026}. For each fixed $t \ge 0$ and $n \ge 0$, denote $A_{i}(U^{(n)}(n t))$ by $\widehat{A}^{(t)}(n)$, and define the discrete time filtration $\widehat{\dd{G}}^{(t)} \equiv \{\widehat{\sr{G}}^{(t)}_{m}; m \ge 0\}$ by $\widehat{\sr{G}}^{(t)}_{m} = \sigma(\{\widehat{A}^{(t)}(\ell) \le m\}; \ell=0,1,\ldots,m\})$, then we can apply Theorem 6.2 of \cite{Gut2009} if the following two conditions hold (see the remarks above Theorem 6.2).
\begin{mylist}{3}
\item [(\sect{p-proposition}.a)] For each fixed $n \ge 1$ and $t \ge 0$, $\widehat{A}^{(t)}(n)$ is a discrete-time stopping time with respect to the filtration $\widehat{\dd{G}}^{(t)}$, $\zeta_{A,i}(m)$ is $\widehat{\sr{G}}^{(t)}_{m}$-measurable and independent of $\widehat{\sr{G}}^{(t)}_{m-1}$ for $m \ge 1$, and $\dd{E}[\zeta_{A,i}^{2}(1)] = \sigma_{A,i}^{2} < \infty$.
\item [(\sect{p-proposition}.b)] $\{\widehat{A}^{(t)}(n)/n; n \ge 1\}$ is uniformly integrable for each fixed $t \ge 0$.
\end{mylist}

(\sect{p-proposition}.a) obviously holds due to the definition of the filtration $\dd{G}^{(t)}$. (\sect{p-proposition}.b) follows from \eq{oNnei-upper} because $A_{i}(n\, \ol{c}\, t)/n$ is uniformly integrable over $n \ge 1$ by the strong law of large numbers. Hence, we can apply the discrete-time version of Theorem 6.2 of \cite{Gut2009} for $r=2$, taking $\widehat{A}^{(t)}(n)$ for $N(t)$ and $X_{m} = \zeta_{A,i}(m)$ and letting $n \to \infty$ for each fixed $t \ge 0$. This proves that $\big(\widehat{M}^{(n)}_{e,i}(t)\big)^{2}$ is uniformly integrable because
\begin{align*}
  \big(\widehat{M}^{(n)}_{e,i}(t)\big)^{2} = \frac 1{n} \Big(\sum_{m=1}^{\widehat{A}^{(t)}(n)} \zeta_{A,i}(m)\Big)^{2}.
\end{align*}
Similarly, $\big(\widehat{M}^{(n)}_{p,ki}(t)\big)^{2}$ and $\big(\widehat{M}^{(n)}_{d,k}(t)\big)^{2}$ are uniformly integrable for each $t \ge 0$. Thus, \eq{dpqvMij} is proved for $i=j$.

For the case of $i \not= j$, the uniform integrability of $\widehat{M}^{(n)}_{i}(t) \widehat{M}_{j}(t)$ follows from those of $\widehat{M}^{(n)}_{i}(t))^{2}$ and $\widehat{M}^{(n)}_{j}(t))^{2}$ because
\begin{align*}
  \big|\widehat{M}^{(n)}_{i}(t) \widehat{M}_{j}(t)\big| \le 2 \big((\widehat{M}^{(n)}_{i}(t))^{2} + (\widehat{M}_{j}(t))^{2}\big).
\end{align*}
Hence, we have \eq{dpqvMij} for $i \not= j$, and therefore $\pqvb{\vc{M}}^{(\infty)} = \pqvb{\vc{M}}$. Thus, we have verified \eq{Sg-2}.

Since $\vc{\Sigma}$ is the weak limit of $\vc{\Sigma}^{(n)}$, the Skorohod equations \eq{Z-2} and \eq{YZt} are immediate from \eq{hLni-SM1} and \eq{hLnYni}.

\eq{Ci} is immediate from \eq{hni-system} and \lem{limit-hbni}. Since $\pqv{\widehat{M}^{(n)}_{i}, \widehat{M}^{(n)}_{j}}_{t} = n^{-1} \pqv{M^{(n)}_{i}, M^{(n)}_{j}}_{nt}$, taking the limit of \eq{pcv-hMnij} and applying \eq{oNedi} to Lemmas \lemt{qvMnedij} and \lemt{Mnedqij} that, for $t \ge 0, i,j \in \sr{K}$,
\begin{align}
\label{eq:pqvMij-infty}
  & \pqvb{M_{i},M_{j}}_{t} = \pqvb{M_{i},M_{j}}^{(\infty)}_{t} \nonumber\\
  & \quad = \pqvb{M_{e,i}, M_{e,j}}_{t} + \sum_{k \in \sr{K}} \pqvb{M_{p,ki}, M_{p,kj}}_{t} + \sum_{k \in \sr{K}} (p_{ki} - \delta_{k,i}) (p_{kj} - \delta_{k,j}) \pqvb{M_{d,k}, M_{d,k}}_{t},\\
\label{eq:pqvMe}
   & \pqvb{M_{e,i}, M_{e,j}}_{t} = \delta_{i,j} \sigma_{A,i}^{2} \int_{0}^{t} \widehat{\lambda}_{i}(\vc{Z}(s)) ds, \quad \pqvb{M_{d,k}, M_{d,k}}_{t} = \sigma_{S,k}^{2} \int_{0}^{t} \widehat{\mu}_{k}(\vc{Z}(s)) ds,\\
\label{eq:pqvMp}
  & \pqvb{M_{p,ki}, M_{p,kj}}_{t} = p_{ki} (\delta_{i,j} - p_{kj}) \int_{0}^{t} \widehat{\mu}_{k}(\vc{Z}(s)) ds,
\end{align}
This proves \eq{pqvMij-1}. 

It remains to prove \eq{LS0}. Since $\widehat{\vc{I}}^{(n)} \os{w}{\to} \vc{I}^{(\infty)} = \vc{I}$ as $n \to \infty$, we have
\begin{align*}
  \widehat{I}^{(n)}_{i}(t) = \int_{0}^{t} n^{1/2} \widetilde{\mu}^{(n)}_{i}(\widehat{\vc{L}}^{(n)}_{i}(s)) 1(\widehat{L}^{(n)}_{i}(s)=0) ds \os{w}{\to} I_{i}(t), \qquad n \to \infty, \ t \ge 0.
\end{align*}
Since $\widetilde{\mu}^{(n)}_{i}(\vc{u})$ is uniformly bounded away from $0$ for all $\vc{u} \in \dd{S}_{0}$ and sufficiently large $n \ge 1$, we must have almost surely
\begin{align*}
   \int_{0}^{t} 1(L_{i}(s)=0) ds = 0, \qquad i \in \sr{K}.
\end{align*}
Hence, we have \eq{LS0} because $1(\vc{L}(s) \in \dd{S}_{0}) = \sum_{i \in \sr{K}} 1(L_{i}(s) = 0)$. This completes the proof of \pro{Sgn-limit}. 

\section{Conjectures for the fully state-dependent GJN}
\label{sec:challenge}
\setnewcounter

For the partially state-dependent GJN, we derived the semimartingale \eq{hLni-SM1} for the queue-length vector $\widehat{\vc{L}}^{(n)}$ for the $n$-th system, and it is proved that the extra term $\widehat{e}^{(n)}_{i}$ in $\widehat{H}^{(n)}_{i}$ vanishes as $n \to \infty$. For the fully state-dependent GJN, a similar semimartingale can be obtained by DM-decomposition. However, the extra term $\widehat{e}^{(n)}_{i}$ in the semimartingale decomposition is much different.

In this section, we first derive the semimartingale for $\widehat{\vc{L}}^{(n)}$ in the $n$-th fully state-dependent GJN by the method which is used for the partially state-dependent GJN, and discuss about difficulty to prove that the extra term $\widehat{e}^{(n)}_{i}$ vanishes in \sectn{fSD SM}. We then consider an alternative semimartingale approach based on a constrained martingale problem using an exponential-type of test functions in \sectn{alternative}. In \sectn{fSD HTL}, we consider the heavy-traffic limit of the test function of the Markov process $\vc{X}^{(n)}$. We meet several technical problems in deriving the heavy-traffic limit. We solve some of them, but major problems remain to be unsolved. Thus, based on these studies, we conjecture a similar result to \thr{main-1} in \sectn{fSD conjecture}.

\subsection{Semimartingales for fully state-dependent GJN}
\label{sec:fSD SM}

For the fully state-dependent GJN, the assumptions (\sect{S-SD}.a)--(\sect{S-SD}.e) and (\sect{partially-SD}.d) are unchanged although they should update $\vc{L}^{(n)}$ in those assumptions. On the other hand, the assumptions on routing transitions and some of the heavy traffic conditions need to be changed. Namely, (\sect{partially-SD}.a), (\sect{partially-SD}.b) and (\sect{partially-SD}.c) are changed to
\begin{mylist}{3}
\item [(\sect{challenge}.a)] For each $\vc{u} \in \dd{S} \setminus \{\vc{0}\}$, let $Q^{(n)}(\vc{u})$ be the $K \times K$ matrix whose $(i,j)$ entry is $q^{(n)}_{ij}(\vc{u)}$, then $\big(I - Q^{(n)}(\vc{u})\big)^{-1}$ is finite, equivalently to $\sum_{i,j \in \sr{K}} q^{(n)}_{ij}(\vc{u}) < K$.
\item [(\sect{challenge}.b)] There are nonnegative-valued Lipschitz-continuous functions $\widehat{\lambda}_{q,i}$, $\lambda_{q,i}$, $\widehat{\widetilde{\mu}}_{q,i}$ and $\widetilde{\mu}_{q,i}$ on $\dd{S}$, for $i \in \sr{K}$, such that $\widehat{\lambda}_{q,i}(\vc{u}) = 0$ for $\vc{u} \in \dd{S}, \ i \in \sr{K} \setminus \sr{E}$, $0 < \inf_{\vc{u} \in \dd{S}} \widehat{\lambda}_{q,i}(\vc{u}) \le \sup_{\vc{u} \in \dd{S}} \widehat{\lambda}_{i}(\vc{u}) < \infty$ for $i \in \sr{E}$, $0 < \inf_{\vc{u} \in \dd{S}_{i+}} \widehat{\widetilde{\mu}}_{q,i}(\vc{u}) \le \sup_{\vc{u} \in \dd{S}_{i}} \widehat{\widetilde{\mu}}_{q,i}(\vc{u}) < \infty$ for $i \in \sr{K}$ and
\begin{align}
\label{eq:fSD heavy-h1}
 & \lim_{n \to \infty} \sup_{\vc{u} \in \dd{S}} \left|n^{1/2} \big(\widehat{\lambda}^{(n)}_{i}(\vc{u}) - \widehat{\lambda}_{q,i}(\vc{u}) \big) - \lambda_{q,i}(\vc{u})\right| = 0, \quad i \in \sr{E}, \\
\label{eq:fSD heavy-h2}
 & \lim_{n \to \infty} \sup_{\vc{u} \in \dd{S}} \left|n^{1/2} \big(\widehat{\widetilde{\mu}}^{(n)}_{i}(\vc{u}) - \widehat{\widetilde{\mu}}_{q,i}(\vc{u}) \big) - \widetilde{\mu}_{q,i}(\vc{u})\right| = 0, \quad i \in \sr{K},
\end{align}
where this change from (\sect{partially-SD}.b) is due to the change of (\sect{partially-SD}.c) to (\sect{challenge}.c) below.

\item [(\sect{challenge}.c)] There is a probability distribution $\{q_{ij}(\vc{u}); j \in \ol{\sr{K}}\}$ for each $i \in \sr{K}$ and $\vc{u} \in \dd{S}_{i+}$ such that
\begin{align}
\label{eq:fSD heavy-h3}
 & \lim_{n \to \infty} n^{1/2} \sup_{\vc{u} \in \dd{S}_{i+}}|q^{(n)}_{ij}(n^{1/2}\vc{u}) - q_{ij}(\vc{u})| = 0, \qquad i \in \sr{K}, \ j \in \ol{\sr{K}},
\end{align}
where recall the definition \eq{qnij} of  $q^{(n)}_{ij}$, and the following condition is satisfied.
\begin{align}
\label{eq:fSD heavy-h4}
 & \widehat{\lambda}_{q,i}(\vc{u}) + \sum_{k \in \sr{K}} \widehat{\widetilde{\mu}}_{q,k}(\vc{u}) q_{ki}(\vc{u}) - \widehat{\widetilde{\mu}}_{q,i}(\vc{u}) = 0, \qquad \vc{u} \in \dd{S}, i \in \sr{K}.
\end{align}
\end{mylist}

For $\vc{u} \in \dd{S} \setminus \{\vc{0}\}$, denote by $Q(\vc{u})$ the $K \times K$ matrix whose $(i,j)$-entry is $q_{ij}$, then $(I - Q(\vc{u}))^{-1}$ is finite by (\sect{challenge}.a) and (\sect{challenge}.c). As for the drifts, notations need to be changed. Similar to $\widetilde{b}^{(n)}_{i}$ of \eq{tbni-1} and $b_{i}$ of \eq{bi}, define
\begin{align}
\label{eq:tbnqi}
 & \widetilde{b}^{(n)}_{q,i}(\vc{u}) = \lambda^{(n)}_{i}(\vc{u}) + \sum_{k \in \sr{K}} \widetilde{\mu}^{(n)}_{k}(\vc{u}) q^{(n)}_{ki}(\vc{u}) - \widetilde{\mu}^{(n)}_{i}(\vc{u}),\\
\label{eq:bqi}
 & b_{q,i}(\vc{u)} = \lambda_{q,i}(\vc{u}) + \sum_{k \in \sr{K}} \widetilde{\mu}_{q,k}(\vc{u}) q_{ki}(\vc{u}) - \widetilde{\mu}_{q,i}(\vc{u}), 
\qquad \vc{u} \in \dd{S}, \ i \in \sr{K}.
\end{align}
Let $\widehat{\widetilde{b}}^{(n)}_{q,i}(\vc{u}) = \widetilde{b}^{(n)}_{q,i}(n^{1/2} \vc{u})$, then, similarly to \lem{limit-hbni}, we have
\begin{align}
\label{eq:limit-bqni}
  & \lim_{n \to \infty} \sup_{\vc{u} \in \dd{S}}  \left|n^{1/2} \widehat{\widetilde{b}}^{(n)}_{q,i}(\vc{u}) - b_{q,i}(\vc{u}) \right| = 0, \qquad i \in \sr{K}.
\end{align}

Counting processes $N^{(n)}_{e,i}$ and $N^{(n)}_{d,i}$ and nominal residual time processes $R^{(n)}_{e,i}$ and $R^{(n)}_{d,i}$ are unchanged as functions of the updated $\vc{L}^{(n)}$, but the routing transitions are changed. Recall that the counting process $N^{(n)}_{q,ij}$ is defined by \eq{Nndij} using $\Psi^{(n)}_{i}$.

We first decompose $N^{(n)}_{q,ij}$  as a semi-martingale. Define
\begin{align*}
 & \Delta^{(n)}_{q,ij}(k) = 1(\Psi^{(n)}_{i}(k, \vc{L}^{(n)}(t^{(n)}_{d,i}(k)-)) = j) - q^{(n)}_{ij}(\vc{L}^{(n)}(t^{(n)}_{d,i}(k)-)), \\
 & M^{(n)}_{q,ij}(t) = \sum_{k=1}^{N^{(n)}_{d,i}(t)} \Delta^{(n)}_{q,ij}(k), \quad t \ge 0.
\end{align*}
Then, similarly to $M^{(n)}_{p,ij}$ in \lem{Nnij-d2}, we have
\begin{lemma}\rm
\label{lem:Mdij-martingale}
$M^{(n)}_{q,ij}$ is an $\dd{F}^{(n)}$-martingale for $i,j \in \sr{K}$.
\end{lemma}
\begin{proof}
Since
\begin{align*}
   & \dd{P}\Big[\Psi^{(n)}_{i}(k, \vc{L}^{(n)}(t^{(n)}_{d,i}(k)-)) = j \Big| \sr{F}^{(n)}_{t^{(n)}_{d,i}(k)-}\Big] \nonumber\\
 & \quad = \dd{P}\Big[\Psi^{(n)}_{i}(k, \vc{L}^{(n)}(t^{(n)}_{d,i}(k)-)) = j \Big| \vc{L}^{(n)}(t^{(n)}_{d,i}(k)-) \Big] = q^{(n)}_{ij}(\vc{L}^{(n)}(t^{(n)}_{d,i}(k)-)),
\end{align*}
and $t^{(n)}_{d,i}(k)$ is $\sr{F}^{(n)}_{t^{(n)}_{d,i}(k)-}$-measurable by \lem{s-time}, we have, for $0 \le s < t$,
\begin{align*}
 & \dd{E}\big[ 1(\Psi^{(n)}_{i}(k, \vc{L}^{(n)}(t^{(n)}_{d,i}(k)-)) = j) 1(t^{(n)}_{d,i}(k) \in (s,t] \le t) \big| \sr{F}^{(n)}_{s}\big]\\
  & \quad =\dd{E}\Big[\dd{E}\big[\Psi^{(n)}_{i}(k, \vc{L}^{(n)}(t^{(n)}_{d,i}(k)-)) = j \big| \sr{F}^{(n)}_{t^{(n)}_{d,i}(k)-}\big] 1(t^{(n)}_{d,i}(k) \in (s,t]) \Big| \sr{F}^{(n)}_{s}\Big]\\
 & \quad = \dd{E}\big[q^{(n)}_{ij}(\vc{L}^{(n)}(t^{(n)}_{d,i}(k)-)) 1( t^{(n)}_{d,i}(k) \in (s,t])\big| \sr{F}^{(n)}_{s} \big].
\end{align*}
Hence, for $0 \le s < t$,
\begin{align*}
 & \dd{E}\big[M^{(n)}_{q,ij}(t) - M^{(n)}_{q,ij}(s)\big| \sr{F}^{(n)}_{s} \big] \nonumber\\
 & \quad = \sum_{k=1}^{\infty} \dd{E}\Big[\big( 1(\Psi^{(n)}_{i}(k, \vc{L}^{(n)}(t^{(n)}_{d,i}(k)-)) = j) - q^{(n)}_{ij}(\vc{L}^{(n)}(t^{(n)}_{d,i}(k)-)\big) 1(t^{(n)}_{d,i}(k) \in (s,t]) \Big| \sr{F}^{(n)}_{s}\Big) \nonumber\\
 & \quad = \sum_{k=1}^{\infty} \dd{E}\big[1(\Psi^{(n)}_{i}(k, \vc{L}^{(n)}(t^{(n)}_{d,i}(k)-)) = j) 1(t^{(n)}_{d,i}(k) \in (s,t]) \nonumber\\
 & \qquad - q^{(n)}_{ij}(\vc{L}^{(n)}(t^{(n)}_{d,i}(k)-)) 1(t^{(n)}_{d,i}(k) \in (s,t]) \big| \sr{F}^{(n)}_{s} \big] = 0.
\end{align*}
This proves that $M^{(n)}_{q,ij}$ is an $\dd{F}^{(n)}$-martingale.
\end{proof}

We next compute $N^{(n)}_{q,ij}(t)$. From the definition of $N^{(n)}_{q,ij}$, we have
\begin{align}
\label{eq:Nndij-d1}
 N^{(n)}_{q,ij}(t) & = \sum_{k=1}^{N^{(n)}_{d,i}(t)} 1(\Psi^{(n)}_{i}(k,\vc{L}^{(n)}(t^{(n)}_{d,i}(k)-)) = j) = \sum_{k=1}^{N^{(n)}_{d,i}(t)} q^{(n)}_{ij}(\vc{L}^{(n)}(t^{(n)}_{d,i}(k)-)) + M^{(n)}_{q,ij}(t) \nonumber\\
 & = \int_{0}^{t} q^{(n)}_{ij}(\vc{L}^{(n)}(s-)) dN^{(n)}_{d,i}(s) + M^{(n)}_{q,ij}(t).
\end{align}
Comparing this with the semimartingale decomposition \eq{Nnij-d1} of $N^{(n)}_{p.ij}$, we can see how $q^{(n)}_{ij}(\vc{L}^{(n)}(s-))$ complicate $N^{(n)}_{p.ij}$. To see a further insight of the influence of the state-dependent routing, we apply \eq{Nndi-d} to $d N^{(n)}_{d,i}(s)$, then we have
\begin{align*}
  \int_{0}^{t} q^{(n)}_{ij}(\vc{L}^{(n)}(s-)) dN^{(n)}_{d,i}(s) = \int_{0}^{t} q^{(n)}_{ij}(\vc{L}^{(n)}(s-)) \mu^{(n)}_{i}(\vc{L}^{(n)}(s)) ds + M^{(n)}_{qM,ij}(t) + e^{(n)}_{qR,ij}(t),
\end{align*}
where $M^{(n)}_{qM,ij}$ and $e^{(n)}_{qR,ij}$ are defined as
\begin{align}
\label{eq:Mnqdij}
 & M^{(n)}_{qM,ij}(t) = \int_{0}^{t} q^{(n)}_{ij}(\vc{L}^{(n)}(s-)) dM^{(n)}_{d,i}(s), \qquad t \ge 0,\\
\label{eq:enqrij}
 & e^{(n)}_{qR,ij}(t) = \int_{0}^{t} q^{(n)}_{ij}(\vc{L}^{(n)}(s-)) dR^{(n)}_{d,i}(s), \qquad t \ge 0.
\end{align}

Obviously, $M^{(n)}_{qM,ij}$ is a martingale. Hence, we have another semimartingale decomposition of $N^{(n)}_{q,ij}$ as
 \begin{align*}
  N^{(n)}_{q,ij}(t) & = \int_{0}^{t} q^{(n)}_{ij}(\vc{L}^{(n)}(s-)) \mu^{(n)}_{i}(\vc{L}^{(n)}(s)) ds + M^{(n)}_{qM,ij}(t) + M^{(n)}_{q,ij}(t) + e^{(n)}_{qR,ij}(t).
\end{align*}
Similarly to \lem{Lni-SM1}, substituting this into \eq{flow-1} together with \eq{Nnei-d} and \eq{Nndi-d}, we have
\begin{align}
\label{eq:f-semi-Ln}
  L^{(n)}_{i}(t) & = L^{(n)}_{i}(0) + C^{(n)}_{q,i}(t) + M^{(n)}_{q,i}(t) + e^{(n)}_{q,i}(t) \nonumber\\
  & \quad + \sum_{k \in \sr{K}} \int_{0}^{t} (\delta_{k,i} - q^{(n)}_{k,i}(\vc{L}^{(n)}(s))) d I^{(n)}_{k}(s), \quad  i \in \sr{K},
\end{align}
where $I^{(n)}_{k}$ is unchanged, and $C^{(n)}_{q,i}$, $M^{(n)}_{p,i}$ and $e^{(n)}_{d,i}$ are defined as
\begin{align}
 & C^{(n)}_{q,i}(t) = \int_{0}^{t} \widetilde{b}_{q,i}(\vc{L}^{(n)}(s)) ds,\\ 
\label{eq:Mni-Mnqi-cv}
 & M^{(n)}_{q,i}(t) = M^{(n)}_{e,i}(t) + \sum_{k \in \sr{K}} \left(M^{(n)}_{qM,ki}(t) + M^{(n)}_{q,ki}(t)\right) - M^{(n)}_{d,i}(t),\\
\label{eq:enqi}
  & e^{(n)}_{q,i}(t) = R^{(n)}_{e,i}(t) + \sum_{k \in \sr{K}} e^{(n)}_{qR,ki}(t) - R^{(n)}_{d,i}(t) - T_{A,i}(0) + T_{S,i}(0)).
\end{align}
Similarly to $\widehat{L}^{(n)}_{i}$ and $\widehat{\lambda}^{(n)}_{i}$, denote the diffusion scaled versions of $q^{(n)}_{k,i}$, $e^{(n)}_{q,i}$ and $M^{(n)}_{q,i}$, respectively, by $\widehat{q}^{(n)}_{k,i}$, $\widehat{e}^{(n)}_{q,i}$ and $\widehat{M}^{(n)}_{q,i}$, then \eq{f-semi-Ln} implies the next lemma.
 
\begin{lemma}
\label{lem:hf-semi-Ln}
For the $n$-th fully state-dependent GJN, the queue-length vector process $\widehat{\vc{L}}^{(n)}$ is decomposed as
\begin{align}
\label{eq:hf-semi-Ln}
  \widehat{L}^{(n)}_{i}(t) & = \widehat{L}^{(n)}_{i}(0) + \int_{0}^{t} \widehat{\widetilde{b}}^{(n)}_{e,i}(\widehat{\vc{L}}^{(n)}(s)) ds + \widehat{M}^{(n)}_{q,i}(t) + \widehat{e}^{(n)}_{q,i}(t) \nonumber\\
  & \quad + \sum_{k \in \sr{K}} \int_{0}^{t} (\delta_{k,i} - \widehat{q}^{(n)}_{k,i}(\widehat{\vc{L}}^{(n)}(s))) d \widehat{I}^{(n)}_{k}(s), \qquad t \ge 0, \ i \in \sr{K}.
\end{align}
\end{lemma}

For the fully state-dependent GJN under the present assumptions, it is questioned whether or not the heavy-traffic limit of $\vc{L}^{(n)}$ is obtained similarly to the proof of \thr{main-1}. This would be true if $\|\widehat{e}_{qR,ki}^{(n)}\|_{t}^{*}$ vanishes in probability as $n \to \infty$, because it implies that $\widehat{e}^{(n)}_{q,i}(t)$ vanishes as $n \to \infty$. However, it follows from its definition that
\begin{align}
\label{eq:en-qrij}
  \widehat{e}^{(n)}_{qR,ij}(t) & = n^{-1/2} \int_{0}^{nt} q^{(n)}_{ij}(\vc{L}^{(n)}(s-)) \big(R^{(n)}_{d,i}(s) d N^{(n)}_{d,i}(s) - \mu^{(n)}_{i}(\vc{L}^{(n)}(s)) ds \big).
\end{align}
Hence, if $\widehat{q}^{(n)}_{ij}(\vc{u})$ does not depend on $\vc{u}$, then \eq{en-qrij} vanishes as $n \to \infty$ because
\begin{align*}
  n^{-1/2} \int_{0}^{nt} \big(R^{(n)}_{d,i}(s) d N^{(n)}_{d,i}(s) - \mu^{(n)}_{i}(\vc{L}^{(n)}(s)) ds \big) = n^{-1/2} R^{(n)}_{d,i}(nt) = \widehat{R}^{(n)}(t)
\end{align*}
vanishes in probability as $n \to \infty$ by (S.2) in the proof of \pro{Sgn-C-tight} (see \app{proof-Step2}). Otherwise, it is hard to see that $\widehat{e}^{(n)}_{qR,ij}(t)$ vanishes as $n \to \infty$. Thus, it is likely impossible to apply the same technique as the proof of \thr{main-1}.

\subsection{Alternative semimartingale approach}
\label{sec:alternative}

To overcome the problem arising in \sectn{fSD SM}, we consider an alternative semimartingale approach. This approach applies semimartingale decompositions to test functions of the Markov process $\vc{X}^{(n)}$, where recall that $\vc{X}^{(n)}$ is defined by \eq{Xn}. For these test functions, we take the same test functions which have been used in the BAR approach (e.g, see \cite{BravDaiMiya2017,BravDaiMiya2025,KobaMiyaSaku2026}). Note that the BAR approach is only applicable for $\vc{X}^{(n)}$ to be stationary process. Nevertheless, it will be shown that those test functions are useful for diffusion approximations without the stationarity assumption. Recall that the inner product of the vectors $\vc{a}, \vc{b} \in \dd{R}^{K}$ is denoted by $\vc{a} \cdot \vc{b} \equiv \sum_{i \in \sr{K}} a_{i} b_{i}$.

To define a test function for $\vc{X}^{(n)}$, we introduce the following notations. Define $\widecheck{\vc{a}}_{n}$ by $\widecheck{a}_{i,n} = a_{i} \wedge n^{1/2}$ for $\vc{a} \in \dd{R}^{K}$. Similarly, define $\widecheck{\vc{a}}^{(n)}$ by $\widecheck{a}^{(n)}_{i} = a^{(n)}_{i} \wedge n^{1/2}$ for $\vc{a}^{(n)} \in \dd{R}^{K}$. Define
\begin{align}
\label{eq:gnt}
  g^{(n)}_{\vc{\theta}}(\vc{X}^{(n)}(t)) = \exp\left(- \vc{\eta}^{(n)}(\vc{\theta}) \inprod \widecheck{\vc{R}}^{(n)}_{e}(t) - \vc{\zeta}^{(n)}(\vc{\theta},\vc{L}^{(n)}(t)) \inprod \widecheck{\vc{R}}^{(n)}_{d}(t)\right), \qquad \vc{\theta} \in \dd{R}^{K},
\end{align}
where $\vc{\eta}^{(n)}(\vc{\theta})$ is the vector in $\dd{R}^{K}$ whose $i$-th entry is $\eta^{(n)}_{i}(\theta_{i}) \in \dd{R}$ for $i \in \sr{K}$, and $\vc{\zeta}^{(n)}(\vc{\theta},\vc{u})$ is the vector in $\dd{R}^{K}$ whose $i$-th entry is $\zeta^{(n)}_{i}(\vc{\theta},\vc{u}) \in \dd{R}$ for $\vc{u} \in \dd{S}$ and $i \in \sr{K}$. We let $\eta^{(n)}_{i}(\theta_{i}) = 0$ for $i \in \sr{K} \setminus \sr{E}$, and define $\eta^{(n)}_{i}(\theta_{i}) = 0$ for $i \in \sr{E}$ and $\zeta^{(n)}_{i}(\vc{\theta},\vc{u})$ for $i \in \sr{K}$ as the solutions of the following equations as long as they uniquely exists.
\begin{align}
\label{eq:eta-n}
 & e^{\theta_{i}} \dd{E}\left[e^{-\eta^{(n)}(\theta_{i}) \widecheck{T}_{A,i,n}} \right] = 1, \qquad i \in \sr{E},\\
\label{eq:zeta-n}
 & t_{i}(\vc{\theta},\vc{u}) \dd{E}\left[e^{-\zeta^{(n)}_{i}(\vc{\theta},\vc{u}) \widecheck{T}_{S,i,n}} \right] = 1, \qquad \vc{u} \in \dd{S}_{i+}, \ i \in \sr{K}, 
\end{align}
where $\theta_{0} = 0$, and
\begin{align}
\label{eq:titu}
  t_{i}(\vc{\theta},\vc{u}) = e^{-\theta_{i}} \sum_{j \in \ol{\sr{K}}} q^{(n)}_{ij}(\vc{u}) e^{\theta_{j}}, \qquad i \in \sr{K}, \ \vc{\theta} \in \dd{R}^{K}, \ \vc{u} \in \dd{S}.
\end{align}
By \cite[Lemma 3.2]{BravDaiMiya2017}, $\eta^{(n)}_{i}(\theta_{i})$ and $\zeta^{(n)}_{i}(\vc{\theta},\vc{u})$ uniquely exist for $\|\vc{\theta}\| \le c$ for some constant $c > 0$. Furthermore, Lemmas 7.4 and 7.5 of \cite{BravDaiMiya2025} shows that they are analytically tractable due to \lem{Taylor-1}.

Then, the test function $f^{(n)}_{\vc{\theta}}$ for $\vc{X}^{(n)}(t) \equiv (\vc{L}^{(n)}(t), \vc{R}^{(n)}_{e}(t), \vc{R}^{(n)}_{d}(t))$ and $\vc{\theta} \in \dd{R}^{K}$ is defined as
\begin{align}
\label{eq:test-fnt}
  f^{(n)}_{\vc{\theta}}(\vc{X}^{(n)}(t)) = \exp\big( \vc{\theta} \inprod \vc{L}^{(n)}(t) \big) g^{(n)}_{\vc{\theta}}(\vc{X}^{(n)}(t)).
\end{align}
This form of test functions has been used for the BAR approach to the heavy traffic limits of the stationary queue-length distributions.

Note that $f^{(n)}(\vc{X}^{(n)}(t))$ is a piecewise deterministic function of $t \ge 0$ whose discontinuous instants are counted by $N^{(n)}_{e,i}$ and $N^{(n)}_{d,i}$ for $i \in \sr{K}$. For simplicity, we assume that all of the counting processes $N^{(n)}_{e,i}$ and $N^{(n)}_{d,j}$ for $i,j \in \sr{K}\}$ have no common counting time, although this condition can be removed by ordering the events caused by them at the instants when more than one counting processes are simultaneously counted.

Denote by $\vc{\mu}^{(n)}(\vc{u})$ the vector whose $i$-th entry is $\mu^{(n)}_{i}(\vc{u})$. Denote the right-hand derivative of a function $f$ by $\frac {d^{+}}{dt}$ if it exists. Let
\begin{align*}
 & \widecheck{\lambda}^{(n)}_{R,i}(\vc{L}^{(n)}(t)) = \lambda^{(n)}_{i}(\vc{L}^{(n)}(t)) 1(R^{(n)}_{e,i}(t) < n^{1/2}), \\
 & \widecheck{\mu}^{(n)}_{R,i}(\vc{L}^{(n)}(t)) = \mu^{(n)}_{i}(\vc{L}^{(n)}(t)) 1(R^{(n)}_{d,i}(t) < n^{1/2}),
\end{align*}
and let $\widecheck{\vc{\lambda}}^{(n)}_{R}(t)$ and $\widecheck{\vc{\mu}}^{(n)}_{R,+}(t)$ be the vectors whose $i$-th entry are $\widecheck{\lambda}^{(n)}_{R,i}(\vc{L}^{(n)}(t))$ and $\widecheck{\mu}^{(n)}_{R,i}(\vc{L}^{(n)}(t))$, respectively, then
\begin{align*}
   \frac {d^{+}}{dt} \widecheck{R}^{(n)}_{e,i}(t) = -\widecheck{\lambda}^{(n)}_{R,i}(\vc{L}^{(n)}(t)), \qquad \frac {d^{+}}{dt} \widecheck{R}^{(n)}_{d,i}(t) = -\widecheck{\mu}^{(n)}_{R,i}(\vc{L}^{(n)}(t)),
\end{align*}
imply that
\begin{align*}
  \frac {d^{+}} {dt} f^{(n)}_{\vc{\theta}}(\vc{X}^{(n)}(t)) & = \kappa^{(n)}_{\vc{\theta}}(\vc{L}^{(n)}(t)) f^{(n)}_{\vc{\theta}}(\vc{X}^{(n)}(t)).
\end{align*}
where
\begin{align}
\label{eq:kant}
  \kappa^{(n)}_{\vc{\theta}}(\vc{u}) = \vc{\eta}^{(n)}(\vc{\theta}) \inprod \widecheck{\vc{\lambda}}^{(n)}_{R}(\vc{u}) + \vc{\zeta}^{(n)}(\vc{\theta},\vc{u}) \inprod \widecheck{\vc{\mu}}^{(n)}_{R}(\vc{u}), \qquad \vc{u} \in \dd{S}, \ \vc{\theta} \in \dd{R}^{K}.
\end{align}
Hence, by an elementary calculus,
\begin{align}
\label{eq:fSD flow-1}
  f^{(n)}_{\vc{\theta}}(\vc{X}^{(n)}(t)) & = f^{(n)}_{\vc{\theta}}(\vc{X}^{(n)}(0)) + \int_{0}^{t} \kappa^{(n)}_{\vc{\theta}}(\vc{L}^{(n)}(s)) f^{(n)}_{\vc{\theta}}(\vc{X}^{(n)}(s)) ds \nonumber\\
  & \quad + \sum_{i \in \sr{K}} \int_{0}^{t} \Delta f^{(n)}_{\vc{\theta}}(\vc{X}^{(n)}(t)) \left(dN^{(n)}_{e,i}(s) + dN^{(n)}_{d,i}(s)\right), \quad t \ge 0,
\end{align}
where $\Delta f^{(n)}_{\vc{\theta}}(\vc{X}^{(n)}(t)) =  f^{(n)}_{\vc{\theta}}(\vc{X}^{(n)}(t)) - f^{(n)}_{\vc{\theta}}(\vc{X}^{(n)}(t-))$.

The test function $f^{(n)}_{\vc{\theta}}$ of \eq{test-fnt} has been used for the BAR approach. We will consider the heavy-traffic limit of $\vc{L}^{(n)}$ (not $\vc{X}^{(n)}$) as a solution of a constrained martingale problem. This is the problem to characterize a Markov process through a semimartingale decomposition of the processes which are mapped by test functions  (see Section 4.4 of \cite{EthiKurt1986}).

We expect that the collection $\{f^{(n)}_{\vc{\theta}}; \vc{\theta} \in \dd{R}_{-}^{K}\}$ is suitable as the class of test functions for the constrained martingale problem, where recall that $\dd{R}_{-} = \{x \in \dd{R}; x \le 0\}$. For this, let
\begin{align}
\label{eq:fSD Ynt-1}
  Y^{(n)}_{\vc{\theta}}(t) = f^{(n)}_{\vc{\theta}}(\vc{X}^{(n)}(t)), \qquad t \ge 0,
\end{align}
and we derive a semimartingale decomposition for $Y = Y^{(n)}_{\vc{\theta}}$ by \lem{DM-SM}. Note that the sets of the discontinuous instants of $Y^{(n)}_{\vc{\theta}}$ are $\{t^{(n)}_{e,i}(m); m \in \dd{N}\}$ for $i \in \sr{E}$ and $\{t^{(n)}_{d,i}(m); m \in \dd{N}\}$ for $i \in \sr{K}$, then we observe the following facts.

\begin{lemma}
\label{lem:fSD key-1}
For the fully state-dependent GJN, for $\vc{\theta} \in \dd{R}_{-}^{K}$ and $n \in \dd{N}$,
\begin{align}
\label{eq:fSD DYei}
  & \dd{E}[\Delta Y^{(n)}_{\vc{\theta}}(t^{(n)}_{e,i}(m))|\sr{G}_{t^{(n)}_{e,i}(m)-}] = 0, \qquad m \ge 1, \ i \in \sr{E},\\
\label{eq:fSD DYdi}
  & \dd{E}[\Delta Y^{(n)}_{\vc{\theta}}(t^{(n)}_{d,i}(m))|\sr{G}_{t^{(n)}_{d,i}(m)-}] = 0, \qquad m \ge 1, \ i \in \sr{K}.
\end{align}
\end{lemma}
\begin{proof}
Since $\widecheck{R}^{(n)}_{e,i}(t^{(n)}_{e,i}(m)-) = 0$ and $\widecheck{R}^{(n)}_{e,i}(t^{(n)}_{e,i}(m)) = \widecheck{T}^{(n)}_{A,i}(m)$,
\begin{align}
\label{eq:DYnei-m}
 & \Delta Y^{(n)}_{\vc{\theta}}(t^{(n)}_{e,i}(m)) = f^{(n)}_{\vc{\theta}}(\vc{X}^{(n)}(t^{(n)}_{e,i}(m))) - f^{(n)}_{\vc{\theta}}(\vc{X}^{(n)}(t^{(n)}_{e,i}(m)-)) \nonumber\\
  & \quad = \big(e^{\theta_{i} - \eta^{(n)}(\vc{\theta}) \widecheck{T}^{(n)}_{A,i}(m)} - 1\big) \exp\big(\vc{\theta} \inprod \vc{L}^{(n)}(t^{(n)}_{e,i}(m)-) \big) g^{(n)}_{\vc{\theta}}(\check{\vc{X}}^{(n)}(t^{(n)}_{e,i}(m)-)).
\end{align}
Because $\widecheck{T}^{(n)}_{A,i}(m)$ is independent of $\sr{G}_{t^{(n)}_{e,i}(m)-}$, \eq{eta-n} and \eq{DYnei-m} yield
\begin{align*}
  \dd{E}[\Delta Y^{(n)}_{\vc{\theta}}(t^{(n)}_{e,i}(m))|\sr{G}_{t^{(n)}_{e,i}(m)-}] = \dd{E}\big[e^{\theta_{i} - \eta^{(n)}(\vc{\theta}) \widecheck{T}^{(n)}_{A,i}(m)} - 1\big] = 0.
\end{align*}
Thus, \eq{fSD DYei} is proved. Similarly, by \eq{zeta-n},
\begin{align*}
  & \dd{E}[\Delta Y^{(n)}_{\vc{\theta}}(t^{(n)}_{d,i}(m))|\sr{G}_{t^{(n)}_{e,i}(m)-}] \nonumber\\
  & \quad = \dd{E}\Big[e^{-\theta_{i}} \sum_{j \in \ol{K}} q^{(n)}_{ij}(\vc{L}^{(n)}(t^{(n)}_{d,i}(m)-)) e^{\theta_{j}} e^{\zeta^{(n)}(\vc{\theta},\vc{L}^{(n)}(t^{(n)}_{d,i}(m)-)) \widecheck{T}^{(n)}_{S,i}(m)} - 1\Big] = 0.
\end{align*}
This proves \eq{fSD DYdi}.
\end{proof}

For $\vc{\theta} \in \dd{R}_{-}^{K}$, define $M^{(n)}_{\vc{\theta},e,i}$ for $i \in \sr{E}$, $M^{(n)}_{\vc{\theta},d,i}$ for $i \in \sr{K}$ and $M^{(n)}_{\vc{\theta}}$ as
\begin{align}
\label{eq:Mntei}
 & M^{(n)}_{\vc{\theta},e,i}(t) = \int_{0}^{t} \big(e^{\theta_{i} - \eta^{(n)}(\vc{\theta}) \widecheck{T}^{(n)}_{A,i}(N^{(n)}_{e,i}(s))} - 1\big) Y^{(n)}_{\vc{\theta}}(s-) d N^{(n)}_{e,i}(s),\\
\label{eq:Mntdi}
 & M^{(n)}_{\vc{\theta},d,i}(t) = \int_{0}^{t} \Big(e^{-\theta_{i}} \sum_{j \in \ol{K}} q_{ij}(\vc{L}^{(n)}(s-)) e^{\theta_{j}} e^{-\zeta^{(n)}(\vc{\theta},\vc{L}^{(n)}(s-)) \widecheck{T}^{(n)}_{S,i}(N^{(n)}_{d,i}(s))} - 1 \Big) \nonumber\\
 & \hspace{50ex} \times Y^{(n)}_{\vc{\theta}}(s-) d N^{(n)}_{d,i}(s), \\
\label{eq:Mnt}
 & M^{(n)}_{\vc{\theta}}(t) = \sum_{i \in \sr{E}} M^{(n)}_{\vc{\theta},e,i}(t) + \sum_{i \in \sr{K}} M^{(n)}_{\vc{\theta},d,i}(t).
\end{align}
By Lemmas \lemt{cqv-atomic} and \lemt{fSD key-1}, $M^{(n)}_{\vc{\theta},e,i}$, $M^{(n)}_{\vc{\theta},d,i}$ and $M^{(n)}_{\vc{\theta}}$ are $\dd{F}^{(n)}$-martingales, and, by \eq{fSD flow-1}, we have the following semimartingale decomposition of $Y^{(n)}_{\vc{\theta}}$.
\begin{lemma}
\label{lem:fSD flow-2}
For the fully state-dependent GJN, we have, for $\vc{\theta} \in \dd{R}_{-}^{K}$,
\begin{align}
\label{eq:fSD flow-2}
  f^{(n)}_{\vc{\theta}}(\vc{X}^{(n)}(t)) & = 1 + \int_{0}^{t} \kappa^{(n)}_{\vc{\theta}}(\vc{L}^{(n)}(s)) f^{(n)}_{\vc{\theta}}(\vc{X}^{(n)}(s)) ds + M^{(n)}_{\vc{\theta}}(t), \qquad t \ge 0,
\end{align}
\end{lemma}

The equation \eq{fSD flow-2} can be considered an exponential test function version of the semimartingale decomposition of \cite{AtarMiya2026}. Note that this equation cannot be considered as a constrained martingale problem for $\vc{X}^{(n)}$ because the collection of $f^{(n)}_{\vc{\theta}}$ for $\vc{\theta} \in \dd{R}^{K}$ cannot determine the distribution of $\vc{X}^{(n)}(t)$ for each fixed $t \ge 0$. However, we conjecture that its heavy-traffic limit is a constrained martingale problem for the heavy-traffic limit $\vc{Z}$ of $\widehat{\vc{L}}^{(n)}$ as $n \to \infty$ because $\widehat{\vc{R}}^{(n)}$ likely vanishes as $n \to \infty$, namely, $\vc{X}^{(n)} \os{w}{\to} (\vc{Z}, \vc{0})$.

\subsection{Heavy-traffic limit of the fully state-dependent GJN}
\label{sec:fSD HTL}

Based on \lem{fSD flow-2}, we aim to characterize the heavy-traffic limit of the queue-length vector as the solution of a Martingale problem. Let
\begin{align}
\label{eq:hYnt}
\begin{split}
 & \widehat{Y}^{(n)}_{\vc{\theta}}(t) = f^{(n)}_{n^{-1/2}\vc{\theta}}(\vc{X}^{(n)}(nt)), \\
 & \widehat{M}^{(n)}_{\vc{\theta},e,i}(t) =M^{(n)}_{n^{-1/2} \vc{\theta},e,i}(nt), \quad \widehat{M}^{(n)}_{\vc{\theta},d,i}(t) =M^{(n)}_{n^{-1/2} \vc{\theta},d,i}(nt),\\
 & \widehat{M}^{(n)}_{\vc{\theta}}(t) = M^{(n)}_{n^{-1/2} \vc{\theta}}(nt) = \sum_{i \in \sr{E}} \widehat{M}^{(n)}_{\vc{\theta},e,i}(t) + \sum_{i \in \sr{K}} \widehat{M}^{(n)}_{\vc{\theta},d,i}(t), 
\end{split} \qquad t \ge 0, \ n \ge 1.
\end{align}
Then,
\begin{align}
\label{eq:fSD hYnt}
  & \widehat{Y}^{(n)}_{\vc{\theta}}(t) = e^{\vc{\theta} \inprod \widehat{\vc{L}}^{(n)}(t)} g^{(n)}_{n^{-1/2}\vc{\theta}}(\vc{X}^{(n)}(nt)) \nonumber\\
  & \quad = e^{\vc{\theta} \inprod \widehat{\vc{L}}^{(n)}(t)} \exp\left(- \vc{\eta}^{(n)}(n^{-1/2}\vc{\theta}) \inprod \widecheck{\vc{R}}^{(n)}_{e}(nt) - \vc{\zeta}^{(n)}(n^{-1/2}\vc{\theta},\vc{L}^{(n)}(nt)) \inprod \widecheck{\vc{R}}^{(n)}_{d}(nt)\right),
\end{align}
and, by \lem{fSD flow-2}.
\begin{align}
\label{eq:fSD flow-3}
 & \widehat{Y}^{(n)}_{\vc{\theta}}(t) = \widehat{Y}^{(n)}_{\vc{\theta}}(0) + \int_{0}^{t} n \kappa^{(n)}_{n^{-1/2} \vc{\theta}}(\vc{L}^{(n)}(ns)) \widehat{Y}^{(n)}_{\vc{\theta}}(s) ds + \widehat{M}^{(n)}_{\vc{\theta}}(t), \qquad t \ge 0, 
\end{align}
where
\begin{align}
\label{eq:hMntei}
   & \widehat{M}^{(n)}_{\vc{\theta},e,i}(t) = \int_{0}^{t} \big(e^{n^{-1/2}\theta_{i} - \eta^{(n)}(n^{-1/2}\vc{\theta}) \widecheck{T}^{(n)}_{A,i}(N^{(n)}_{e,i}(ns))} - 1\big) \widehat{Y}^{(n)}_{\vc{\theta}}(s-) d N^{(n)}_{e,i}(ns),\\
\label{eq:hMntdi}
 & \widehat{M}^{(n)}_{n^{-1/2}\vc{\theta},d,i}(t) = \int_{0}^{t} \Big(e^{-n^{-1/2}\theta_{i}} \sum_{j \in \ol{K}} q_{ij}(\vc{L}^{(n)}(s-)) e^{n^{-1/2}\theta_{j}} e^{-\zeta^{(n)}(n^{-1/2}\vc{\theta},\vc{L}^{(n)}(s-)) \widecheck{T}^{(n)}_{S,i}(N^{(n)}_{d,i}(s))} - 1 \Big) \nonumber\\
 & \hspace{50ex} \times \widehat{Y}^{(n)}_{\vc{\theta}}(s-) d N^{(n)}_{d,i}(s), 
\end{align}

To compute the right-hand side of \eq{fSD flow-3}, we will use the following expansions of $\eta^{(n)}_{i}$ and $\zeta^{(n)}_{i0}$.

In this section, the following lemma is a key to this derivation, which also follows immediately from Lemma 4.1 of \cite{BravDaiMiya2017} (see also Lemma C.1 of \cite{BravDaiMiya2025}).

\begin{lemma}
\label{lem:Taylor-1}
Let $T$ be a positive random variable with $\dd{E}(T)=1$. For each $n \in \dd{N}$, let $\widecheck{T}_{n} = T \wedge n^{1/2}$. Then, there exists a unique function $f_{n}$: $\dd{R} \to \dd{R}$ such that
\begin{align}\label{eq:inv}
  \dd{E}(e^{-f_{n}(x) \widecheck{T}_{n}}) = e^{-x}, \qquad x \in \dd{R}.
\end{align}
Furthermore,
\begin{itemize}
\item [(i)] For each $x \in \dd{R}$, $f_{\infty}(x) \equiv \lim_{n \to \infty} f_{n}(x)$ exists and is finite.
\item [(ii)] For each $x \ge 0$ (resp.\ $x < 0$), $f_{n}(x)$ is decreasing (resp. increasing) in $n \ge 1$ as $n$ is increasing. Hence, $\sup_{n \ge 1} |f_{n}(x)| \le |f_{1}(x)|1(x \ge 0) +|f_{\infty}(x)| 1(x < 0)$.
\item [(iii)] For each $n \ge 1$, $f_{n}(x)$ is increasing, convex and infinitely differentiable in $x \in \dd{R}$.
\item [(iv)] For any $n \in \dd{N}$ and any $a > 0$,
\begin{align}
\label{eq:Taylor1}
 & \left|f_{n}(x) - \widecheck{\lambda}_{T,n} x - \frac 12 \widecheck{\lambda}_{T,n}^{3} \widecheck{\sigma}^{2}_{T,n} x^{2}\right| \le c_{n}(x),\\
\label{eq:Taylor2}
  & |f_{n}(x)| \le \max \left(\check{\lambda}_{T,1}, |f_{1}(a)|/a \right) |x|, \qquad |x| \le a, 
\end{align}
where $\widecheck{\lambda}_{T,n} = 1/\dd{E}(\widecheck{T}_{n})$, $\widecheck{\sigma}^{2}_{T,n} = {\rm var}(\widecheck{T}_{n})$, $c_{n}(x) = \frac {x^{2}}{2} \sup_{|y| \le |x|}|f_{n}''(y) - f_{n}''(0)|$, and
\begin{align}
\label{eq:fw 2nd-de}
  f_{n}''(y) = \frac {e^{-y}} {\dd{E}(\widecheck{T}_{n} e^{-f_{n}(y) \widecheck{T}_{n}})} \left( e^{-2y} \frac {\dd{E}(\widecheck{T}_{n}^{2} e^{-f_{n}(y) \widecheck{T}_{n}})} {[\dd{E}(\widecheck{T}_{n} e^{-f_{n}(y) \widecheck{T}_{n}})]^{2}} - 1\right), \qquad y \in \dd{R}.
\end{align}
\end{itemize}
\end{lemma}
The figure below illustrates the function $f_{n}$ of this lemma.
\begin{figure}[htbp]
\begin{center}
\includegraphics[height=6.0cm]{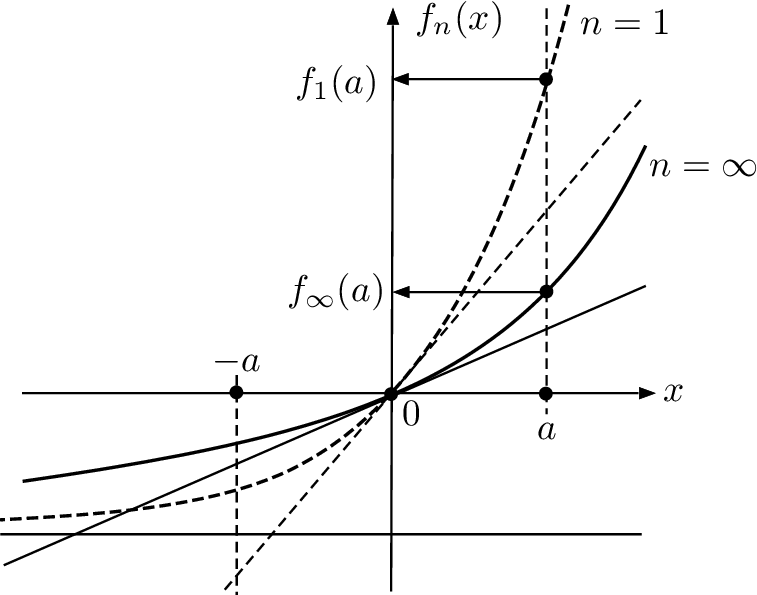}
\caption{Graph of $f_{n}(x)$ and its tangents at $x=0$}
\label{fig:fSD-fn-1}
\end{center}
\end{figure}

Applying \lem{Taylor-1} to $\eta^{(n)}_{i}(n^{-1/2} \theta_{i})$ and $x = \theta_{i}$, we have, for $i \in \sr{E}$,
\begin{align}
\label{eq:eta asymptotic 1}
& \Big|\eta^{(n)}_i(n^{-1/2}\theta_i) - \widecheck{\lambda}^{(n)}_{i} n^{-1/2} \theta_i - \frac 12 n^{-1} (\widecheck{\lambda}^{(n)}_{i})^{3} \widecheck{\sigma}_{A,i,n}^{2} \theta_i^{2} \Big| \le c_{e,i,n}(n^{-1/2}\theta_i),\\
\label{eq:eta asymptotic 2}
 &|\eta^{(n)}_i(n^{-1/2}\theta_i)| \le \max \left(\check{\lambda}^{(1)}_{i}, |\eta^{(1)}_{i}(a)|/a \right) n^{-1/2}|\theta_i| , \qquad n^{-1/2} |\theta_i| \leq a,
\end{align}
where, for $T = T_{A,i}$, $\widecheck{\lambda}^{(n)}_{i} = \widecheck{\lambda}_{T,n}$, $\widecheck{\sigma}_{A,i,n} = \widecheck{\sigma}_{T,n}$ and $c_{e,i,n}(x) = c_{n}(x)$ for $c_{n}$ of \lem{Taylor-1}.

Similarly, for $i \in \sr{K}$, applying \lem{Taylor-1} to $\zeta^{(n)}_{i}(n^{-1/2} \vc{\theta},\vc{u})$ and $x = t_{i}(\vc{\theta},\vc{u})$, and letting $\xi_{i,n}(x) = f_{n}(x)$  for $T = T_{S,i}$, $\widecheck{\mu}^{(n)}_{i} = \widecheck{\mu}_{T,n}$,  it is immediate that 
\begin{align*}
  \zeta^{(n)}_{i}(n^{-1/2} \vc{\theta},\vc{u}) = \xi_{i,n}(t_{i}(\vc{\theta},\vc{u})), \qquad \vc{\theta} \in \dd{R}, \ \vc{u} \in \dd{S},
\end{align*}
as long as the right-hand side of this equation is well defined. Furthermore, by Taylor expansion, it can be shown that, for each $i \in \sr{K}$  and $n \geq 1$, there are $c_{s,i,n}(n^{-1/2} \vc{\theta},\vc{u})$ and $d_{s,i,n}(a)$ such that
\begin{align}
\label{eq:zeta asymptotic 1}
 & \Big|\zeta^{(n)}_{i}(n^{-1/2}\vc{\theta},\vc{u}) + \widecheck{\mu}^{(n)}_{i} \Big( n^{-1/2} \theta_{i} - \sum_{k \in \sr{K}} q^{(n)}_{ik}(\vc{u}) n^{-1/2} \theta_{k} \Big) \nonumber\\
 & \hspace{15ex}  - \frac{1}{2} n^{-1} \widecheck{\mu}^{(n)}_{i} \Big(\sum_{k \in \sr{K}} \theta_k^2 q^{(n)}_{ik}(\vc{u}) - \big( \sum_{k \in \sr{K}}\theta_k q^{(n)}_{ik}(\vc{u}) \big)^2 \Big) \nonumber \\
 & \hspace{15ex} - \frac 12 n^{-1} \big(\widecheck{\mu}^{(n)}_{i} \big)^{3} \widecheck{\sigma}_{S,i,n}^{2} \Big(- \theta_{i} + \sum_{k \in \sr{K}} q^{(n)}_{ik}(\vc{u}) \theta_{k} \Big)^{2}  \Big| \le c_{s,i,n}(n^{-1/2} \vc{\theta},\vc{u}) ,\\
\label{eq:zeta asymptotic 2}
 & |\zeta^{(n)}_{i}(n^{-1/2}\vc{\theta},\vc{u})| \le d_{s,i,n}(a) n^{-1/2} \|\vc{\theta}\|, \qquad n^{-1/2} \|\vc{\theta}\| \leq a,
\end{align}
where $c_{s,i,n}(n^{-1/2} \vc{\theta},\vc{u})$ and $d_{s,i,n}(a)$ satisfy that, for $a > 0$,
\begin{align}
\label{eq:cein}
 & \lim_{n \to \infty} \sup_{0 < \|\vc{\theta}\| < a} \frac {c_{e,i,n}(n^{-1/2} \theta_{i})} {n^{-1}|\theta_{i}|} = 0, \qquad \vc{u} \in \dd{S}, \ i \in \sr{E},\\
\label{eq:csin}
 & \lim_{n \to \infty} \sup_{0 < \|\vc{\theta}\| < a} \frac {c_{s,i,n}(n^{-1/2} \vc{\theta},\vc{u})}{n^{-1}\{\vc{\theta}\|} = 0, \qquad \vc{u} \in \dd{S}, \ i \in \sr{K},\\
\label{eq:dsin}
 & \sup_{n \ge 1} d_{s,i,n}(n^{-/2} a) < \infty, \qquad i \in \sr{K}.
\end{align}
Formulas \eq{zeta asymptotic 1}--\eq{dsin} can be proved in the same way as Lemmas 4.2 and 4.3 of \cite{BravDaiMiya2017}.

Define the diffusion scaled versions of $g^{(n)}_{\vc{\theta}}$ as
\begin{align*}
  \widehat{g}^{(n)}_{\vc{\theta}}(\vc{X}^{(n)}(t)) = g^{(n)}_{n^{-1/2} \vc{\theta}}(\vc{X}^{(n)}(nt)),
\end{align*}
then
\begin{lemma}
\label{lem:hgnt-0}
For each $\vc{\theta} \in \dd{R}^{K}$, $\|\widehat{g}^{(n)}_{\vc{\theta}} \circ \vc{X}^{(n)} - 1\|_{t}^{*}$ and $\|\widehat{Y}^{(n)}(t) - e^{\vc{\theta} \cdot \widehat{\vc{L}}^{(n)}(t)}\|_{t}^{*}$ vanish in probability as $n \to \infty$, where $\widehat{g}^{(n)}_{\vc{\theta}} \circ \vc{X}^{(n)}(t) = \widehat{g}^{(n)}_{\vc{\theta}}(\vc{X}^{(n)}(t))$.
\end{lemma}
\begin{proof}
By the definition \eq{gnt} of $g^{(n)}_{\vc{\theta}}$, 
\begin{align*}
 & \widehat{g}^{(n)}_{\vc{\theta}}(\vc{X}^{(n)}(t)) = \exp\Big(- \vc{\eta}^{(n)}(n^{-1/2} \vc{\theta}) \inprod (\vc{R}^{(n)}_{e}(n t) \wedge n^{1/2})\nonumber\\
 & \hspace{22ex} - \vc{\zeta}^{(n)}(n^{-1/2}\vc{\theta},\vc{L}^{(n)}(nt)) \inprod (\vc{R}^{(n)}_{d}(n t) \wedge n^{1/2})\Big).
\end{align*}
Recall $\widehat{R}^{(n)}_{e,i}(t) = n^{-1/2} R^{(n)}_{e,i}(n t)$ and $\widehat{R}^{(n)}_{d,i}(t) = n^{-1/2} R^{(n)}_{d,i}(n t)$, then, by \eq{eta asymptotic 2} and \eq{zeta asymptotic 2},
\begin{align*}
 & |\eta^{(n)}_{i}(n^{-1/2} \theta_{i}) (R^{(n)}_{e,i}(n t) \wedge n^{1/2})| \le \max \left(\check{\lambda}_{i,1}, |\eta^{(1)}_{i}(a)|/a \right) |\theta_i| (\widehat{R}^{(n)}_{e,i}(t) \wedge 1),\\
 & |\zeta^{(n)}_{i}(n^{-1/2}\vc{\theta},\vc{L}^{(n)}(nt)) (R^{(n)}_{d,i}(n t) \wedge n^{1/2})| \le d_{s,i,n}(a) \|\vc{\theta}\| (\widehat{R}^{(n)}_{d,i}(t) \wedge 1),
\end{align*}
for $n^{-1/2}|\theta_{i}| \le a$ and $n^{-1/2} \|\vc{\theta}\| \le a$ for each $a > 0$. Since $\|\widehat{R}^{(n)}_{e,i}\|_{t}^{*} \to 0$ and $\|\widehat{R}^{(n)}_{d,i}\|_{t}^{*} \to 0$ in probability as $n \to \infty$ are proved in (Step 2) in the proof of \pro{Sgn-C-tight}, we have
\begin{align*}
 & \lim_{n \to \infty} \sup_{s \in [0,t]} |\eta^{(n)}_{i}(n^{-1/2} \theta_{i}) (R^{(n)}_{e,i}(n t) \wedge n^{1/2})| = 0,\\
 & \lim_{n \to \infty} \sup_{s \in [0,t]} |\zeta^{(n)}_{i}(n^{-1/2}\vc{\theta},\vc{L}^{(n)}(nt)) (R^{(n)}_{d,i}(n t) \wedge n^{1/2})| = 0.
\end{align*}
Hence, the lemma is proved because  $|1 - e^{x}| \le \max(|x|1(x \le 0), 2x 1(0 < x < 1/2))$.
\end{proof}

We now aim to prove that $\{\widehat{Y}^{(n)}_{\vc{\theta}}; n \ge 1\}$ is $C$-tight. To this end, we first compute the heavy-traffic asymptotic of $\kappa^{(n)}_{\vc{\theta}}$. Let $\widehat{\kappa}^{(n)}_{\vc{\theta}}(\vc{u}) = \kappa^{(n)}_{n^{-1/2} \vc{\theta}} (n^{1/2} \vc{u})$, then, by \eq{eta asymptotic 1} and \eq{zeta asymptotic 1}, we have 
\begin{align}
\label{eq:hkant}
  & \widehat{\kappa}^{(n)}_{\vc{\theta}}(\widehat{\vc{L}}^{(n)}(t)) = \kappa^{(n)}_{n^{-1/2} \vc{\theta}} (\vc{L}^{(n)}(nt)) \nonumber\\
  & \quad = \vc{\eta}^{(n)}(n^{-1/2}\vc{\theta}) \inprod \widecheck{\vc{\lambda}}^{(n)}_{R}(\vc{L}^{(n)}(nt)) + \vc{\zeta}^{(n)}(n^{-1/2}\vc{\theta},\vc{L}^{(n)}(nt)) \inprod \widecheck{\vc{\mu}}^{(n)}_{R,+}(\vc{L}^{(n)}(nt)) \nonumber\\
  & \quad = \sum_{k \in \sr{E}} \Big(\widecheck{\lambda}^{(n)}_{k} n^{-1/2} \theta_k + \frac 12 n^{-1} (\widecheck{\lambda}^{(n)}_{k})^{3} \widecheck{\sigma}_{A,k,n}^{2} \theta_k^{2}\Big) \widehat{\lambda}^{(n)}_{k}(\widehat{\vc{L}}^{(n)}(t)) 1(\widehat{R}^{(n)}_{e,k}(t) < 1) \nonumber\\
  & \qquad - \sum_{k \in \sr{K}} \Big\{ \widecheck{\mu}_{k,n} \Big( n^{-1/2} \theta_{k} - \sum_{i \in \sr{K}} \widehat{q}^{(n)}_{k,i}(\widehat{\vc{L}}^{(n)}(t)) n^{-1/2} \theta_{i} \Big) \nonumber\\
  & \hspace{12ex} + \frac{1}{2} n^{-1} \widecheck{\mu}^{(n)}_{k} \Big(\sum_{i \in \sr{K}} \theta_i^2 \widehat{q}^{(n)}_{ki}(\widehat{\vc{L}}^{(n)}(t)) - \big( \sum_{i \in \sr{K}}\theta_i \widehat{q}^{(n)}_{ki}(\widehat{\vc{L}}^{(n)}(t)) \big)^2 \Big) \nonumber \\
 & \hspace{12ex} + \frac 12 n^{-1} \big(\widecheck{\mu}^{(n)}_{k} \big)^{3} \widecheck{\sigma}_{S,k,n}^{2} \Big(- \theta_{k} + \sum_{i \in \sr{K}} \widehat{q}^{(n)}_{ki}(\widehat{\vc{L}}^{(n)}(t)) \theta_{i} \Big)^{2}\Big\} \widehat{\mu}^{(n)}_{k}(\widehat{\vc{L}}^{(n)}(t)) 1(\widehat{R}^{(n)}_{d,k}(t) < 1) \nonumber\\
 & \qquad + o(n^{-1}\|\vc{\theta}\|).
\end{align}
Since $\|\widehat{\vc{R}}^{(n)}_{e}\| \to 0$, $\|\widehat{\vc{R}}^{(n)}_{e}\| \to 0$ in probability, $\widecheck{\lambda}_{k,n} \to 1/\dd{E}[T_{A,k}] = 1$, $\widecheck{\sigma}_{A,k,n} \to \sigma_{A,k}$ for $k \in \sr{E}$ and $\widecheck{\mu}_{k,n} \to 1/\dd{E}[T_{S,k}] = 1$, $\widecheck{\sigma}_{S,k,n} \to \sigma_{A,k}$ for $k \in \sr{K}$, as $n \to \infty$,
\begin{align*}
  & n^{1/2} \Big( \sum_{k \in \sr{E}} \theta_{k} \widecheck{\lambda}_{k,n} \widehat{\lambda}^{(n)}_{k}(\widehat{\vc{L}}^{(n)}(t)) 1(\widehat{R}^{(n)}_{e,k}(t) < 1) - \sum_{k \in \sr{K}} \theta_{k} \widecheck{\mu}_{k,n} \widehat{\mu}^{(n)}_{k}(\widehat{\vc{L}}^{(n)}(t)) 1(\widehat{R}^{(n)}_{d,k}(t) < 1) \nonumber\\
  & \qquad + \sum_{k \in \sr{K}} \widecheck{\mu}_{k,n} \sum_{i \in \sr{K}} \widehat{q}^{(n)}_{ki}(\widehat{\vc{L}}^{(n)}(t)) \theta_{i} \widehat{\mu}^{(n)}_{k}(\widehat{\vc{L}}^{(n)}(t)) 1(\widehat{R}^{(n)}_{d,k}(t) < 1)\Big) \nonumber\\
  & \quad = n^{1/2} \Big( \sum_{k \in \sr{E}} \theta_{k} \widecheck{\lambda}_{k,n} \widehat{\lambda}^{(n)}_{k}(\widehat{\vc{L}}^{(n)}(t)) 1(\widehat{R}^{(n)}_{e,k}(t) < 1) - \sum_{k \in \sr{K}} \theta_{k} \widecheck{\mu}_{k,n} \widehat{\mu}^{(n)}_{k}(\widehat{\vc{L}}^{(n)}(t)) 1(\widehat{R}^{(n)}_{d,k}(t) < 1) \nonumber\\
  & \qquad + \sum_{k \in \sr{K}} \sum_{i \in \sr{K}} \widecheck{\mu}_{i,n} \widehat{\mu}^{(n)}_{i}(\widehat{\vc{L}}^{(n)}(t)) 1(\widehat{R}^{(n)}_{d,i}(t) < 1) \widehat{q}^{(n)}_{ik}(\widehat{\vc{L}}^{(n)}(t)) \theta_{k} \Big) \nonumber\\
  & \quad = \sum_{k \in \sr{K}} \theta_{k} n^{1/2} \widehat{b}^{(n)}_{q,k}(\widehat{\vc{L}}^{(n)}(t)) + o(1),
\end{align*}
where $\widehat{b}^{(n)}_{q,k}(\vc{u}) = b^{(n)}_{q,k}(n^{1/2} \vc{u})$, and we have used the fact that $\widehat{\lambda}^{(n)}_{k}(\widehat{\vc{L}}^{(n)}(t)) = 0$ for $k \in \sr{K} \setminus \sr{E}$. Hence, multiplying both sides of \eq{hkant} by $n$ and letting $n \to \infty$, we have
\begin{align}
\label{eq:nhkan}
 & n \widehat{\kappa}^{(n)}_{\vc{\theta}}(\widehat{\vc{L}}^{(n)}(t)) = \sum_{i \in \sr{K}} \theta_{i} n^{1/2} \widehat{b}^{(n)}_{q,i}(\widehat{\vc{L}}^{(n)}(t))
  + \frac 12 \sum_{i \in \sr{K}} \sum_{j \in \sr{K}} \theta_{i} \theta_{j} \widehat{\gamma}_{q,i,j}^{(n)}(\widehat{\vc{L}}^{(n)}(t)) + o(1),
\end{align}
where
\begin{align}
\label{eq:hgant}
  \widehat{\gamma}^{(n)}_{q,i,j}(\vc{u}) & = \delta_{i,j} \sigma_{A,i}^{2} \widehat{\lambda}^{(n)}_{i}(\vc{u}) + \sum_{k \in \sr{K}} \widehat{\mu}^{(n)}_{k}(\vc{u}) \widehat{q}^{(n)}_{k,i}(\vc{u}) \Big(\delta_{k,i} \delta_{i,j} - \widehat{q}^{(n)}_{k,j}(\vc{u})\Big) \nonumber\\
 & \quad +  \sum_{k \in \sr{K}} \widehat{\mu}^{(n)}_{k}(\vc{u}) \sigma_{S,k}^{2} \Big(- \delta_{k,i} + \widehat{q}^{(n)}_{k,i}(\vc{u})\Big) \Big(- \delta_{k,j} + \widehat{q}^{(n)}_{k,j}(\vc{u})\Big).
\end{align}
To refer its variant later, we define
\begin{align}
\label{eq:hgat}
  \widehat{\gamma}_{q,i,j}(\vc{u}) & = \delta_{i,j} \sigma_{A,i}^{2} \widehat{\lambda}_{q,i}(\vc{u}) + \sum_{k \in \sr{K}} \widehat{\widetilde{\mu}}_{q,k}(\vc{u}) \widehat{q}_{k,i}(\vc{u}) \Big(\delta_{k,i} \delta_{i,j} - \widehat{q}_{k,j}(\vc{u})\Big) \nonumber\\
 & \quad +  \sum_{k \in \sr{K}} \widehat{\widetilde{\mu}}_{q,k}(\vc{u}) \sigma_{S,k}^{2} \Big(- \delta_{k,i} + \widehat{q}_{k,i}(\vc{u})\Big) \Big(- \delta_{k,j} + \widehat{q}_{k,j}(\vc{u})\Big).
\end{align}

To apply the heavy-traffic condition \eq{fSD heavy-h4}, we decompose $\widehat{b}^{(n)}_{i}(\vc{u})$ using the diffusion scaled version of \eq{bni-2} as
\begin{align}
\label{eq:tbqni}
  \widehat{b}^{(n)}_{q,i}(\vc{u}) = \widehat{\widetilde{b}}^{(n)}_{q,i}(\vc{u}) + \sum_{k \in \sr{K}} \widehat{\widetilde{\mu}}^{(n)}_{k}(\vc{u}) 1(u_{k} = 0) (\delta_{k,i} - \widehat{q}^{(n)}_{ki}(\vc{u})),
\end{align}
then \eq{nhkan} can be written as
\begin{align}
\label{eq:lim-nhkan}
  n \widehat{\kappa}^{(n)}_{\vc{\theta}}(\widehat{\vc{L}}^{(n)}(t)) & = \widehat{h}^{(n)}_{\vc{\theta}}(\widehat{\vc{L}}^{(n)}(t)) + \sum_{i,k \in \sr{K}} n^{1/2} \widehat{\widetilde{\mu}}^{(n)}_{k}(\vc{u}) 1(u_{k} = 0) (\delta_{k,i} - \widehat{q}^{(n)}_{ki}(\vc{u})) + o(1),
\end{align}
where
\begin{align*}
 & \widehat{h}^{(n)}_{\vc{\theta}}(\vc{u}) = \sum_{i \in \sr{K}} \theta_{i} n^{1/2} \widehat{\widetilde{b}}^{(n)}_{q,i}(\vc{u}) + \frac 12 \sum_{i \in \sr{K}} \sum_{j \in \sr{K}} \theta_{i} \theta_{j} \widehat{\gamma}^{(n)}_{q,i,j}(\vc{u}).
\end{align*}

Let 
\begin{align*}
 & \widehat{I}^{(n)}_{\vc{\theta}}(t) = \sum_{i,k=\sr{K}} \int_{0}^{t} \theta_{i}n^{1/2} \widehat{\widetilde{\mu}}^{(n)}_{k}(\widehat{\vc{L}}^{(n)}(s)) 1(\widehat{L}^{(n)}_{k}(s) = 0) (\delta_{k,i} - \widehat{q}^{(n)}_{ki}(\vc{Z}(s))) \widehat{Y}^{(n)}_{\vc{\theta}}(\widehat{\vc{L}}^{(n)}(s)) ds,\\
 & \widehat{H}^{(n)}_{\vc{\theta}}(t) = \int_{0}^{t} \widehat{h}^{(n)}_{\vc{\theta}}(\widehat{\vc{L}}^{(n)}(s)) \widehat{Y}^{(n)}_{\vc{\theta}}(\widehat{\vc{L}}^{(n)}(s)) ds.
\end{align*}
Then, substituting \eq{lim-nhkan} into \eq{fSD flow-3} yields
\begin{align}
\label{eq:fSD flow-4}
  \widehat{Y}^{(n)}_{\vc{\theta}}(t) & = \widehat{Y}^{(n)}_{\vc{\theta}}(0) +  \widehat{H}^{(n)}_{\vc{\theta}}(t) + \widehat{M}^{(n)}_{\vc{\theta}}(t) + \widehat{I}^{(n)}_{\vc{\theta}}(t) + o(1).
\end{align}
This equation looks a similar equation for a constrained martingale problem. Define
\begin{align*}
 & \Sigma^{(n)}_{\vc{\theta}} = (\widehat{\vc{N}}^{(n)}_{e}, \widehat{\vc{N}}^{(n)}_{d}, \widehat{Y}^{(n)}_{\vc{\theta}}, \widehat{H}^{(n)}_{\vc{\theta}}, \widehat{M}^{(n)}_{\vc{\theta}}, \widehat{I}^{(n)}_{\vc{\theta}}),
\end{align*}
then it can be proved that $\widehat{\vc{N}}^{(n)}_{e}$, $\widehat{\vc{N}}^{(n)}_{d}$, $\widehat{H}^{(n)}_{\vc{\theta}}$ and $\widehat{M}^{(n)}_{\vc{\theta}}$ are $C$-tight. Hence, if $\widehat{I}^{(n)}_{\vc{\theta}}$ is $C$-tight, then $\widehat{Y}^{(n)}_{\vc{\theta}}$ is $C$-tight by \eq{fSD flow-4}, and therefor $\{\Sigma^{(n)}_{\vc{\theta}}; n \ge 1\}$ is $C$-tight. So, we conjecture
\begin{conjecture}
\label{con:fSD con-1}
 Assume that $\widehat{\vc{L}}^{(n)}(0)$ is tight, then $\{\Sigma^{(n)}_{\vc{\theta}}; n \ge 1\}$ is $C$-tight for each $\vc{\theta} \in \dd{R}_{-}^{K}$.
\end{conjecture}

However, it is hard to prove the $C$-tightness of $\widehat{I}^{(n)}_{\vc{\theta}}$ because we cannot use a Skorohod map. We leave this problem for future study.

\subsection{Conjectures for the heavy-traffic limit}
\label{sec:fSD conjecture}

In this section, we assume that $\widehat{\vc{L}}^{(n)}(0)$ is tight and \con{fSD con-1} is true. Under these assumptions, we discuss what can be expected for the weak limit of $\widehat{\vc{L}}^{(n)}$. Because $\{\Sigma^{(n)}_{\vc{\theta}}; n \ge 1\}$ is $C$-tight, for every subsequence of $\{\Sigma^{(n)}_{\vc{\theta}}; n \ge 1\}$, there is a further subsequence which has a weak limit. Denote this limit by 
\begin{align}
\label{eq:fSD Sg-1}
  \Sigma_{\vc{\theta}} \equiv (\ol{\vc{N}}^{(\infty)}_{e}, \ol{\vc{N}}^{(\infty)}_{d}, Y_{\vc{\theta}}, H_{\vc{\theta}}, M_{\vc{\theta}}, I_{\vc{\theta}}), \qquad \vc{\theta} \in \dd{R}_{-}^{K},
\end{align}
where $\ol{\vc{N}}^{(\infty)}_{e}$ and $\ol{\vc{N}}^{(\infty)}_{d}$ are slightly different from the same notations in \eq{Sg-1}. Define, for $\vc{u} \in \dd{S}$ and $\vc{\theta} \in \dd{R}_{-}^{K}$,
\begin{align}
\label{eq:ft}
 & f_{\vc{\theta}}(\vc{u}) = e^{\vc{\theta} \cdot \vc{u}} \equiv \exp\Big(\sum_{i \in \sr{K}} \theta_{i} u_{i}\Big),\\
\label{eq:ht}
 & h_{\vc{\theta}}(\vc{u}) = \sum_{i \in \sr{K}} \theta_{i} b_{q,i}(\vc{u}) 1(\vc{u} \in \dd{S}_{+}) + \frac 12 \sum_{i \in \sr{K}} \sum_{j \in \sr{K}} \theta_{i} \theta_{j} \widehat{\gamma}_{q,i,j}(\vc{u}),
\end{align}
where recall the definition \eq{hgat} of $\widehat{\gamma}_{q,i,j}$. Then, we conjecture similar results in \pro{Sgn-limit}.

\begin{conjecture}
\label{con:fSD con-2}
$M_{\vc{\theta}}$ is a martingale with respect to the filtration generated by $\Sigma_{\vc{\theta}}$, and there is a continuous process ${\vc{Z}}$ with state space $\dd{S}$ such that, for $t \ge 0$, $Y_{\vc{\theta}}(t) = f_{\vc{\theta}}(\vc{Z}(t))$ and 
\begin{align}
\label{eq:Ht}
 & H_{\vc{\theta}}(t) = \int_{0}^{t} h_{\vc{\theta}}({\vc{Z}}(s)) f_{\vc{\theta}}(\vc{Z}(s)) ds,\\
\label{eq:It}
 & I_{\vc{\theta}}(t) = \int_{0}^{t} \sum_{k, i \in \sr{E}} \theta_{i} \widetilde{\mu}_{q,k}({\vc{Z}}(s)) (\delta_{k,i} - q_{ki}(\vc{Z}(s))) f_{\vc{\theta}}(\vc{Z}(s)) 1(Z_{k}(s) = 0) ds,\\
\label{eq:fSD SDE-tZ}
 & f_{\vc{\theta}}(\vc{Z}(t)) = f_{\vc{\theta}}(\vc{Z}(0)) + H_{\vc{\theta}}(t) + I_{\vc{\theta}}(t) + M_{\vc{\theta}}(t).
\end{align}
Furthermore, \eq{oNedi} holds for the present $\vc{Z}$.
\end{conjecture}

Hence, similarly to \eq{G}, define generator $G_{q}$ as
\begin{align}
\label{eq:fSD G}
  G_{q}f(\vc{u}) = \sum_{i \in \sr{K}} f'_{i}(\vc{u}) b_{q,i}(\vc{u}) + \sum_{i,k \in \sr{K}} \frac 12 f''_{i,k}(\vc{u}) \gamma_{q,i,k}(\vc{u}), \qquad \vc{u} \in \dd{S},
\end{align}
then we can see that, for the collection $\{f_{\vc{\theta}}; \vc{\theta} \in \dd{R}_{-}^{K}\}$ of test functions, $(\vc{Z},\vc{I}_{q})$ is the solution of the constrained martingale problem with generator $G_{q}$ and reflection matrix $R(\vc{u})$ whose $(k,i)$-entry is $\delta_{k,i} - q_{ki}(\vc{u})$, where
\begin{align*}
  I_{q,k}(t) = \int_{0}^{t} \widetilde{\mu}_{q,k}(\vc{Z}(s)) 1(Z_{k}(s) = 0) ds, \qquad t \ge 0, k \in \sr{K}.
\end{align*}

Thus, if Theorem 3.3 of \cite{Dai1990} holds for the generator $G_{q}$ and the reflection matrix $R(\vc{u})$, then \con{fSD con-2} implies the next conjecture. Here, $G_{q}$ is much more complicated than $G$ of Theorem 3.3 there.

\begin{conjecture}
\label{con:fSD con-3}
For the fully state-dependent GJN, there exists the unique weak limit of $\widehat{\vc{L}}^{(n)}$ as $n \to \infty$. Denote this limit by ${\vc{Z}}$ whose $i$-th entry is $Z_{i}$ for $i \in \sr{K}$, then ${\vc{Z}}$ is a continuous process and a unique weak solution of the following stochastic differential equation.
\begin{align}
\label{eq:fSD Z-1}
 & {\vc{Z}}(t) = {\vc{Z}}(0) + \int_{0}^{t} \vc{b}_{q}({\vc{Z}}(s)) ds + \vc{W}_{q}(t) + \sum_{k,i \in \sr{K}} \int_{0}^{t} (\delta_{k,i} - q_{ki}(\vc{Z}(s))) I_{q,k}(t) \ge \vc{0}, \\
\label{eq:fSD ZYi}
 & \int_{0}^{t} 1(Z_{i}(s)> 0) dI_{q,i}(s) = 0, \qquad I_{q,i}(0)=0,\ I_{q,i} \in \sr{C}^{\uparrow}(\dd{R}_{+},\dd{R}_{+}), \qquad t \ge 0 \ i \in \sr{K},
\end{align}
where $I_{q,i}$ is nondecreasing process with $I_{q,i}(0) = 0$, $\vc{b}_{q}(\vc{u})$ for $\vc{u} \in \dd{S}$ is the $K$-dimensional vector whose $i$-th entry is $b_{q,i}(\vc{u})$, and $\vc{W}_{q}(t) \equiv (W_{q,1}(t), W_{q,2}(t), \ldots, W_{q.K}(t))$ is a $K$-dimensional martingale defined as
\begin{align}
\label{eq:fSD Wi-1}
  W_{q,i}(t) & = \sum_{k=1}^{K} \int_{0}^{t} a_{q,i.k}({\vc{Z}}(s)) dB_{q,k}(s), \qquad t \ge 0, \ i \in \sr{K},
\end{align}
where $a_{q,i,j}(\vc{u})$ is the $(i,j)$-entry of $A_{q}(\vc{u})$, and $\vc{B}_{q}(t) \equiv (B_{q,1}(t), B_{q,2}(t), \ldots, B_{q,K}(t))$ is the $K$-dimensional standard Brownian motion which is independent of ${\vc{Z}}$ and $\vc{I}_{q}$.
\end{conjecture}

Of course, for verify the those conjectures, there are many problems which need to be solved. 

\section{Concluding remarks}
\label{sec:concluding}

We have introduced the state-dependent GJN through changing the exogenous arrival and service speeds and the routing transitions a part or all of which depend on the queue-length vector. We proved \thr{main-1} for the partially state-dependent GJN, but conjectured a similar result for the fully state-dependent GJN. Those heavy-traffic limits look somehow surprisingly simple although it will be very hard to compute characteristics such as the stationary distribution of the queue-length vector process. This is even the case for the standard GJN, which is a special case of the state-dependent GJN. As \citet{Dai1990} studies this computational problem for the standard and multiclass GJN's, we hope a similar numerical computation will be developed for the state-dependent GJN.

In this paper, we only considered state-dependence for the GJN, but we hope the present semimartingale approaches will be applied for a variety of multiclass queueing networks.

\appendix
\section*{Appendix}

\section{Proofs of auxiliary lemmas and corollaries}
\label{app:proof-lemma}
\setnewcounter

\subsection{Proof of \lem{Rned-induction}}
\label{app:Rned-induction}

Note that $\vc{L}^{(n)}(0)$ is given in the primitive data \eq{primitive}. We then construct $\vc{R}^{(n)}_{e}$ in the following way. It is a piecewise linear deterministic, nonnegative and right-continuous process, where $R^{(n)}_{e,i} \equiv 0$ for $i \in \sr{K} \setminus \sr{E}$. We denote by $(R^{(n)}_{e,i})'(t)$ and $(R^{(n)}_{d,i})'(t)$ the right-hand derivatives of $R^{(n)}_{e,i}(s)$ and $R^{(n)}_{d,i}(s)$, respectively, at $s = t$. At time $0$, let
\begin{align*}
 & N^{(n)}_{e,i}(0) = 0, \quad R^{(n)}_{e,i}(0) = T_{A,i}(0), \quad (R^{(n)}_{e,i})'(0) = \lambda^{(n)}_{i}(\vc{L}^{(n)}(0)), \qquad i \in \sr{E},\\
 & N^{(n)}_{d,i}(0) = 0, \quad R^{(n)}_{d,j}(0) = T_{S,j}(0), \quad (R^{(n)}_{d,j})'(0) = \mu^{(n)}_{j}(\vc{L}^{(n)}(0)), \qquad j \in \sr{K}.
\end{align*}

Define $t^{(n)}_{1} = \Big(\min_{i \in \sr{E}} t^{(n)}_{1,e,i} \Big) \wedge \Big(\min_{j \in \sr{K}} t^{(n)}_{1,d,j} \Big)$, where
\begin{align*}
  t^{(n)}_{1,e,i} = \sup \{s \ge 0; R^{(n)}_{e,i}(0) > (R^{(n)}_{e,i})'(0) s\}, \quad t^{(n)}_{1,d,j} = \sup \{s \ge 0; R^{(n)}_{d,j}(0) > (R^{(n)}_{d,j})'(0) s \}.
\end{align*}
Let $\dd{I}^{(n)}_{e,1} = \{i \in \sr{E}; t^{(n)}_{1,e,i}=t^{(n)}_{1}\}$ and $\dd{I}^{(n)}_{d,1} = \{j \in \sr{K}; t^{(n)}_{1,d,j}=t^{(n)}_{1}, j \in \sr{K}\}$. We list elements of these sets according to the ordering rule given in (\sect{S-SD},d), accumulate all the changes to the queue length vector caused by them by which $\vc{L}^{(n)}(t^{(n)}_{1}-)$ is changed to $\vc{L}^{(n)}(t^{(n)}_{1})$, and define
\begin{align*}
  N^{(n)}_{e,i}(t^{(n)}_{1}) = N^{(n)}_{e,i}(0) + 1, \quad i \in \dd{I}^{(n)}_{e,1}, \qquad N^{(n)}_{d,j}(t^{(n)}_{1}) = N^{(n)}_{d,j}(0) - 1, \quad j \in \dd{I}^{(n)}_{d,1},
\end{align*}
while the other $N^{(n)}_{e,i}(t)$ and $N^{(n)}_{d,j}(t)$ are unchanged for $t \in [0, t^{(n)}_{1}]$. We then put
\begin{align*}
 & R^{(n)}_{e,i}(t^{(n)}_{1}) = T_{A,i}(N^{(n)}_{e,i}(t^{(n)}_{1})), \quad (R^{(n)}_{e,i})'(t^{(n)}_{1}) = - \lambda^{(n)}_{i}(\vc{L}^{(n)}(t^{(n)}_{1})), \qquad i \in \dd{I}^{(n)}_{e,1},\\
 & R^{(n)}_{d,j}(t^{(n)}_{1}) = T_{S,j}(N^{(n)}_{e,i}(t^{(n)}_{1})), \quad (R^{(n)}_{d,j})'(t^{(n)}_{1}) = - \mu^{(n)}_{j}(\vc{L}^{(n)}(t^{(n)}_{1})), \qquad j \in \dd{I}^{(n)}_{d,1},
\end{align*}
while $\Delta R^{(n)}_{e,i}(t^{(n)}_{1}) = 0$ for $i \in \sr{E} \setminus \dd{I}^{(n)}_{e,1}$ and $R^{(n)}_{d,j}(t^{(n)}_{1}) = 0$ for $j \in \sr{K} \setminus \dd{I}^{(n)}_{d,1}$.

Thus, we have the procedure which uniquely construct $\vc{R}^{(n)}_{e}(t)$ and $\vc{R}^{(n)}_{d}(t)$ for $t \in [t^{(n)}_{0},t^{(n)}_{1}]$ by the primitive data \eq{primitive}, where $t^{(n)}_{0} = 0$. Obviously, \eq{Nnedi} and \eq{UVni-2} are satisfied also for $t \in [t^{(n)}_{0},t^{(n)}_{1}]$. Note that $t^{(n)}_{1}$ is the first time when either exogenous arrivals and/or service completions occur. We next proceed the same procedure starting at time $t^{(n)}_{1}$ up to the first time when either exogenous arrivals and/or service completions occur after time $t^{(n)}_{1}$. Denote this first time by $t^{(n)}_{2}$, then $\vc{R}^{(n)}_{e}(t)$ and $\vc{R}^{(n)}_{d}(t)$ are constructed for $t \in [t^{(n)}_{1},t^{(n)}_{2}]$ in the same way as constructing them for $t \in [t^{(n)}_{0},t^{(n)}_{1}]$. In this way, we inductively repeat the procedure, then $\vc{R}^{(n)}_{e}(t)$ and $\vc{R}^{(n)}_{d}(t)$ are defined, and \eq{Nnedi} and \eq{UVni-2} are satisfied for any $t \ge 0$. 

\subsection{Proof of \cor{predict-Nedij}}
\label{app:predict-Nedij}

We first prove that $N^{(n)}_{e,i}$ is $\dd{F}^{(n)}$-predictable. For each $k \ge 1$, define
\begin{align*}
  \tau^{(n)}_{\ell}(k) = \inf\{s \ge 0; N^{(n)}_{e,i}(s) \ge k-1, R^{(n)}_{e,i}(s) \le 1/\ell\}, \qquad \ell \ge 1,
\end{align*}
which is an $\dd{F}^{(n)}$-stopping time because, for any $t \ge 0$, 
\begin{align*}
  \{\tau^{(n)}_{\ell}(k) \le t\} & = \bigcup_{s \le t} \{N^{(n)}_{e,i}(s) \ge k-1, R^{(n)}_{e,i}(s) \le 1/\ell\}\\
  & = \{N^{(n)}_{e,i}(t) \ge k-1, R^{(n)}_{e,i}(t) \le 1/\ell\} \in \sr{F}^{(n)}_{t}.
\end{align*}
Since $R^{(n)}_{e,i}(t-) = 0$ if and only if $\Delta N^{(n)}_{e,i}(t)=1$, $\tau^{(n)}_{\ell}(k) \uparrow t^{(n)}_{e,i}(k)$ as $\ell \to \infty$. Hence, $t^{(n)}_{e,i}(k)$ is an $\dd{F}^{(n)}$-predictable time. Then, by \cite[Lemma 25.3]{Kall2001}, $1(t^{(n)}_{e,i}(k) \le t)$ is an $\dd{F}^{(n)}$-predictable process. Hence, $N^{(n)}_{e,i}$ is $\dd{F}^{(n)}$-predictable because
\begin{align*}
  N^{(n)}_{e,i}(t) = \sum_{k=1}^{\infty} 1(t^{(n)}_{e,i}(k) \le t), \qquad t \ge 0.
\end{align*}
Similarly, $N^{(n)}_{d,i}$ is proved to be $\dd{F}^{(n)}$-predictable. Finally, we consider $N^{(n)}_{q,ij}$. Let $\alpha^{(n)}_{ij}(t) = 1(\Psi^{(n)}_{i}(N^{(n)}_{d,i}(t),\vc{L}^{(n)}(t -)) = j)$, then $\alpha^{(n)}_{ij}(t)$ is $\sr{F}^{(n)}_{t-}$-measurable, and, by \eq{Nndij},
\begin{align*}
  N^{(n)}_{q,ij}(t) = \sum_{k=1}^{\infty} \sum_{m=1}^{N^{(n)}_{d}(t)} \alpha^{(n)}_{ij}(t^{(n)}_{i,d}(k)-) 1(t^{(n)}_{i,d}(k) \le t).
\end{align*}
Hence, again by \cite[Lemma 25.3]{Kall2001}, $N^{(n)}_{q,ij}$ is an $\dd{F}^{(n)}$-predictable process. This completes the proof of \cor{predict-Nedij}.

\subsection{Proof of \lem{DM-SM}}
\label{app:DM-SM}

The proof of this lemma is essentially the same as Lemma 2.1 of \cite{DaleMiya2019}, but the proof there tacitly uses the following interchanges of expectations and summations
\begin{align}
\label{eq:IC-MY}
  \dd{E}[M_{Y}(t)] = \sum_{k=1}^{\infty} \dd{E}\Big[(\Delta Y(t_{k}) - \dd{E}[\Delta Y(t_{k})|\sr{G}_{t_{k}-}]) 1(t_{k} \le t)\Big],
\end{align}
where recall that $M_{Y}(t) = \sum_{k=1}^{\infty} \big((\Delta Y(t_{k}) - \dd{E}[\Delta Y(t_{k})|\sr{G}_{t_{k}-}]) 1(t_{k} \le t)\big)$. To see \eq{IC-MY}, note that, by the assumptions (a) and (c), we have
\begin{align}
\label{eq:Fubini-1}
  \sum_{k=1}^{\infty} \dd{E}\left[|\Delta Y(t_{k})| 1(t_{k} \le t) \right] = \sum_{k=1}^{\infty} \dd{E}\left[\dd{E}[|\Delta Y(t_{k})|\,|\sr{G}_{t_{k}-}] 1(t_{k} \le t) \right] \le c\, \dd{E}[N(t)] < \infty.
\end{align}
because $t_{k}$ is a $\dd{G}$-stopping time and therefore $t_{k}$ is $\sr{G}_{t_{k}-}$-measurable by \lem{s-time}. Hence, by Fubini's theorem,
\begin{align}
\label{eq:IC-DY}
  & \dd{E}\Big[\sum_{k=1}^{\infty} \Delta Y(t_{k}) 1(t_{k} \le t)\Big] = \sum_{k=1}^{\infty} \dd{E}\Big[\Delta Y(t_{k}) 1(t_{k} \le t)\Big],\\
\label{eq:IC-DY|F}
  & \dd{E}\Big[\sum_{k=1}^{\infty} \dd{E}[\Delta Y(t_{k})|\sr{G}_{t_{k}-}] 1(t_{k} \le t) \Big] = \sum_{k=1}^{\infty} \dd{E}\Big[\dd{E}[\Delta Y(t_{k})|\sr{G}_{t_{k}-}] 1(t_{k} \le t)\Big],
\end{align}
which together with \eq{Fubini-1} prove \eq{IC-MY}.

We next show that $M_{Y}$ is a $\dd{G}$-martingale, equivalently, $\dd{E}[M_{Y}(t) - M_{Y}(s)|\sr{G}_{s}] = 0$ for $0 \le s < t$. This follows from \eq{IC-MY} and the fact that
\begin{align*}
 & \dd{E}[M_{Y}(t) - M_{Y}(s)|\sr{G}_{s}] = \dd{E}\Big[\sum_{k=1}^{\infty} (\Delta Y(t_{k}) - \dd{E}[\Delta Y(t_{k})|\sr{G}_{t_{k}-}]) 1(s < t_{k} \le t) \Big| \sr{G}_{s} \Big] \nonumber\\
 & \quad = \sum_{k=1}^{\infty} \dd{E}\Big[ (\Delta Y(t_{k}) 1(s < t_{k} \le t) - \dd{E}[\Delta Y(t_{k}) 1(s < t_{k} \le t) |\sr{G}_{t_{k}-}]) \Big| \sr{G}_{s} \Big] = 0,
\end{align*}
because $t_{k}$ is $\sr{G}^{(n)}_{t_{k}-}$-measurable.

\subsection{Proof of \lem{limit-hbni}}
\label{app:limit-bni}

(i) is verified because there is some $n_{0} \ge 1$ and some $\delta > 0$ such that
\begin{align*}
  \sum_{i, j \in \sr{K}} p_{ij} < \sum_{i,j \in \sr{K}} (p^{(n)}_{ij} + \delta n^{-1/2}) < K, \qquad n \ge n_{0},
\end{align*}
by (\sect{partially-SD}.a) and (\sect{partially-SD}.c). As for (ii), by the definitions of $\widetilde{b}^{(n)}_{i}$ and $\widehat{\widetilde{b}}^{(n)}_{i}$, we have
\begin{align*}
   \widehat{\widetilde{b}}^{(n)}_{i}(\vc{u}) & = \widehat{\lambda}^{(n)}_{i}(\vc{u}) + \sum_{k \in \sr{K}} \widehat{\widetilde{\mu}}^{(n)}_{k}(\vc{u}) p^{(n)}_{ki} - \widehat{\widetilde{\mu}}^{(n)}_{i}(\vc{u}),
\end{align*}
This together with \eq{heavy-h4} and \eq{bi} yields
\begin{align*}
 & n^{1/2} \widehat{\widetilde{b}}^{(n)}_{i}(\vc{u}) - b_{i}(\vc{u}) \nonumber\\
 & \quad = n^{1/2} \big(\widehat{\lambda}^{(n)}_{i}(\vc{u}) + \sum_{k \in \sr{K}} \widehat{\widetilde{\mu}}^{(n)}_{k}(\vc{u}) p_{ki} - \widehat{\widetilde{\mu}}^{(n)}_{i}(\vc{u}) \big) + n^{1/2} \sum_{k \in \sr{K}} \widehat{\widetilde{\mu}}^{(n)}_{k}(\vc{u}) (p^{(n)}_{ki} - p_{ki}) - b_{i}(\vc{u}) \nonumber\\
 & \quad = n^{1/2} \sum_{k \in \sr{K}} \widehat{\widetilde{\mu}}^{(n)}_{k}(\vc{u}) (p^{(n)}_{ki} - p_{ki}) + n^{1/2} \big(\widehat{\lambda}^{(n)}_{i}(\vc{u}) + \sum_{k \in \sr{K}} \widehat{\widetilde{\mu}}^{(n)}_{k}(\vc{u}) p_{ki} - \widehat{\widetilde{\mu}}^{(n)}_{i}(\vc{u}) \big) \nonumber\\
 & \qquad - n^{1/2} \big( \widehat{\lambda}_{i}(\vc{u}) +  \sum_{k \in \sr{K}} \widehat{\widetilde{\mu}}_{k}(\vc{u}) p_{ki} - \widehat{\widetilde{\mu}}_{i}(\vc{u}) \big) - \big( \lambda_{i}(\vc{u}) + \sum_{k \in \sr{K}} \widetilde{\mu}_{k}(\vc{u}) p_{ki} - \widetilde{\mu}_{i}(\vc{u}) \big) \nonumber\\
 & \quad = n^{1/2} \sum_{k \in \sr{K}} \widehat{\widetilde{\mu}}^{(n)}_{k}(\vc{u}) (p^{(n)}_{ki} - p_{ki}) + n^{1/2} \big(\widehat{\lambda}^{(n)}_{i}(\vc{u}) - \widehat{\lambda}_{i}(\vc{u})\big) - \lambda_{i}(\vc{u}) \nonumber\\
 & \qquad + \sum_{k \in \sr{K}} \big(n^{1/2} (\widehat{\widetilde{\mu}}^{(n)}_{k}(\vc{u}) - \widehat{\widetilde{\mu}}_{k}(\vc{u})) - \widetilde{\mu}_{k}(\vc{u}) \big) (p_{ki} - \delta_{ki}), \qquad \vc{u} \in \dd{S}.
\end{align*}
Hence, $n^{1/2} \widehat{\widetilde{b}}^{(n)}_{i}(\vc{u}) - b_{i}(\vc{u})$ vanishes uniformly on $\dd{S}$ as $n \to \infty$ by (\sect{partially-SD}.b) and (\sect{partially-SD}.c). This proves \eq{limit-hbni}. 

\subsection{$\Gamma(\vc{u})$ and $\Gamma^{(d)}(\vc{u})$ are positive definite matrixes}
\label{app:G-PD}

From the definition \eq{beta}, we have, for $x_{i} \in \dd{R}$ for $i \in \sr{K}$,
\begin{align*}
   & \sum_{i,j \in \sr{K}} \beta_{k,i,j} x_{i} x_{j} = \sum_{i,j \in \sr{K}} \sum_{k \in \sr{K}} p_{ki}(\delta_{i,j} - p_{kj}) x_{i} x_{j} + \sum_{i,j \in \sr{K}} \sum_{k \in \sr{K}} (p_{ki} - \delta_{k,i})(p_{kj} - \delta_{k,j}) x_{i} x_{j}.
\end{align*}
We compute separately the two groups of the summations in the right-hand side of this equation.
\begin{align*}
 & \sum_{i,j \in \sr{K}} p_{ki}(\delta_{i,j} - p_{kj}) x_{i} x_{j} =  \sum_{i,j \in \sr{K}} 1(i=j) p_{ki} \sum_{\ell \in \sr{K}} p_{k\ell} 1(\ell \not= j) x_{i} x_{j} - \sum_{i,j \in \sr{K}} 1(i \not= j) p_{ki} p_{kj} x_{i} x_{j} \nonumber\\
 & \quad = \sum_{i \in \sr{K}} p_{ki} \sum_{\ell \in \sr{K}} p_{k\ell} 1(\ell \not= i) x_{i}^{2} - \sum_{i,j \in \sr{K}} p_{ki} p_{kj} x_{i} x_{j} 1(i \not= j) \nonumber\\
 & \quad = \sum_{i \in \sr{K}} p_{ki} \sum_{j \in \sr{K}} p_{kj} 1(j \not= i) x_{i}^{2} - \sum_{i,j \in \sr{K}} p_{ki} p_{kj} x_{i} x_{j} 1(i \not= j) \nonumber\\
 & \quad = \sum_{i,j \in \sr{K}} p_{ki} p_{kj} (x_{i}^{2} - x_{i} x_{j}) = \frac 12 \sum_{i,j \in \sr{K}} p_{ki} p_{kj} (x_{i} - x_{j})^{2} \ge 0, \qquad i,j \in \sr{K}.
\end{align*}
On the other hand, we obviously have
\begin{align*}
  \sum_{i,j \in \sr{K}} (p_{ki} - \delta_{k,i})(p_{kj} - \delta_{k,j}) x_{i} x_{j} = \Big( \sum_{i\in \sr{K}} (p_{ki} - \delta_{k,i}) x_{i} \Big)^{2} > 0.
\end{align*}
Hence, for each $k \in \sr{K}$, the $K \times K$ matrix whose $(i,j)$-entry is $\beta_{k,i,j}$ is positive definite. Since
\begin{align*}
  \gamma^{(d)}_{i,j}(\vc{u}) = \sum_{k \in \sr{K}} \beta_{k,i,j} \sigma_{S,k}^{2} \widehat{\mu}_{k}(\vc{u}),
\end{align*}
$\Gamma^{(d)}(\vc{u})$ is positive definite. Obviously, this implies that $\Gamma(\vc{u})$ is positive definite.

\subsection{Proofs of Lemmas \lemt{qvMnedij} and \lemt{Mnedqij}}
\label{app:qvMnedij}

\begin{proof}[Proof of \lem{qvMnedij}]
We first prove \eq{cvs-Mneij}. Applying \lem{cqv-atomic} to $M^{(n)}_{e,i}$ and $M^{(n)}_{e,j}$, \eq{cvs-Mneij} is obtained by
\begin{align}
\label{eq:qvs-Mnei-2}
  \oqvb{M^{(n)}_{e,i},M^{(n)}_{e,j}}_{t} & = \int_{0}^{t} \Delta M^{(n)}_{e,i}(s) \Delta M^{(n)}_{e,j}(s) d N^{(n)}_{e,i}(s) \nonumber\\
  & = \delta_{i,j} \int_{0}^{t} \dd{E}[\Delta (M^{(n)}_{e,i}(s))^{2} |\sr{G}_{s-}] d N^{(n)}_{e,i}(s) + Q_{M^{(n)}_{e,i},M^{(n)}_{e,j}}(t) \nonumber\\
  & = \delta_{i,j} \sigma_{A}^{2} N^{(n)}_{e,i}(t)+ Q_{M^{(n)}_{e,i},M^{(n)}_{e,j}}(t),
\end{align}
because $\Delta M^{(n)}_{e,i}(t^{(n)}_{e,i}(\ell)) = \zeta_{A,i}(\ell)$ is independent of $\sr{F}^{(n)}_{t^{(n)}_{e,i}(\ell)-}$ and $\zeta_{A,i}(\ell)$ and $\zeta_{A,j}(\ell)$ are independent for $i \not= j$, which imply
\begin{align*}
  \dd{E}\big[\Delta M^{(n)}_{e,i}(t^{(n)}_{e,i}(\ell)) \Delta M^{(n)}_{e,j}(t^{(n)}_{e,j}(\ell)) |\sr{G}_{t^{(n)}_{e,i}(\ell)-}\big] = \delta_{i,j} \dd{E}\big[\zeta^{2}_{A,i}(\ell)|\sr{F}^{(n)}_{t^{(n)}_{e,i}(\ell)-}\big] = \delta_{i,j} \sigma_{A}^{2}.
\end{align*}
Similarly, \eq{cvs-Mndij} is proved. \eq{pcv-Mnedij} is immediate from \eq{cvs-Mneij} and \eq{cvs-Mndij} because $N^{(n)}_{e,i}$ is predictable by \cor{predict-Nedij} and $Q_{M^{(n)}_{e,i},M^{(n)}_{e,j}}$ is a martingale by \lem{cqv-atomic}.
\end{proof}

\begin{proof}[Proof of \lem{Mnedqij}]
\eq{qvMnedqij} and \eq{qvMndqkij} are immediate from \lem{cqv-atomic} because $\Delta M^{(n)}_{e,k}(t^{(n)}_{e,k}(\ell)) = \zeta_{A,k}(\ell)$, $\Delta M^{(n)}_{d,k}(t^{(n)}_{d,k}(\ell)) = \zeta_{S,k}(\ell)$ and $\Delta M^{(n)}_{p,k'i}(t^{(n)}_{d,k'}(\ell)) = 1(\Psi^{(n)}_{k'}(\ell) = i) - p^{(n)}_{k'i}$ (including $k'=k$) are independent of $\sr{F}^{(n)}_{t^{(n)}_{d,k}(\ell)-}$. To see \eq{qvMnqkij}, we note that $1(\Psi^{(n)}_{k}(\ell) = i) 1(\Psi^{(n)}_{k}(\ell) = j) = \delta_{i,j} 1(\Psi^{(n)}_{k}(\ell) = i)$ implies that
\begin{align*}
 & \int_{0}^{t} \dd{E}[\Delta M^{(n)}_{p,ki} \Delta M^{(n)}_{p,kj} | \sr{F}^{(n)}_{s-}] dN^{(n)}_{d,k}(s) \nonumber\\
 & \quad = \sum_{\ell=1}^{N^{(n)}_{d,i}(t)}  \dd{E}[(1(\Psi^{(n)}_{i}(\ell)) = i) - p^{(n)}_{ki}) (1(\Psi^{(n)}_{i}(\ell)) = j) - ^{(n)}_{kj})] \nonumber\\
 & \quad = p^{(n)}_{ki} (\delta_{i,j} - p^{(n)}_{kj}) N^{(n)}_{d,k}(t).
\end{align*}
Hence, applying \lem{cqv-atomic} for $X = M^{(n)}_{p,ki}$ and $Y= M^{(n)}_{p,kj}$, we have \eq{qvMnqkij}. Finally, \eq{pqvMnedqijk} and \eq{pcvMnqkij} are obviously obtained from \eq{qvMnedqij}, \eq{qvMndqkij} and \eq{qvMnqkij}.
\end{proof}

\subsection{Proof of (S.2)}
\label{app:proof-Step2}

We prove (S.2). For $i \in \sr{K}$, from the definition \eq{eni} of $e^{(n)}_{i}$, 
\begin{align*}
  \widehat{e}^{(n)}_{i}(t) & = \widehat{R}^{(n)}_{e,i}(t) \nonumber\\
  & \quad + \sum_{k \in \sr{K}} (p_{ki} - \delta_{i,j}) \widehat{R}^{(n)}_{d,k}(t) - 1(i \in \sr{E}) n^{-1/2} \Big(T_{A,i}(0)  + \sum_{k \in \sr{K}} T_{S,k}(0) \Big( \delta_{k,i} - p_{ki} \Big)\Big),
\end{align*}
where
\begin{align*}
 \widehat{R}^{(n)}_{e,i}(s) = n^{-1/2} R^{(n)}_{e,i}(nt), \qquad \widehat{R}^{(n)}_{d,i}(t) = n^{-1/2} R^{(n)}_{d,i}(nt).
\end{align*}
Hence, (S2) is proved if we show that, for each $t > 0$,
\begin{align}
\label{eq:hRnei}
 & \lim_{n \to \infty} \|\widehat{R}^{(n)}_{e,i}\|^{*}_{t} = \lim_{n \to \infty} \sup_{s \in [0,t]} \widehat{R}^{(n)}_{e,i}(s) = 0, \qquad \mbox{ in probability},\\
\label{eq:hRndi}
 & \lim_{n \to \infty} \|\widehat{R}^{(n)}_{d,i}\|^{*}_{t} = \lim_{n \to \infty} \sup_{s \in [0,t]} \widehat{R}^{(n)}_{d,i}(s) = 0, \qquad \mbox{ in probability}.
\end{align}

We only prove \eq{hRnei} because \eq{hRndi} is similarly proved. From the definitions of $R^{(n)}_{e,i}$ and $N^{(n)}_{e,i}$,
\begin{align}
\label{eq:sup-hRnei}
  \|\widehat{R}^{(n)}_{e,i}\|^{*}_{t} \le \sup_{s \in [0,t]} n^{-1/2} \sum_{k=0}^{N^{(n)}_{e,i}(nt)} T_{A,i}(k) \le n^{-1/2} \max_{0 \le k \le N^{(n)}_{e,i}(nt)} T_{A,i}(k).
\end{align}
Applying \eq{Nnedi<e} to this inequality, we have, for any $\varepsilon' > 0$ and $n \ge n_{1}$,
\begin{align*}
 & \dd{P}[\|\widehat{R}^{(n)}_{e,i}\|^{*}_{t} > \varepsilon') \le \dd{P}[N^{(n)}_{e,i}(nt) > c_{1} t n] + \dd{P}[n^{-1/2} \max_{0 \le k \le c_{1} t n} T_{A,i}(k) > \varepsilon']\\
  & \quad \le \varepsilon + \dd{P}[T_{A,i}(0) > \varepsilon' n^{1/2}] + c_{1} tn \dd{P}[T_{A,i}(1) > \varepsilon' n^{1/2}]\\
  & \quad \le \varepsilon + \frac 1n \dd{E}[T^{2}_{A,i}(0)1(T_{A,i}(0) > \varepsilon'] + c_{1} t \dd{E}[T^{2}_{A,i}(1)1(T_{A,i}(1)  > \varepsilon'] \to \varepsilon, \qquad n \to \infty.
\end{align*}
Hence, letting $\varepsilon \downarrow 0$, we have \eq{hRnei}. This completes the proof of (S.2).

\subsection{Proof of the two groups for (S4)}
\label{app:proof-S4}

We prove $C$-tightness for the two groups in the proof of (S4) separately below, adopting arguments in Step 3 in Section 4 of \cite{AtarMiya2026}, 
\medskip

\begin{proof}[Proof of $C$-tightness for the 1st group \eq{1st group}]
 We first consider $\oqvb{\widehat{M}^{(n)}_{e,i},\widehat{M}^{(n)}_{e,i}} = \oqvb{\widehat{M}^{(n)}_{e,i}}$ as a typical case. Since $\pqvb{\widehat{M}^{(n)}_{e,i}}$ can be proved to be $C$-tight similarly to (S.3), it is enough to prove
\begin{align}
\label{eq:qv-hMi-dif}
  \oqvb{\widehat{M}^{(n)}_{e,i}} - \pqvb{\widehat{M}^{(n)}_{e,i}} \to 0 \qquad \mbox{in probability as } \ n \to \infty.
\end{align}
By \lem{qvMnedij}, we have
\begin{align*}
  \oqvb{\widehat{M}^{(n)}_{e,i}}_{t} = \pqvb{\widehat{M}^{(n)}_{e,i}}_{t} + \ol{Q}^{(n)}_{e,i}(t),
\end{align*}
where $\ol{Q}^{(n)}_{e,i}(t) = \frac 1n Q_{M^{(n)}_{e,i},M^{(n)}_{e,i}}(nt)$. Hence, \eq{qv-hMi-dif} is proved if
\begin{align}
\label{eq:oQnei-0}
  \|\ol{Q}^{(n)}_{e,i}\|^{*}_{t} \to 0 \quad \mbox{in probability, } \ n \to \infty.
\end{align}

First note that
\begin{align}
\label{eq:oQnei}
 & \ol{Q}^{(n)}_{e,i}(t) = \frac 1n \int_{0}^{nt} ((\Delta M^{(n)}_{e,i}(s))^{2} - \dd{E}[(\Delta M^{(n)}_{e,i}(s))^{2}|\sr{G}^{(n)}_{s-}]) dN^{(n)}_{e,i}(s) \nonumber\\\
  & \quad = \frac 1n \int_{0}^{nt} (\zeta_{A,i}^{2}(N^{(n)}_{e,i}(s)) - \sigma_{A,i}^{2}) dN^{(n)}_{e,i}(s) = \frac 1n \sum_{m=1}^{N^{(n)}_{e,i}(nt)} (\zeta_{A,i}^{2}(m) - \sigma_{A,i}^{2}).
\end{align}
Let $\xi_{A,i}(m) = \zeta_{A,i}^{2}(m) - \sigma_{A,i}^{2}$, then $\{\xi_{A,i}(m); m \ge 1\}$ is the sequence of $i.i..d.$ random variables with finite expectations. For $c_{0}$ defined in \eq{oNnei-upper}, choose $c > c_{0}$, then, on the event that $\ol{N}^{(n)}_{e,i}(t) \le c$, we have
\begin{align}
\label{eq:on-nc}
 & \Big\|\frac 1n \sum_{m=1}^{N^{(n)}_{e,i}(nt)} \xi_{A,i}(m) \Big\|^{*}_{t} = \frac 1n \Big\|\sum_{m=1}^{[cn]} \xi_{A,i}(m) - \sum_{m=N^{(n)}_{e,i}(nt)+1}^{[cn]} \xi_{A,i}(m) \Big\|^{*}_{t} \nonumber\\
 & \quad \le \frac 1n \Big\|\sum_{m=1}^{[cn]} \xi_{A,i}(m) \Big\|^{*}_{t} + \frac 1n  \sum_{m=N^{(n)}_{e,i}(nt)+1}^{[cn]} |\xi_{A,i}(m)|
\end{align}
Here, $\frac 1n \Big\|\sum_{m=1}^{[cn]} \xi_{A,i}(m) \Big\|^{*}_{t} \to 0$ as $n \to \infty$ by the functional law of large numbers because $\dd{E}[\xi_{A,i}(m)] = 0$, and, let $x_{A,i} = \dd{E}[|\xi_{A,i}(m)|]$, which is independent of $m$, then
\begin{align*}
  \limsup_{n \to \infty} \frac 1n  \sum_{m=N^{(n)}_{e,i}(nt)+1}^{[cn]} |\xi_{A,i}(m)| \le (c - c_{0}) x_{A,i}
\end{align*}
 by the law of large numbers because $0 \le x_{A,i} \le 2 \sigma^{2}_{A,i} < \infty$. Hence, \eq{on-nc} implies that, for each fixed $c > c_{0}$, there is an $n_{1} \ge 1$ for any $\delta > 0$ such that
\begin{align*}
 \Big\|\frac 1n \sum_{m=1}^{N^{(n)}_{e,i}(nt)} \xi_{A,i}(m) \Big\|^{*}_{t} \le \delta + (c - c_{0}) x_{A,i}, \quad \mbox{on } \ \{\ol{N}^{(n)}_{e,i}(t) \le c\}, \quad \forall n \ge n_{1}.
\end{align*}
Further, because of $c > c_{0}$,
\begin{align*}
  \limsup_{n \to \infty} \dd{P}[\ol{N}^{(n)}_{e,i}(t) > c] = 0.
\end{align*}

Hence, for any $\varepsilon > 0$, we have 
\begin{align*}
 & \limsup_{n \to \infty} \dd{P}\Big[\Big\|\frac 1n \sum_{m=1}^{N^{(n)}_{e,i}(nt)} \xi_{A,i}(m) \Big\|^{*}_{t} > \varepsilon\Big]\\
 & \quad \le \limsup_{n \to \infty} \Big(\dd{P}[\ol{N}^{(n)}_{e,i}(t) > c] + \dd{P}\Big[\Big\|\frac 1n \sum_{m=1}^{N^{(n)}_{e,i}(nt)} \xi_{A,i}(m) \Big\|^{*}_{t} > \varepsilon, \ol{N}^{(n)}_{e,i}(t) \le c \Big]\Big)\\
 & \quad \le \delta + (c - c_{0}) x_{A,i}.
\end{align*}
Letting $\delta \downarrow 0$ then letting $c \downarrow c_{0}$ in this inequality, we have \eq{oQnei-0} because
\begin{align*}
  \|\ol{Q}^{(n)}_{e,i}\|^{*}_{t} = \Big\|\frac 1n \sum_{m=1}^{N^{(n)}_{e,i}(nt)} \xi_{A,i}(m) \Big\|^{*}_{t} \to 0 \quad \mbox{in probability, } \ n \to \infty.
\end{align*}

As for the other optional covariations in the first group \eq{1st group}, the their proofs for $C$-tightness are essentially the same as the case of $\oqvb{\widehat{M}^{(n)}_{e,i}}$. Because of this, we only prove another typical case, $\oqvb{\widehat{M}^{(n)}_{p,ki},\widehat{M}^{(n)}_{p,kj}}$ for $i \not= j$. In this case, define
\begin{align*}
  \ol{Q}^{(n)}_{p,ki,kj}(t) = \frac 1n Q_{M^{(n)}_{p,ki},M^{(n)}_{p,kj}}(nt),
\end{align*}
then, similarly to \eq{oQnei-0}, it is enough to prove
\begin{align}
\label{eq:oQnpkikj-0}
  \|\ol{Q}^{(n)}_{p,ki,kj}\|^{*}_{t} \to 0 \quad \mbox{in probability, } \ n \to \infty.
\end{align}

Similarly to the previous case, we have
\begin{align*}
  \ol{Q}^{(n)}_{p,ki,kj}(t) = \frac 1n \int_{0}^{nt} (\Delta M^{(n)}_{p,ki}(t) \Delta M^{(n)}_{p,kj}(t) - \dd{E}[\Delta M^{(n)}_{p,ki}(t) \Delta M^{(n)}_{p,kj}(t)| \sr{G}^{(n)}_{s-}]) d N^{(n)}_{d,k}(s).
\end{align*}
Define $\zeta_{p,ki}(m) = 1(\Psi^{(n)}_{k}(m) = i) - p_{ki}$ for $m \ge 1$ and $i \in \sr{K}$, then
\begin{align*}
 & \Delta M^{(n)}_{p,ki}(t^{(n)}_{d,k}) \Delta M^{(n)}_{p,kj}(t^{(n)}_{d,k}) - \dd{E}[\Delta M^{(n)}_{p,ki}(t) \Delta M^{(n)}_{p,kj}(t)|\sr{F}^{(n)}_{t^{(n)}_{d,k}-}] \nonumber\\
 & \quad = \zeta_{p,ki}(m) \zeta_{p,kj}(m) - \dd{E}[\zeta_{p,ki}(m) \zeta_{p,kj}(m)|\sr{F}^{(n)}_{t^{(n)}_{d,k}-}] \nonumber\\
  & \quad = - \zeta_{p,ki}(m) p_{kj} - \zeta_{p,kj}(m) p_{ki},
\end{align*}
because $1(\Psi^{(n)}_{k}(m) = i) 1(\Psi^{(n)}_{k}(m) = j) = 0$ for $i \not= j$. Hence, let $\xi_{p,ki,kj}(m) = - \zeta_{p,ki}(m) p_{kj} - \zeta_{p,kj}(m) p_{ki}$, then $\{\xi_{p,kkij}(m); m \ge 1\}$ is the sequence of $i.i.d.$ random variables with $\dd{E}[\xi_{p,kkij}] = 0$, and
\begin{align*}
  \ol{Q}^{(n)}_{p,ki,kj}(t) = \frac 1n \sum_{m=1}^{N^{(n)}_{d,k}(nt)} \xi_{p,ki,kj}(m).
\end{align*}
This is essentially the same form as \eq{oQnei}, and therefore \eq{oQnpkikj-0} is proved similarly to \eq{oQnei-0}. The $C$-tightnees for the other optional covariations in \eq{1st group} are similarly proved.
\end{proof}

\begin{proof}[Proof of $C$-tightness for the 2nd group \eq{2nd group-1} and \eq{2nd group-2}]
\label{app:2nd group}

For the optional covariations in the 2nd group, we directly prove their $C$-tightness, following the idea in Step 4 of \cite[Section 4.5]{AtarMiya2026}. We first consider $\oqvb{\widehat{M}^{(n)}_{e,i},\widehat{M}^{(n)}_{e,j}}$ for $i \not= j$. We verify the condition (i) and (ii) of \lem{C-tight} for this optional covariation. Note that
\begin{align}
\label{eq:wT-delta}
 & w_{T}\left(\oqv{\widehat{M}^{(n)}_{e,i}, \widehat{M}^{(n)}_{e,j}},\delta\right) = \sup\Big\{ \Big|\sum_{t_{1} < s \le t_{2}} \Delta M^{(n)}_{e,i}(s) \Delta M^{(n)}_{e,j}(s)\Big|; 0 \le t_{1} < t_{2} \le T, t_{2} - t_{1} \le \delta \Big\} \nonumber\\
 & \quad \le \sup\Big\{ \frac 12 \Big|\sum_{t_{1} < s \le t_{2}} ((\Delta M^{(n)}_{e,i}(s))^{2} + (\Delta M^{(n)}_{e,j}(s))^{2}) \Big|; 0 \le t_{1} < t_{2} \le T, t_{2} - t_{1} \le \delta \Big\} \nonumber\\
 & \quad \le \frac 12 \left(w_{T}\left(\oqv{\widehat{M}^{(n)}_{e,i}},\delta\right) + w_{T}\left(\oqv{\widehat{M}^{(n)}_{e,j}},\delta\right) \right),\\
\label{eq:hMneij-T}
 & \left\|\oqv{\widehat{M}^{(n)}_{e,i}, \widehat{M}^{(n)}_{e,j}} \right\|^{*}_{T} \le \frac 12 \left(\oqvb{\widehat{M}^{(n)}_{e,i}}_{T} + \oqvb{\widehat{M}^{(n)}_{e,j}}_{T} \right). 
\end{align}
Since we have already shown that the sequences of $\oqvb{\widehat{M}^{(n)}_{e,i}}$ and $\oqvb{\widehat{M}^{(n)}_{e,j}}$ are $C$-tight, they satisfy the conditions (i) and (ii) of \lem{C-tight}. Hence, \eq{wT-delta} and \eq{hMneij-T} also satisfy those conditions, so the sequence of $\oqv{\widehat{M}^{(n)}_{e,i}, \widehat{M}^{(n)}_{e,j}}$ is $C$-tight.

For the other optional covariations in the second group, their proofs for $C$-tightness are essentially the same as the case of $\oqvb{\widehat{M}^{(n)}_{e,i},\widehat{M}^{(n)}_{e,j}}$ for $i \not= j$. For example, let us consider $\oqvb{\widehat{M}^{(n)}_{p,ki}, \widehat{M}^{(n)}_{p,k'j}}$ for $k \not= k'$ in \eq{2nd group-2}. Similarly to the previous case \eq{wT-delta} and \eq{hMneij-T}, we have
\begin{align*}
 & w_{T}\left(\oqv{\widehat{M}^{(n)}_{p,ki}, \widehat{M}^{(n)}_{p,k'j}},\delta\right) = \sup\Big\{ \Big|\sum_{t_{1} < s \le t_{2}} \Delta M^{(n)}_{p,ki}(s) \Delta M^{(n)}_{p,k'j}(s)\Big|; 0 \le t_{1} < t_{2} \le T, t_{2} - t_{1} \le \delta \Big\} \nonumber\\
 & \quad \le \sup\Big\{ \frac 12 \Big|\sum_{t_{1} < s \le t_{2}} ((\Delta M^{(n)}_{p,ki}(s))^{2} + (\Delta M^{(n)}_{p,k'j}(s))^{2}) \Big|; 0 \le t_{1} < t_{2} \le T, t_{2} - t_{1} \le \delta \Big\} \nonumber\\
 & \quad \le \frac 12 \left(w_{T}\left(\oqv{\widehat{M}^{(n)}_{p,ki}},\delta\right) + w_{T}\left(\oqv{\widehat{M}^{(n)}_{p,k'j}},\delta\right) \right),\\
 & \left\|\oqv{\widehat{M}^{(n)}_{p,ki}, \widehat{M}^{(n)}_{p,k'j}} \right\|^{*}_{T} \le \frac 12 \left(\oqv{\widehat{M}^{(n)}_{p,ki}}_{T} + \oqv{\widehat{M}^{(n)}_{p,k'j}}_{T} \right)  
\end{align*}
Hence, the $C$-tightness is proved for $\oqvb{\widehat{M}^{(n)}_{p,ki}, \widehat{M}^{t(n)}_{p,k'j}}$ for $k \not= k'$ by \lem{C-tight}.
\end{proof}




\def\cprime{$'$} \def\cprime{$'$} \def\cprime{$'$} \def\cprime{$'$}
  \def\cprime{$'$} \def\cprime{$'$} \def\cprime{$'$}

\end{document}